\documentclass[a4paper,11pt]{amsart}
\usepackage{xcolor}
\usepackage[all]{xy}
\usepackage{amsmath,amssymb,amscd,bbm,amsthm,mathrsfs}
\usepackage{graphicx}\usepackage{tikz}
\usetikzlibrary{calc,arrows.meta}
\newtheorem{thm}{Theorem}[section]
\newtheorem{lem}{Lemma}[section]
\newtheorem{cor}{Corollary}[section]
\newtheorem{prop}{Proposition}[section]
\newtheorem{rem}{Remark}[section]

\newcommand{\supp}{\operatorname{supp}}
\newcommand{\dist}{\operatorname{dist}}
\renewcommand{\det}{\operatorname{det}}

\begin{document}
\numberwithin{equation}{section}

\title[tube  domains  over smooth strongly convex cones]{Littlewood-Paley decomposition   and Bergman projections on   tube domains  over smooth strongly convex cones}

\author[Wei Wang and Qingyan Wu ] {Wei Wang${}^{b}$ and Qingyan Wu$^{a}$}



\thanks{${}^a$ Department of Mathematics,
         Linyi University,
         Shandong  276005, China, Email:  wuqingyan@lyu.edu.cn.}

 \thanks{${}^b$ Department of Mathematics, Zhejiang University, Zhejiang 310058, China, Email: wwang@zju.edu.cn.}

\thanks{The first  author   is supported
by  NNSF (No.12371082). The second  author   is supported by NNSF
(No.12171221) and Taishan Scholars Program for Young Experts of Shandong Province (tsqn202507265).
}

\begin{abstract}  For tube domains over   homogeneous  cones, the  weighted   Bergman spaces and weighted Bergman projections are well understood in terms of   
the Littlewood-Paley decomposition associated with   cones. In this paper, we generalize the theory to  tube domains  over smooth strongly convex cones $\Omega $, which are not
homogeneous in general. The main difficulty is the lack of algebraic tools, such as determinants used as weights and transitive automorphism  groups of   cones, which are used to 
construct   homogeneous 
  metrics   and to  reduce various estimates to those at a fixed point. However, the theory of smooth strongly convex
 cones allows us to   use  characteristic functions of the dual cones $\Omega^*$  as weights, Hessian metrics replacing     homogeneous    metrics,
local affine normalizations   instead of transitive automorphisms,  
     and   lattices with respect to    Hessian metrics   to construct the Littlewood-Paley decompositions, etc.
  We  establish   key 
 estimates: Gamma integral asymptotics and estimates for the analytic extension given by the Fourier-Laplace transform. Based on  these tools, 
  we  prove a weighted Paley-Wiener
theorem and formulas for   weighted Bergman kernels,  show  a theorem  of Shilov boundary value of
 weighted Bergman space  in  a  Besov space,  establish  the duality of Besov spaces, isomorphisms of Besov spaces  by generalized
wave operators,  and  boundedness and unboundedness     for the weighted Bergman projection.
\end{abstract}

\maketitle
\tableofcontents

  \section{Introduction} Let us recall   the  weighted mixed norm Bergman spaces and weighted Bergman projections  on tube domains $T_\Omega=\mathbb{R}^n+i\Omega$ over irreducible 
  symmetric cones $\Omega$, which are self-dual when endowed with   inner
products $(\cdot|\cdot)$ \cite{Faraut-Koranyi}.  Let $r$ be the rank of $ \Omega $ and $\Delta(x) $ be the Jordan algebra determinant   
  for $ x\in \Omega.$
A typical example is the light cone in $\mathbb{R}^n$ with $n\geqslant 3$, 
$\Omega:=\{y=(y_1,y')\in \mathbb{R}^n:y_1^2-|y'|^2>0,\;y_1>0\},$ which  is a symmetric cone  of rank $2$ with determinant given by the Lorentz
form $\Delta(y)=y_1^2-|y'|^2$. Another example is the cone 
  of positive definite symmetric $r\times r$-matrices,
which has rank $r$ and the usual determinant for matrices.
 The {\it weighted mixed norm Bergman space}  $A_{\nu}^{p,q}$ consists of holomorphic functions on $T_\Omega$  satisfying
\begin{equation*}
\| F\|_{L_{\nu}^{p,q}}
:= \left(
\int_{\Omega}
\|F(\cdot + iy)\|_p^q
\Delta^{\nu - n/r}(y) \, dy
\right)^{1/q}<\infty,
\end{equation*}
where $1 \leqslant p, q < \infty$
and $\nu \in \mathbb{R}$.
The usual Bergman space  $A^p$ is $A_{  n/r}^{p,p}$.
The  weighted  Bergman projection $P_\nu: L_\nu^2(T_\Omega)\rightarrow A_{\nu}^{2}$ is given   as
\begin{equation*}
P_\nu F(z)
= \int_{T_\Omega}
B_\nu(z - \overline{w}) F(w)
\Delta({\rm Im} w)^{\nu - n/r} \, dV(w),
\end{equation*}for $z, w \in T_\Omega,$
with the Bergman kernel given by
\begin{equation}\label{eq:Bergman0}
B_\nu(z - \overline{w})
 = c_\nu \int_\Omega e^{i(z - \overline{w} | \xi)} \Delta(\xi)^\nu \, d\xi,
\end{equation}
for some positive constants $c_\nu$  (cf., e.g.
\cite[Chapter XIII]{Faraut-Koranyi}).

In \cite{BekolleEtAl2004}, the authors constructed a special Littlewood-Paley decomposition adapted to the geometry of
     symmetric cones $\Omega$.
Denote by
$\mathcal{S}_{\Omega}$ the space of Schwartz functions $f $
with $\operatorname{supp} \hat{f}\subset  {\Omega}$, and decompose a function  $f\in\mathcal{S}_{\Omega}$ as
$ f=\sum_j f*\check{\psi}_j, $  where $ {\psi}_j$ are supported on suitable 'frequency balls' $B_j\subset\Omega$,  obtained from the homogeneous
structure of the cone via an invariant distance $d$ and a $d$-lattice
$\{\xi_j\}$.  There is a natural   family of Besov  spaces 
$B_{\nu}^{p,q}$,  whose elements
are   equivalence classes of tempered distributions  $f $
with $\operatorname{supp} \hat{f}\subset \overline{\Omega}$,  which have
finite seminorms
  \begin{equation*}
    \| f\|_{B_{\nu}^{p,q}} : =  \left(\sum_j \Delta^{-\nu}(\xi_j)\| f*\check{\psi}_j\|_p^q \right)^{1/q}<+\infty.
 \end{equation*}
Then, they   characterized  boundary values of holomorphic functions in $A_{\nu}^{p,q} $
      as distributions in the Besov spaces $B_{\nu}^{p,q} $, and studied the boundedness of the weighted Bergman projection $P_{\nu}$ in $L_{\nu}^{p,q}$ spaces.
     The theory can be generalized to  homogeneous Siegel domains of type II (cf. e.g. \cite{CP2021} \cite{CP2023} \cite{Nana2013}). Moreover, the sharp condition of
     indices $\nu,p,q$ was obtained for the boundedness of $P_{\nu}$   in $L_{\nu}^{p,q}$ over tube domains over
Lorentz cones  \cite{BekolleEtAl2001} \cite{BekolleEtAl2019} \cite{Nana2013}, with the help of the Bourgain-Demeter $l^2$-decoupling theorem \cite{Bourgain2015}. See
\cite{Bekolle2010}
\cite{Bekolle2020} \cite{Debertol05} \cite{Garrigos01} \cite{GMN} \cite{Nana2011} \cite{Nana2025} for more results about holomorphic function spaces on homogeneous Siegel
domains.

The purpose of this paper is to generalize the theory to
 tube domains $     T_\Omega    =   \mathbb{  R}^n+i\Omega  $ over  smooth strongly convex cones $\Omega$. We only consider $n\geq3$ in this paper, 
since every regular convex cone in $\mathbb{R}^2$ is equivalent to the first quadrant. After a fixed linear change of coordinates, a {\it smooth strongly convex cone} can be written 
as
\begin{equation}\label{eq:cone-over-D}
    \Omega       :=    \left\{        t(x,1):        x\in D,\ t>0    \right\},
\end{equation}
where $D\subset\mathbb{ R}^{n-1}$ is a bounded smooth   convex domain with positive definite
  second fundamental form.
  Since algebraic tools are not available   for nonhomogeneous convex cones, there are few works about analysis on nonhomogeneous Siegel
domains (cf. e.g.  \cite{Ricci04}  \cite{FGWW26}    \cite{WW24}).
     However,    Kor\'anyi \cite{K62}  in the 60s already  proved a Paley-Wiener
theorem   for the tube domain $T_\Omega$ over a regular   convex cone and found the expression of the Bergman kernel function:
 \begin{equation}\label{eq:Bergman-kernel}
  B(z,w) = \frac{1}{ \pi ^n} \int_{\Omega^*} e^{ i\langle \xi, z - \bar{w} \rangle} \frac { d\xi}{\Phi _{\Omega^*}(\xi) }
 \end{equation}
 for $z, w \in T_\Omega$, where  $\Omega^* $ is the dual cone of $\Omega$, and
  \begin{equation}\label{eq:char-function}
    \Phi_{\Omega^*}(\xi)    :=    \int_{\Omega }        e^{-\langle\xi, y \rangle}\,dy,
\end{equation}for $\xi\in\Omega^*$, is the Laplace transform of the indicator  function of $ \Omega $,  called the {\it
characteristic function} of  $\Omega^*$.  If comparing  with the   Bergman kernel \eqref{eq:Bergman0} in the symmetric  case, we see  that
    \begin{equation*} 
     \Delta_{\Omega^*}(\xi):=\Phi _{\Omega^*}(\xi)^{-\frac 2 n}
  \end{equation*}
   is    the generalization of  the Jordan algebra determinant  to the general case. The  Hessian of the {\it characteristic barrier}
$$  F_{\Omega^*}(\xi):=\log\Phi_{\Omega^*}(\xi), $$  
      is positive definite at every $\xi\in{\Omega^*}$,  and defines the {\it (characteristic) Hessian metric} on
  $\Omega^*$   by
\begin{equation}\label{eq:characteristic-metric}
g_{{\Omega^*}; \xi}(u,v)    :=    \langle H_\xi u,v\rangle,\qquad {where}\quad H_\xi:=\nabla^2F_{\Omega^*}(\xi),
\end{equation}for any $u,v\in \mathbb{R}^n$.
We denote by $d_{\Omega^*}$ the corresponding Riemannian distance, and by  $\{B_{\Omega^*}(\xi_j, \delta)\}$ the ball of radius $\delta$ under this  distance.
 Vinberg \cite{Vinberg}
  showed that for  a homogeneous convex  cone, the Hessian metric was invariant under the
automorphism group. So in the general case,  it is a natural generalization of the homogeneous   metric.

To construct the Littlewood-Paley
partition on the dual cone $\Omega^*$, let $\{\xi_j\} \subset\Omega^*$ be a $\delta$-lattice in the metric space $ ({\Omega^*} , d_{\Omega^*})$  with the Hessian
\eqref{eq:characteristic-metric}. Then, 
    balls $\{B_{\Omega^*}(\xi_j,\delta/2)\}$ are pairwise disjoint and $\{B_{\Omega^*}(\xi_j,2\delta)\}$ cover ${\Omega^*}$. Let $\{\psi_j\}$ be a smooth partition of unity
  subordinated to a fixed enlargement of this covering.  
 Such $\{\psi_j\}$ and $\{\xi_j\}$ are called an {\it admissible Littlewood-Paley system} (cf. Section 6.1 for the precise definition).
The  Littlewood-Paley decomposition is
\begin{equation}\label{eq:LP-Schwartz-convergence}
f = \sum_j f * \check{\psi}_j ,
\end{equation}for $f\in \mathcal{S}'_{\overline{\Omega^*}}(\mathbb{ R}^n) $  modulo 
  $ \mathcal{S}'_{\partial {\Omega^*}}(\mathbb{ R}^n)$,  where $\mathcal{S}'_{K}(\mathbb{ R}^n):=\{f\in \mathcal{S}' (\mathbb{ R}^n);\supp\widehat{ f}\subset K\}$. The Besov norm is 
  defined as
\begin{equation}\label{eq:Besov}
\|f\|_{B_\nu^{p,q}} :  = \left( \sum_j \Delta_{\Omega^*}(\xi_j)^{-\nu} \|f * \check{\psi}_j\|_p^q  \right)^{1/q}, 
\end{equation}
and the {\it Besov space} $B_\nu^{p,q} $ is the space of equivalence classes in $\mathcal{S}'_{\overline{\Omega^*}}/\mathcal{S}'_{\partial\Omega^*}$ with finite  norm.

In the symmetric   case, $\Omega $ is self-dual, i.e. $\Omega = \Omega^*$, and the Jordan algebra inverse  $y_j = \xi_j^{-1}$ naturally gives the {\it dual lattice}. But for the 
general convex
cone,
  $\Omega \ne \Omega^*$, and
  there is no algebraic inverse operation. However,
 the  {\it Legendre map} $\mathcal  L_{\Omega^*}:{\Omega^*}\longrightarrow (\Omega^* )^*=\Omega$ defined by
\begin{equation}\label{eq:duality-map}
       \mathcal L_{\Omega^*}(\xi):=-\nabla F_{\Omega^*}(\xi).
\end{equation} provides the natural duality.  We take $\{\mathcal{L}_{\Omega^*}(\xi_j)\}$ as the dual lattice. The gradient mapping $-\nabla F_{\Omega^*}$ has already been used in 
\cite{Nana2011} for homogeneous cones, which are not self dual in general.

  To construct corresponding metric on    $    \Omega $,
   we need   the
\emph{Legendre-Fenchel conjugate} of $F_{\Omega^*}$, 
 \begin{equation}\begin{aligned}\label{eq:Legendre-F}
 F_{\Omega }^\vee (y): = \sup_{\xi\in{\Omega^*}} \left\{ -\langle\xi, y\rangle -F_{\Omega^*}(\xi) \right\},
\end{aligned}\end{equation} to define
the weight
\begin{equation}\label{eq:Delta-primal-intro}
 \Delta_\Omega^\vee(y) := \exp\!\left(-\frac2nF_\Omega^\vee(y)-2\right) 
\end{equation} on $\Omega$.
  $F_{\Omega }^\vee $ also defines a Hessian metric on the   cone $\Omega$. We have to use $ F_{\Omega }^\vee$ and $\Delta_\Omega^\vee$ instead of more natural   $
  F_{\Omega } $ and $\Delta_\Omega $, respectively, because
  the  Legendre map  $\mathcal L_ {\Omega^*}$     is an
  isometry between these two  
Hessian metrics. Because of their applications in optimization and affine differential geometry,     characteristic functions of regular  convex
cones and  their Legendre-Fenchel conjugates   are now
well understood (cf. \cite{Barbaresco2014,Guler1996,Hildebrand2014,Ishi,Sasaki1985}).

 Another important ingredient  in the   symmetric  case  is the identity that the Laplace transform of a generalized power is also a generalized power (cf. \cite[p. 
 124]{Faraut-Koranyi}):
  \begin{equation}\label{eq:inverse}
    \int_{\Omega} e^{-(\xi | y)} \Delta_{\mathbf{s}}(\xi) \frac{d\xi}{\Delta(\xi)^{n/r}}= \Gamma_{\Omega}(\mathbf{s}) \, \Delta_{\mathbf{s}}(y^{-1}),
 \end{equation}
 where $\Delta_{\mathbf{s}}(x)$ is the generalized power function of $x \in \Omega$  for $\mathbf{s} = (s_1, s_2, \ldots, s_r) \in \mathbb{C}^r$, and
 $\Gamma_{\Omega}(\mathbf{s})$ is the gamma function in $\Omega$ defined from the generalized powers. Consider the  {\it Gamma integral}
\begin{equation}\label{eq:Gamma-integral-definition}
    I_\alpha(y)    :=    \int_{\Omega^*}        e^{-\langle\xi, y\rangle}dV_{\alpha}(\xi),\qquad {\rm where}\quad dV_{\alpha}(\xi):=  \Delta_{\Omega^* } (\xi)^\alpha\,d\xi,
\end{equation}
for $\alpha>-1$ and $y\in\Omega$. The following Gamma integral asymptotics play  an important role in various estimates in this paper.  From now on, we always assume that $T_\Omega$ 
is a tube domain   over a smooth strongly convex cone.

\begin{lem} \label{thm:Gamma-integral}  Let $n\geq3$. If $    \alpha>-1 $, then  $I_\alpha(y)    \approx    \Delta_\Omega^\vee(y)^{-\alpha-n/2}$ 
 for $ y\in\Omega, $ where the implicit constant  depends only on $\alpha$ and $\Omega$. It  also holds if we exchange 
$\Omega$ 
and $\Omega^*$.
\end{lem}

It is proved by using Sasaki's asymptotics of characteristic functions and his   method to estimate characteristic functions
\cite{Sasaki1985}.
Consequently, we have the following {\it  discrete Gamma estimate}
\begin{equation}\label{eq:discrete-Gamma}
    \sum_{j }        \Delta_{\Omega^*}(\xi_j)^\gamma    e^{-c\langle \xi_j,y\rangle}   \approx    \Delta_\Omega^\vee(y)^{-\gamma},    \qquad y\in\Omega,
\end{equation}
for fixed $\gamma>n^*:=\frac n2-1$ and $c>0$.

A function $f\in\mathcal D_{\Omega^*}:=     \{        f\in\mathcal S(\mathbb{ R}^n):        \supp\widehat f\Subset\Omega^*    \}$ has an {\it analytic extension} $ \mathcal E_0f$ on 
$T_\Omega$ by  the {\it Fourier-Laplace transform} of $\widehat{f}$:
\begin{equation}\label{eq:FL-extension-test}
    \mathcal E_0f( x+iy)    :=\frac 1{(2\pi)^n}    \int_{\Omega^*}        e^{i\langle \xi, x+iy\rangle}  \widehat{f}(\xi)\,d\xi,    \qquad  x+iy\in T_\Omega.
\end{equation}
The mixed $(p,q)$-norm was introduced in \cite{BekolleEtAl2001} to describe the behavior of the oscillation in $x$ variables and decay in $y$ variables  of holomorphic functions,  as indicted by  \eqref {eq:FL-extension-test}. Define
\begin{equation}\label{eq:L-p-q}
\|F\|_{L_\nu^{p,q}(T_\Omega)} = \left( \int_\Omega \|F(\cdot + iy)\|_p^q d\mu_{\nu-\frac n2} (y) \right)^{1/q}, \quad {\rm where }\quad d\mu_{\nu-\tfrac n2} (y):=    
\Delta_\Omega^\vee(y)^{\nu-\tfrac n2}\,dy,
\end{equation} for $1\le p,q<\infty$ and $\nu\in\mathbb{ R}$.
The   {\it weighted Bergman space} $A_\nu^{p,q}(T_\Omega)$ is the closed subspace of $L_\nu^{p,q}(T_\Omega)$ consisting of holomorphic functions with finite norm   
\eqref{eq:L-p-q}.
Denote $L_\nu^2(T_\Omega):=L_\nu^{2,2}(T_\Omega) $ and $A_\nu^2(T_\Omega):=A_\nu^{2,2}(T_\Omega)$.

Recall that the Fourier-Laplace transform of a compactly supported distribution is a well-defined holomorphic function \cite[Theorem 7.1.14]{Hormander}.
For a  Besov class $f\in B_\nu^{p,q}$,  since the Fourier transform of  the $L^p$ function $f*\check{\psi}_j$ is  a compactly supported distribution,  the  analytic extension  
$\mathcal{E}_0(f*\check{\psi}_j)$   is well-defined (cf. \eqref{eq:E-one-block}). We can define the analytic extension  of $f$ as 
\begin{equation}\label{eq:FL-extension} \mathcal Ef( x+iy):=\sum_j \mathcal{E}_0\left(f*\check{\psi}_j\right)( x+iy),
\end{equation} 
which  converges  locally uniformly on $T_\Omega$  under the condition of indices in Theorem \ref{thm:boundary-values}.

 \begin{thm} {\rm (Shilov boundary values of $A_\nu^{p,q}(T_\Omega)$)}
\label{thm:boundary-values}
Assume  $n\geq3$ and  $\nu>n^*,$    $    1\le p<\infty,$ $    1\le q<\widetilde q_{\nu,p}$ where $\widetilde q_{\nu,p}=         \tfrac{\nu+n^*}{   {n}/(2p')-1  }$ if ${n}/(2p')>1$ and $\widetilde q_{\nu,p} =+\infty$ if ${n}/(2p')\leq1$.   For every  $F\in A_\nu^{p,q}(T_\Omega) $,  
there exists a unique
$f\in B_\nu^{p,q} $, identified with its canonical tempered representative, such that
$    F=\mathcal Ef $ on  $ T_\Omega$ and satisfies
\\
(1) $    \|f\|_{B_\nu^{p,q}}    \le C\|F\|_{A_\nu^{p,q}(T_\Omega)}   $ for some constant $C>0$;
\\
(2) as $y
 \rightarrow 0$, $ y\in\Omega$, $F(\cdot+iy) \longrightarrow f$
   both in $\mathcal S'(\mathbb{ R}^n)$  and $B_\nu^{p,q}$.
\end{thm}

 The construction  of  boundary values is based on  the following  weighted Paley-Wiener theorem.

\begin{thm} \label{thm:weighted-PW} Let $\nu>n^*$. (1)  {\rm(Weighted Paley-Wiener theorem)}
A holomorphic function $F$ belongs to
$A_\nu^2(T_\Omega)$ if and only if there exists a unique  $g\in L^2(\Omega^*, M_\nu(\xi)\,d\xi)$ such that
\begin{equation}
\label{eq:weighted-PW-representation}
F(z)=\frac 1{(2\pi)^n} \int_{\Omega^*}e^{i\langle\xi,z\rangle}g(\xi)\,d\xi, \qquad z\in T_\Omega,
\end{equation} where $e^{-\langle \cdot,y\rangle}g\in  L^1\cap L^2(\Omega^* ) $ for $y\in \Omega$, and
\begin{equation}\label{eq:Mnu-def}
    M_\nu(\xi)    :=\int_\Omega e^{-2\langle \xi,y\rangle}d\mu_{\nu-\frac n2} (y),    \qquad {\rm for}\quad \xi\in\Omega^*.
\end{equation}Moreover,  $F= \mathcal{E}_0\check{g}$ with $\check{g}\in B_\nu^{2,2}$ and  satisfies 
\begin{equation}\label{eq:weighted-PW-id} \|F\|_{A_\nu^2(T_\Omega)}^2 = (2\pi)^{-n } \|g \|^2 _{ L^2(\Omega^*, M_\nu (\xi)\,d\xi)},
\end{equation}

(2)  The orthogonal Bergman projection $P_\nu$    from $L_\nu^2 $ to $A_\nu^2(T_\Omega)$ has the
  kernel 
\begin{equation}\label{eq:weighted-Bergman-kernel}
 B_\nu(z,w): = \frac 1{(2\pi)^n}  \int_{\Omega^*} e^{i\langle\xi, z-\overline w\rangle}\frac {d\xi}{ M_\nu(\xi) },
\end{equation} for $ z,w\in T_\Omega $, called 
 the  {\it weighted Bergman kernel}.
\end{thm}
As the  analytic extension  $  f\mapsto \mathcal E_0f( \cdot+iy)$ in \eqref{eq:FL-extension-test} for fixed $y$ is a  Fourier multiplier  with symbol  $e^{-\langle \cdot, y  
 \rangle} \chi_{\Omega^*}(\xi) $, by formula \eqref{eq:weighted-Bergman-kernel}, the   Bergman projection $P_\nu$ is essentially a Fourier multiplier with symbol $e^{-\langle\xi, y   \rangle} M_\nu(\xi)^{-1}\chi_{\Omega^*}(\xi)$ for   fixed $y$. The associated Fourier multiplier $\square_\beta$ with symbol $ M_\beta(\xi)^{-1} \chi_{\Omega^*}(\xi)$  also plays 
 an important role, called the {\it generalized wave operator}.

\begin{thm} \label{thm:besov-properties}
Assume  $n\geq3$,  $\nu > n^*$ and $1 \le p, q < \infty$. Then,
\\
 (1) 
$B_\nu^{p,q}$ is a Banach space and independent of    the choice of  
 admissible Littlewood-Paley systems;
\\ (2) For every $\beta>n^*$,
$\square_\beta : B_\nu^{p,q} \to B_{\nu +\beta q}^{p,q}$ is an isomorphism of Banach spaces;
\\  (3) 
if $p, q > 1$, then $(B_\nu^{p,q})^*$ is isomorphic to
$B_{-\nu q'/q}^{p',q'}$,
where $1/p + 1/p' = 1$ and $1/q + 1/q' = 1$. 
\end{thm}
\begin{thm} \label{thm:Bergman projection}
Assume  $n\geq3$, $\nu > n^*$ and $1< p<\infty$. Let $ q_\nu:=\tfrac{\nu+ n^*}{n^*}$, $ q_{\nu,p}: = \min\{p,p'\}q_\nu$ and $q_{\nu,p}'$   the conjugate of  $q_{\nu,p}$. Then, 
\\
(i) the weighted Bergman projection $P_\nu$   is bounded in $L_\nu^{p,q}$ for all $1< p<\infty$ and
$q_{\nu,p}' < q < q_{\nu,p}$; 
\\
(ii) $P_\nu$ does not admit bounded extensions to $L_\nu^{p,q}$ when
  $1< p\le 2$ and $q\ge q_{\nu,p}$ or   $2<p<\infty$ and $q\ge \min\{2q_{\nu }, \widetilde{q}_{\nu,p}\}$.
\end{thm}

 The most technical part in the proofs of these theorems is     to establish estimates for  various Fourier multipliers. To estimate the action of multipliers on a Besov class $f$, we only need to estimate their action on 
Littlewood-Paley block $f*\check{\psi}_j$, because of Littlewood-Paley decomposition \eqref{eq:LP-Schwartz-convergence}. So it is enough to estimate the decay for kernels of localized  multipliers with symbols $\chi_j $, $e^{-\langle \cdot, y  
 \rangle} \chi_j $ and  $ M_\beta ^{-1} \chi_j  $, etc. (cf. \eqref{eq:E-one-block}), where $\chi_j $ is supported in a small Hessian ball centered at $\xi_j$ with $\chi_j =1 $ on supp 
 ${\psi}_j$. The decay estimates for kernels of multipliers  follows from the smooth modulus of their symbols, which are proved by using local affine normalizations (cf. Section 
 6-8), instead of   transitive automorphisms that  
 reduce various 
estimates to those at a fixed point in the symmetric case. For example, the decay estimate  for kernel of $e^{-\langle \cdot, y  
 \rangle} \chi_j $ implies
\begin{equation*} 
    | \mathcal{E}_0\left(f*\check{\psi}_j\right)( x+iy) |    \le    C\|f*\check{\psi}_j\|_p   \Delta_{\Omega^*}(\xi_j)^{\frac n{2p}}    e^{-c\langle \xi_j, y\rangle}.
\end{equation*}Then,  $\sum_j | \mathcal{E}_0\left(f*\check{\psi}_j\right)( x+iy) |$  is controlled by $\|f\|_{ B_\nu^{p,q} }$,  and so \eqref{eq:FL-extension} converges to a 
holomorphic function.   The condition of indices in Theorem \ref {thm:boundary-values}
 is exactly the one under which we can apply   discrete Gamma estimate to estimate this sum (cf. Theorem
\ref{prop:FL-extension-pointwise}).

In Section 2, we collect basic facts about the characteristic function of $\Omega^*$,  the  Hessian metric,  the  Legendre map and
 local metric geometry  of the  Hessian metric on smooth strongly convex cones, including   Dikin ellipsoids,  metric lattices and
essential  constancy of various quantities on Hessian balls of  
small radius. In Section 3, we give the boundary behavior  of the  Hessian metric by calculating the Hessian of $F_{\Omega^*}$ and using
   Sasaki-Yagi's boundary asymptotics of the characteristic function. In Section 4, Gamma integral asymptotics are established.  In
Section 5,  we prove the weighted Paley-Wiener theorem,  the expression for the weighted Bergman kernels, and the discretization of 
   mixed Bergman norms. In Section 6, we construct the  anisotropic
   Littlewood-Paley decomposition of the frequency cone  $\Omega^*$. In Section 7, Theorem \ref{thm:besov-properties} for Besov spaces is proved. In Section 8,  the
   boundary value  theorem of weighted   Bergman spaces   is proved. In Section 9, we establish Theorem \ref{thm:Bergman projection}  about the 
   boundedness or unboundedness of the weighted Bergman projection
   in $L_\nu^{p,q}$. In the appendix, we collect necessary facts about  smooth strongly convex cones that we will use, including self-concordant barriers,  Legendre mappings and 
   dual cones etc.

  \section{Characteristic function,   Hessian metric and Legendre duality } The most important property of the characteristic barrier
  $F_{\Omega^*}  $   is  that it is an
  $n$-logarithmically
   homogeneous self-concordant barrier \eqref{eq:self-concordant} by Theorem \ref{thm:self_concordant}, which implies its Hessian changes slowly with respect to the  Hessian metric. 
   The Hessian 
   metric is a good metric for studying analysis  on   tube domains  over smooth strongly convex
cones, because  important quantities like $\Delta_{\Omega^*}(\xi )$,  $ \langle\xi, y \rangle $ and  the  Hessian metric itself etc. change slowly under this metric.
\subsection{Definition and   basic facts} An open convex cone $\Omega\subset \mathbb{R}^n$ is called \emph{regular} if
      $ty\in\Omega$ whenever $y\in\Omega$ and $t>0$, $y_1+y_2\in\Omega$ whenever $y_1,y_2\in\Omega$,  and $\Omega$ contains no affine line. Its open dual cone 
$    \Omega^*    :=    \left\{        \xi\in\mathbb{ R}^n:        \langle \xi, y\rangle>0        \quad\text{for every }        y\in\overline{\Omega}\setminus\{0\}
    \right\} $, 
 is   again a regular  convex cone. The integral \eqref{eq:char-function} is finite for every $\xi\in{\Omega^*}$ by the following elementary lemma.

\begin{lem}\cite[Lemma 1]{K62}\label{lem:cone-compact}
   If $\Omega$ is a regular   convex cone and $K\Subset\Omega$ is a compact set, then
there exists a number $c_0> 0$ such that $\langle \xi, x  \rangle > c_0 |\xi|$ for all $ x \in K$ and $ \xi\in \Omega^*$.
\end{lem}

The following elementary identities will be used frequently.
\begin{prop}\label{prop:homogeneity-identities} Let $\Omega $ be a regular   convex cone. Then, $\Phi_{\Omega^*} ,    F_{\Omega^*}\in C^3(\Omega^*)$ and satisfy the homogeneity 
relations:
 \begin{align}\label{eq:Delta-homogeneity}
 \Phi_{\Omega^*}(t\xi )        &=t^{-n}\Phi_{\Omega^*}(\xi ),       \qquad    F_{\Omega^*}(t\xi )         =F_{\Omega^*}(\xi )-n\log t,        \qquad    \nabla
 F_{\Omega^*}(t\xi )         =t^{-1}\nabla F_{\Omega^*}(\xi ),       \\    H_{t\xi }        &=t^{-2}H_\xi ,        \qquad \qquad    \Delta_{\Omega^*}(t\xi )
 =t^2\Delta_{\Omega^*}(\xi ),\label{eq:homogeneity-identities2}
           \end{align} for
every $\xi \in\Omega^*$ and $t>0$.
Moreover,
\begin{equation}\label{eq:Euler-identities}
    \langle\nabla F_{\Omega^*}(\xi ),\xi \rangle=-n,    \qquad    H_\xi \xi =-\nabla F_{\Omega^*}(\xi ),    \qquad    \langle H_\xi \xi ,\xi \rangle=n.
\end{equation}
\end{prop}

\begin{proof} $\Phi_{\Omega^*} ,    F_{\Omega^*}\in C^3(\Omega^*)$, since $F_{\Omega^*}$ is a self-concordant barrier on $\Omega^*$ by Theorem
\ref{thm:self_concordant} (2). In fact, they are easily checked to be $ C^\infty $ by Lemma \ref{lem:cone-compact}. By changing variables $y'=ty$ in
\eqref{eq:char-function},  
\begin{equation*}
\begin{aligned}
    \Phi_{\Omega^* }(t\xi )    &=    \int_{\Omega }e^{-t\langle \xi ,y\rangle}\,dy=    t^{-n}    \int_{\Omega }e^{-\langle \xi ,y'\rangle}\,dy'    =
    t^{-n}\Phi_{\Omega^*}(\xi ),
\end{aligned}
\end{equation*}
which proves the first one in \eqref{eq:Delta-homogeneity}. The second  one in  \eqref{eq:Delta-homogeneity} follows by the first one. The remaining homogeneity
relations follow by differentiation.

By differentiating the second  identity in  \eqref{eq:Delta-homogeneity} with respect to $t$ at $t=1$, we get
the first identity in \eqref{eq:Euler-identities}, while
differentiating the third  one in  \eqref{eq:Delta-homogeneity} with respect to $t$ at $t=1$, we get
 the second  one in \eqref{eq:Euler-identities}.
\end{proof}

For two column vectors $v_1,  v_2\in \mathbb{R}^n$, 
denote by $v_1\otimes v_2$   the matrix $v_1  v_2^t$.

\begin{prop}\label{prop:Hessian-covariance} For $\xi\in\Omega^*$, define a probability measure   $d\mu_\xi (y)    :=    \frac{e^{-\langle \xi ,y\rangle}}
{\Phi_{\Omega^*}(\xi )}\,dy$ on $ \Omega$. Then,
\begin{equation}\label{eq:gradient-expectation}  \begin{split}
   \    H_\xi    &=    \int_{\Omega }        (y-m_\xi )\otimes(y-m_\xi )        \,d\mu_\xi (y),\qquad {\rm where}\quad   m_\xi := -\nabla F_{\Omega^* }(\xi )
   =\int_{\Omega}y\,d\mu_\xi (y) .
   \end{split}\end{equation}
In particular, $H_\xi $ is positive definite at every $\xi \in{\Omega^* }$.
\end{prop}
\begin{proof} Since we can 
  take derivatives of \eqref{eq:char-function} under integral sign by Lemma \ref{lem:cone-compact}, we get
$    \nabla\Phi_{\Omega^*}(\xi )    =    -\int_{\Omega }        y e^{-\langle \xi ,y\rangle}\,dy $,
    $\nabla^2\Phi_{\Omega^*}(\xi )    =    \int_{\Omega }        y\otimes y\,        e^{-\langle \xi ,y\rangle}\,dy,$ and 
 \begin{equation*} \nabla^2\log\Phi_{\Omega^*}    =     {\nabla^2\Phi_{\Omega^*}}/{\Phi_{\Omega^*}}    -    \nabla\Phi_{\Omega^*}\otimes\nabla\Phi_{\Omega^*}/\Phi_{\Omega^*}^2 .
 \end{equation*}  \eqref{eq:gradient-expectation} follows.
If $\mathbb R^n\ni h\neq0$, then
$    \langle H_\xi h,h\rangle    =    \int_{\Omega }     \langle y- m_\xi,h\rangle  ^2  d\mu_\xi (y).$
It vanishes only if $\langle y,h\rangle$ is constant on
$\Omega $. It is impossible
unless $h=0$, since $\Omega $ has nonempty interior, and the measure   $d\mu_\xi (y)$ has positive density on $  \Omega$. Hence, $H_\xi$ is positive definite.
\end{proof}

\begin{prop}\label{prop:Legendre-duality}
   For
$y=\mathcal L_{\Omega^*}(\xi)$,  we have
\begin{align}
 \langle \xi ,y \rangle&=n, &\mathcal L_{\Omega^*}(t\xi)&=t^{-1}\mathcal L_{\Omega^*}(\xi), \label{eq:Legendre-basic}\\
 F_\Omega^\vee(y)&=-F_{\Omega^*}(\xi)-n, &\nabla F_\Omega^\vee(y)&=-\xi,
 \label{eq:Legendre-function}\\
 K_y:=\nabla^2F_\Omega^\vee(y)&=H_\xi^{-1}, &\Delta_\Omega^\vee(y)&=\Delta_{\Omega^*}(\xi)^{-1}.\label{eq:Legendre-Hessian}
\end{align} 
Moreover, The Legendre map $\mathcal L_{\Omega^*}$ is a  $C^2$ isometry
$ (\Omega^*,g_{\Omega^*})\longrightarrow(\Omega,g_\Omega)$, where $ g_{\Omega;y}(u,v):=\langle K_yu,v\rangle $ is the    dual Hessian metric  on $\Omega $.
In particular, for $t>0$, 
\begin{align}\label{eq:primal-homogeneity}
 K_{ty}&=t^{-2}K_y,  &\Delta_\Omega^\vee(ty)&=t^2\Delta_\Omega^\vee(y),\qquad  \nabla F_\Omega^\vee(ty) = t^{-1}\nabla F_\Omega^\vee( y),
\\ \label{eq:primal-Euler-identities}
 \langle\nabla F_\Omega^\vee(y),y\rangle&=-n,  & K_y y&=-\nabla F_\Omega^\vee(y), \qquad \langle K_y y,y\rangle =n.
\end{align}
\end{prop}

\begin{proof}\eqref{eq:Legendre-basic} follows from Proposition  \ref{prop:homogeneity-identities}. $\mathcal L_{\Omega^*}$ to be a $C^2$ diffeomorphism and 
\eqref{eq:Legendre-function}-\eqref{eq:Legendre-Hessian} follows
from
 Corollary \ref{thm:legendre}, except for the last one in \eqref{eq:Legendre-Hessian}, and
\begin{equation*}
 \Delta_\Omega^\vee(y) = e^{-2(-F_{\Omega^*}(\xi)-n)/n-2} =e^{2F_{\Omega^*}(\xi)/n} =\Delta_{\Omega^*}(\xi)^{-1},
\end{equation*}by  definition and  the first identity in \eqref{eq:Legendre-function}.
Since $\nabla\mathcal L_{\Omega^*}(\xi)=-H_\xi$ by definition,  we get
\begin{equation*}
 g_{\Omega;y}(\nabla\mathcal L_{\Omega^*}u,\nabla\mathcal L_{\Omega^*}v)
 =\langle H_\xi^{-1}H_\xi u,H_\xi v\rangle
 =\langle H_\xi u,v\rangle= g_{\Omega^*;\xi}( u, v).
\end{equation*}
The homogeneity in \eqref{eq:primal-homogeneity} is obtained from  the homogeneity in \eqref{eq:Delta-homogeneity}-\eqref{eq:homogeneity-identities2} by  Legendre map, e.g.
\begin{equation*}
   \Delta_\Omega^\vee(ty)=  \Delta_{\Omega^*}(\mathcal L_{\Omega^*}^{-1}(ty) )^{-1}
 =\Delta_{\Omega^*}(t^{-1}\xi )^{-1}=t^2\Delta_{\Omega^*}(\xi)^{-1}=t^2\Delta_\Omega^\vee(y).
\end{equation*}
 \eqref{eq:primal-Euler-identities} follows from differentiating $F_\Omega^\vee(ty)=F_\Omega^\vee(y)-n\log t$ and the last one in \eqref{eq:primal-homogeneity} 
\end{proof}

 \begin{rem}
    The Legendre map is naturally connected to $F_\Omega^\vee$, not to $F_{\Omega }$. These two   barriers may be
   different in general, although they coincide up to a constant for   symmetric cones.
 \end{rem}

\subsection{Dikin ellipsoids and  Hessian  metric balls}
Define the {\it infinitesimal metric} $    \|h\|_\xi    :=    \langle H_\xi h,h\rangle^{1/2} $ for $\xi\in{\Omega^*}$. The {\it Dikin ellipsoid} is defined as
$$     E_\xi (r)    :=    \{\xi +h:\|h\|_\xi <r\}.$$ 
 It is the image of the   Euclidean ball $B(0,r)$ under the affine map
$    u\rightarrow \xi  +H_{\xi  }^{-1/2}u$, where the matrix  $H_{\xi  }^{-1/2}$ exists since $H_\xi$ is symmetric and  positive definite by Proposition 
\ref{prop:Hessian-covariance}.

\begin{lem}\label{lem:metric-Dikin-comparison}  Let $\Omega $ be a regular open convex cone. Then,
  (1)   $    E_\xi (1)\subset{\Omega^* } $ and  if $\|h\|_\xi\le r<1$, 
\begin{equation}\label{eq:Dikin-Hessian-comparison}
 (1-r)^2H_\xi\le H_{\xi+h}\le(1-r)^{-2}H_\xi ;
\end{equation}
 
(2) $e^{-2d_{\Omega^* }(\xi,\eta)}H_\xi\le H_\eta\le e^{2d_{\Omega^* }(\xi,\eta)}H_\xi $ for $\xi,\eta \in\Omega^* $;
 
(3) For every $0< \rho\le 1/4$ and  every  $\xi \in{\Omega^*} $,
\begin{equation}\label{eq:metric-Dikin-balls}
    E_\xi \left( 2 \rho/3\right)     \subset     B_{\Omega^*}(\xi ,\rho)     \subset     E_\xi \left( 3\rho /2\right).
\end{equation}
Consequently, $     |B_{\Omega^*}(\xi ,\rho)|_{g_{\Omega^*}}     \approx \rho^n, $ uniformly in $\xi \in{\Omega^*}$.
\end{lem}

\begin{proof} (1) Since $F_{\Omega^*}$ is a  $n$-logarithmically
   homogeneous self-concordant barrier, by Theorem \ref{thm:self_concordant}, we can apply Theorem \ref{thm:self_concordant-Dikin}   to
get   $E_\xi(1)\subset\Omega^*$ and  if $\|h\|_\xi\le r<1$, \eqref{eq:Dikin-Hessian-comparison} holds.

(2)
Consider a piecewise  $C^1$ curve $\gamma(t)$, $t\in [0,1]$, connecting $\xi$ and $\eta$. Denote length $\ell(t):=\int_0^t\|{\dot\gamma(s)}\|_{\gamma(s)}\,ds$. Then,  the
mixed $3$-order estimate \eqref{eq:3-order-estimate} for $F_{\Omega^*}$ for $u=\dot\gamma(t)$ and $v\in \mathbb{R}^n$ can be rewritten as
\begin{equation*}
  \left|\frac d{dt}\ln\left\langle H_{\gamma(t)}v,v\right\rangle\right| \le 2\|\dot\gamma(t)\|_{\gamma(t)}.
\end{equation*}By integration over $[0,t]$, we get
$   \langle H _{\gamma(t)} v,v\rangle \le e^{2 \ell(t)}\langle H_{\xi}v,v\rangle.$
Now letting $t=1$ and taking the infimum over all such curves, we get 
$ H_\eta\le e^{2d_{\Omega^* }(\xi,\eta)}H_\xi.$ 
 Exchanging $\xi$ and $\eta$, we get the result.

(3) The inclusions \eqref{eq:metric-Dikin-balls} follow  from the claim that for any $ \rho>0$, \begin{equation}\label{eq:Dikin-Hessian-comparison2}
  E_\xi(1-e^{-\rho})\subset B_{\Omega^*}(\xi,\rho)\subset E_\xi(e^{ \rho}-1),
\end{equation}   since  $e^{ \rho}-1< 3 \rho/2 $,  $1-e^{ -\rho}> 2 \rho /3 $ for  $0<\rho\le 1/4$. Let $r=\|\eta-\xi\|_\xi<1$ and curve $\gamma_0(t)=\xi+t(\eta-\xi)$, $t\in [0,1]$. 
We have
$ \|\eta-\xi\|_{\gamma_0(t)}\leq \|\eta-\xi\|_{\xi}/(1-tr) \le\frac{r}{1-tr}$  by \eqref{eq:Dikin-Hessian-comparison},  and so
\begin{equation*}
   d_{\Omega^*}(\xi,\eta)\le\int_0^1 \|\dot\gamma_0(t)\|_{\gamma_0(t)}\,dt\le\int_0^1\frac{r}{1-tr}\,dt=-\log(1-r).
\end{equation*}The left inclusion  in \eqref{eq:Dikin-Hessian-comparison2} follows. Applying the firts inequality in  (2)  with $\eta=\gamma(t)$,    we get
\begin{equation*}
\|\eta-\xi\|_\xi=\left \|\int_0^1\dot\gamma(t)\,dt\right\|_\xi\le\int_0^1  \|\dot\gamma(t)\|_\xi\,dt\le\int_0^1 e^{ \ell(t)}\|\dot\gamma(t)\|_{\gamma(t)}\,dt=e^{
\ell(1)}-1,
\end{equation*}by using  Minkowski's inequality. Now taking the infimum over all such curves, we get $\|\eta-\xi\|_\xi\le e^{
d_{\Omega^*}(\xi,\eta)}-1$, i.e. $B_{\Omega^*}(\xi,\rho)
\subset E_\xi(e^{ \rho}-1)$. The claim \eqref{eq:Dikin-Hessian-comparison2} is proved.

By \eqref{eq:Dikin-Hessian-comparison},
$    \det H_\eta \approx \det H_\xi$ for $\eta\in E_\xi (  3 \rho /2 )$. Moreover,
$    |E_\xi (r)|    =    \omega_n r^n(\det H_\xi )^{-1/2} $ and so 
\begin{equation*}
   |B_{\Omega^*}(\xi ,\rho)|_{g_{\Omega^*}}    =    \int_{B_{\Omega^*}(\xi ,\rho)}\sqrt{\det H_\eta}\,d\eta \approx \rho^n    \sqrt{\det H_\xi }\,(\det H_\xi )^{-1/2}
   \approx \rho^n,
\end{equation*}where $ \omega_n$ is the Euclidean volume of the unit ball. The lemma is proved.
\end{proof}

The characteristic weight is essentially constant on Hessian metric balls of   small radius.

\begin{lem}\label{lem:Delta-local-comparability}
There exists an absolute constant $C \ge1$ such that if $   d_{\Omega^*}(\xi ,\eta)\le 1$, then
$    C ^{-1}\Delta_{\Omega^*}(\xi )     \le    \Delta_{\Omega^*}(\eta)    \le    C \Delta_{\Omega^*}(\xi ).$
\end{lem}

\begin{proof}
Note that  \begin{equation*}
    |\nabla F_{\Omega^*}(\xi )[h]|=|\langle H_\xi \xi,h\rangle|    \le  |\langle H_\xi \xi,\xi\rangle|^{\frac 12}|\langle H_\xi h,h\rangle|^{\frac 12} =\sqrt
    n\|h\|_\xi.
 \end{equation*} by   \eqref{eq:Euler-identities} and Cauchy-Schwarz inequality. For   a piecewise $C^1$ curve $\gamma$ joining $\xi $ to $\eta$, we have
  \begin{equation*}\begin{aligned}
    |F_{\Omega^*}(\eta)-F_{\Omega^*}(\xi )|    &\le   \int_0^1    \Big    |\nabla F_{\Omega^*}(\gamma(t))[\dot\gamma(t)]\Big |\,dt \le    \sqrt{n}   \int_0^1
    \|\dot\gamma(t)\|_{\gamma(t)}\,dt.
\end{aligned} \end{equation*}
 Taking the infimum over all such curves, we get $    |F_{\Omega^*}(\eta)-F_{\Omega^*}(\xi )|    \le    \sqrt{n}\,d_{\Omega^*}(\xi ,\eta).$
Since $    \log\Delta_{\Omega^*}=-\frac2nF_{\Omega^*},$ the conclusion follows.
\end{proof}

\subsection{$\delta$-lattices}
 A family $\{\xi_j\}_{j=1}^\infty$ of points in ${\Omega^*}$ is called a {\it $\delta$-lattice} if   the balls $\{B_{\Omega^*}(\xi_
j,\delta/2)\}_{j=1}^\infty$ are pairwise
    disjoint  and     ${\Omega^*}=\bigcup_j B_{\Omega^*}(\xi_ j,2\delta).$

\begin{lem}\label{lem:lattice-existence}
For   $0<\delta<1/4$, there exists a $\delta$-lattice $\{\xi_ j\} $ in ${\Omega^*}$.
Moreover, for every fixed $A>0$   such that $(2A+1)\delta<1/4$, there exists $N_A<\infty$ such that for every $j$,
\begin{equation}\label{eq:finite-overlap}
    \#\left\{k:        B_{\Omega^*}(\xi_ k,A\delta)        \cap        B_{\Omega^*}(\xi_ j,A\delta)        \neq\varnothing    \right\}    \le N_A.
\end{equation}
\end{lem}
\begin{proof}
Choose a maximal $\delta$-separated subset of the metric space $({\Omega^*}, d_{\Omega^*})$. Since ${\Omega^*}$ is separable, the lattice can be chosen countable.
 Then, the balls of radius $\delta/2$ are pairwise disjoint, and
maximality implies that the
balls of radius $\delta$, hence also those of radius $2\delta$, cover ${\Omega^*}$.

To prove \eqref{eq:finite-overlap}, suppose that $    B_{\Omega^*}(\xi_ k,A\delta)    \cap    B_{\Omega^*}(\xi_ j,A\delta)    \neq\varnothing.$
Then, we must have $    B_{\Omega^*}(\xi_ k,\delta/2)$ $    \subset    B_{\Omega^*}(\xi_ j,(2A+1)\delta).$
  By Lemma \ref{lem:metric-Dikin-comparison}, the   volumes of $    B_{\Omega^*}(\xi_ k,\delta/2)  $'s  with respect to $g_{\Omega^*}$ are  uniformly  bounded 
below, while the   volumes of
 $B_{\Omega^*}(\xi_ j,(2A+1)\delta) $'s are uniformly   bounded. Hence,  only finitely many such $k$ can occur, with a bound independent of
$j$.
\end{proof}

Fix $0<\delta<10^{-3}$. Recall that for  a $\delta$-lattice  $\{\xi_ j\} $   in ${\Omega^*}$,
$   y_j    :=    \mathcal  L_{\Omega^*}(\xi_ j)      $
is   the \emph{Legendre dual lattice} associated with $\{\xi_ j\}$.
Because $\mathcal  L_{\Omega^*}$ is an isometry,  the family $\{y_j\}$ is also a $\delta$-lattice in $(\Omega ,d_{\Omega })$.  The finite intersection property \eqref{eq:finite-overlap} also holds for the balls $B_{\Omega
}(y_j,A\delta)$.

The function  $  \langle \xi_j , \cdot\rangle  $  
is also essentially constant     in $B_{\Omega }(y_j,1/4)$.
\begin{lem}\label{lem:pairing-on-frequency-ball}
$\frac{ n}2 \le\langle \xi_ j,y\rangle\le\frac{3n}2$  if $    d_{\Omega }(y,y_j)<  1/4.$
In particular, $    e^{-\langle \xi_ j,y\rangle}    \approx  1$
uniformly in $j$ and $y\in B_{\Omega }(y_j,1/4)$.
\end{lem}

\begin{proof}
Let $    y=\mathcal  L_{\Omega^*} (\xi).$ By the isometry property,
$ d_\Omega(y,y_ j) =d_{\Omega^*}(\xi,\xi_j)  <1/4.$
Choose a piecewise smooth curve $\gamma$ from $\xi_ j$ to $\xi$.  Since $   \nabla\mathcal  L_{\Omega^*}(\gamma(t))=-H_{\gamma(t)}, $   we have
 \begin{equation}\label{eq:curve-L}
    \left|        \frac{d}{dt}        \langle \xi_ j,\mathcal  L_{\Omega^*}(\gamma(t))\rangle
    \right|=\left| \left\langle \xi_ j,H_{\gamma(t)}\dot\gamma(t)\right\rangle\right|     \le    \|\xi_ j\|_{\gamma(t)}     \|\dot\gamma(t)\|_{\gamma(t)},
 \end{equation}
  by the Cauchy-Schwarz inequality. On the other hand, $    \|\xi_ j\|_{\gamma(t)}    \le   e^{  \ell(t)}\|\xi_ j\|_{\xi_ j} =   n^{\frac
  12} e^{  \ell(t)}$ by Lemma
\ref{lem:metric-Dikin-comparison} (2) and \eqref{eq:Euler-identities}. Therefore, by integration of \eqref{eq:curve-L} over $(0,1)$, we get
\begin{equation*}
    \left| \langle \xi_ j,y\rangle -\langle \xi_ j,y_j\rangle \right|      \le\int_0^1\|\xi_j\| _{\gamma(t)}\|\dot\gamma(t)\|_{\gamma(t)}\,dt \le\sqrt
    n\int_0^{1}e^ {\ell(t)}  \ell'(t)\,dt
=\sqrt n(e^{\ell(1)}-1) .\end{equation*}
Since $\langle \xi_ j,y_j\rangle=n$ 
by \eqref{eq:Legendre-basic}, by taking the infimum over all such curves, we get  $\frac{ n}2 \le\langle \xi_ j,y\rangle\le\frac{3n}2$.  
\end{proof}

\section{Boundary behavior  of   Hessian metric}

\subsection{Hessian formula}
 Assume
$0\in D$.
Define the {\it (projective) dual domain}
\begin{equation}\label{eq:projective-dual-D}
    D^*    :=    \left\{x\in\mathbb{ R}^{n-1}:        1+\langle x,u\rangle>0        \quad\text{for every } u\in\overline D    \right\} \end{equation}
 for the convex domain $D \subset \mathbb{ R}^{n-1}$ in \eqref{eq:cone-over-D}.  $D$ and  $D^*$ are dual to each other, and  $D^*$ also has smooth strongly convex boundary by 
 Proposition \ref{prop:smooth} (see also
Sasaki \cite{Sasaki1985}). Consequently,
\begin{equation}\label{eq:dual-cone-over-Dstar}
    \Omega^*    =        \left\{        s(x,1):        x\in D^*,\ s>0    \right\}.
\end{equation}
If us  coordinates
$ \xi=r(x,1)\in    \Omega^*   ,    y=s(u,1)\in\Omega $, we have $ dy=s^{n-1}\,ds\,du $, and
\begin{equation}  \label{eq:cone-characteristic-section}  \begin{split}
    \Phi_{\Omega^*}(r(x,1))    &=    \int_{D }\int_0^\infty
        e^{-rs(1+\langle x,u\rangle)}
        s^{n-1}\,ds\,du =    r^{-n}\chi_{D^*}(x),
 \end{split}\end{equation} where  we define the {\it characteristic function} of the bounded convex domain
$D^*$ by
\begin{equation}\label{eq:chi-D}
    \chi_{D^*}(x)    :=    \int_D      \frac {  (n-1)!}{        (1+\langle x,u\rangle\bigr)^{ n}}\,du,
\end{equation}
as in Sasaki \cite{Sasaki1985}.
 To see the boundary behavior  of the  Hessian metric, let us calculate the  Hessian of the characteristic barrier $F_{\Omega^*}$.
\begin{prop} \label{prop:exact-Hessian-cone}
In the   splitting $\mathbb{ R}^n=\mathbb{ R}_{\xi'}^{n-1}\times\mathbb{ R}_{\xi_n}$, for $\xi=(\xi',\xi_n)= (rx,r)\in \Omega^*  $, let $
A(x):=\nabla^2\log\chi_{D^*}(x)$ and $b(x):=\nabla\log\chi_{D^*}(x)  $.  Then,  the Hessian $ \nabla^2F_{\Omega^*}(\xi)$ is given
by
\begin{equation}\label{eq:exact-Hessian-matrix}
    H_\xi    =    \frac1{r^2}    \begin{pmatrix}        A (x)& -(A(x)x+b(x))\\
        -(A(x)x+b(x))^T & n+2\langle b(x),x\rangle+\langle A(x)x,x\rangle    \end{pmatrix}.
\end{equation}
If we  write
$ \mathbb{ R}^n\ni   h=(v,0)+a  (x,1)  $ with $ v\in\mathbb{ R}^{n-1}$ and  $ a\in\mathbb{ R}$,  then
\begin{equation}\label{eq:exact-quadratic-form}
    g _{{\Omega^*}; \xi}(h,h)    =    \frac{n}{r^2}    \left[
        \omega_{D^*}(x)(v,v)        +        \left(            a-\frac{\langle b(x),v\rangle}{n}        \right)^2    \right].
\end{equation}where $n\,\omega_{D^*}(x):=  A(x)-\frac1n b(x)b(x)^T.$
\end{prop}
\begin{proof} Since $r=\xi_n$ and $x={\xi'}/{\xi_n}$, we have
$    F_{\Omega^*}(\xi)    =-n\log  {\xi_n}+\log\chi_{D^*}( {\xi'}/{\xi_n})$ by \eqref{eq:cone-characteristic-section}. Hence,
  \begin{equation}\label{eq:F-1-diff}
    \nabla_{\xi'}F_{\Omega^*}(\xi)=\frac1r b(x) ,\qquad    \partial_{\xi_n}F_{\Omega^*}(\xi)    =    -\frac1r\bigl(n+\langle b(x),x\rangle\bigr).
 \end{equation}
 Differentiating them once more, we get
 \begin{equation*} \begin{split}  \nabla^2_{\xi'\xi'}F_{\Omega^*}(\xi)&=\frac1{r^2}A(x),\\
    \nabla^2_{\xi'\xi_n}F_{\Omega^*}(\xi)  &  =    -\frac1{r^2}(A(x)x+b(x)),\\
    \partial_{\xi_n}^2F_{\Omega^*}(\xi)   & =    \frac1{r^2}    \left(        n+2\langle b(x),x\rangle+\langle A(x)x,x\rangle    \right),
 \end{split} \end{equation*}
i.e. \eqref{eq:exact-Hessian-matrix} holds.
Substituting
\eqref{eq:exact-Hessian-matrix} into  the    Hessian metric \eqref{eq:characteristic-metric}, we get
\begin{equation*}
  g_{{\Omega^*}; \xi} (h,h)    =    \frac1{r^2}    \left(        \langle A(x)v,v\rangle        -2a\langle b(x),v\rangle        +na^2    \right).
\end{equation*}
\eqref{eq:exact-quadratic-form} follows by completing the square.
\end{proof} 
 \subsection{Boundary behavior  of characteristic functions, weights and  Hessian metrics}
For $v\in \mathbb{R}^{n-1}$, define its {\it lifted angular vector} by
\begin{equation}\label{eq:lifted-angular-vector}
    \widetilde v    :=    (v,0)    +    \frac{\langle b(x),v\rangle}{n}q_x,\qquad{\rm where}\quad q_x:= (x,1).
\end{equation}

It follows from \eqref{eq:exact-quadratic-form}
in Proposition~\ref{prop:exact-Hessian-cone} that the  Hessian metric splits orthogonally   into a  lifted angular part   and a one dimensional radial part:
 for $v,w\in \mathbb{R}^{n-1}$,
\begin{align} \label{eq:radial-metric}
      g _{{\Omega^*}; \xi}(\widetilde v,\widetilde w)        &=\frac{n}{r^2}\omega_{D^*}(x)(v,w),\qquad          g _{{\Omega^*}; \xi}(\widetilde v,q_x)
      =0,\qquad
                  g _{{\Omega^*}; \xi}(q_x,q_x)        =\frac{n}{r^2}.
\end{align}

 For $x$ sufficiently close to $\partial D^*$, let $p=p(x)\in\partial D^*$ be
the unique closest boundary point and let $\nu_p$ be the outward Euclidean
unit normal to $\partial D^*$ at $p$.  Then,
\begin{equation}\label{eq:x-normal-coordinate}
    x=p-\delta_{D^*}(x)\nu_p,
\end{equation}where $\delta_{D^*}(x) = \operatorname{dist}(x,\partial D^*)$.
For $v\in \mathbb{R}^{n-1}$,  write
\begin{equation}\label{eq:v-normal-tangent0}
    v=v_N\nu_p+v_T ,   \qquad {\rm where }\quad v_T\in T_p(\partial D^*)  \quad {\rm with }\quad  v_N=\langle v,\nu_p\rangle.
\end{equation}

It is direct to see that we can write $    \omega_{D^*}    =    -\chi_{D^*}^{1/n}\,\nabla^2\bigl(\chi_{D^*}^{-1/n}\bigr) $ as in Sasaki \cite{Sasaki1985}.  
Sasaki  and Yagi \cite[Theorem 1, Lemma 3, Proposition 2]{SasakiYagi1996} proved the following   asymptotics.

\begin{lem}\label{thm:Sasaki-leading}
For $x$ sufficiently close to $\partial D^*$, we have
\begin{align}\label{eq:Sasaki-leading0} 
    \chi_{D^* }(x)  &  = \frac{ C_0(p)  }{ \delta_{D^*}(x)^{ n/2}}  +   O\bigl(\delta_{D^*}(x)^{1-n/2}\bigr),\\ \label{eq:Sasaki-leading} 
\frac { \nabla_T  \chi_{D^* } }{ \chi_{D^* } }  (x)& =  C_1(p )         +   O\bigl(\delta_{D^*}(x)\bigr), \qquad
 \frac {   \nabla_{\nu_p}  \chi_{D^* }}{ \chi_{D^* } } (x)    =  \frac n2  \frac{1}{\delta_{D^*}(x)}       +   O\bigl(1\bigr),\\ \label{eq:Sasaki-leading1} 
   \omega_{D^*}(x)(v,v)&\approx \frac{|v_N|^2}{\delta_{D^*}(x)^2}        +\frac{|v_T|^2}{\delta_{D^*}(x)},
 \end{align}
where $p\in\partial D^* $ is the
unique closest  boundary point of $x$,  $    \delta_{D^*}(x)    :=    \dist(x,p) $. Here $0\neq C_0(p)$ and $ C_1(p)$  are smooth functions in $p\in \partial D^*$, and $x\rightarrow 
p$ is smooth near the 
boundary. 
\end{lem}

Combining \eqref{eq:cone-characteristic-section} with \eqref{eq:Sasaki-leading0}, we get the basic estimate for the   characteristic weight:
for every $x\in D^*$ and $r>0$,
\begin{equation}\label{eq:Phi-cross-section-asymp}
    \Phi_{\Omega^*}(r(x,1))    \approx   r^{-n}\delta_{D^*}(x)^{-n/2},
\qquad            \Delta_{\Omega ^*}(r(x,1))        \approx        r^2\delta_{D^*}(x)    .
\end{equation}

In terms of the Euclidean distance to the boundary of the cone, for $\xi=r(x,1)\in {\Omega ^*}$, we have
\begin{equation}\label{eq:cone-distance}
    \dist(\xi,\partial{\Omega ^*})    \approx    r\,\delta_{D^*}(x),\qquad
        \Delta_{\Omega ^*} (\xi)        \approx        r\,\dist(\xi,\partial{\Omega ^*})  ,
\end{equation}
by the   homogeneity of the Euclidean distance
 $    \dist\bigl(r(x,1),\partial\Omega ^*\bigr)    =    r\,\dist\bigl((x,1),\partial \Omega ^*\bigr)$ and that
the distance from $(x,1)$ to
$\partial \Omega^*$ is uniformly comparable with the distance from $x$ to
$\partial {D^*}$,
 since ${D^*}$ is bounded with smooth boundary.

 \begin{cor}\label{prop:Hessian-determinant}
For $\xi=r(x,1)\in\Omega^*$, we have $  \det H_\xi    =    n^n r^{-2n}\det\omega_{D^*}(x)$ and 
\begin{equation}\label{eq:sqrt-det-H-Delta}
        \sqrt{\det H_\xi}   \approx    r^{-n}\delta_{D^*}(x)^{-n/2}  \approx    \Delta_{\Omega^*}(\xi)^{-n/2},\qquad  dV_{\Omega^*}(\xi)\approx\frac {d\xi}{\Delta_{\Omega^*}(\xi)^{ 
        n/2}}.
\end{equation}
\end{cor}
\begin{proof}
For the basis of $\mathbb{ R}^n$ consisting of $    (e_1,0),\ldots,(e_{n-1},0),q_x $,
the matrix of changing   bases from the standard one has determinant $1$.
Replacing $(e_j,0)$ by the lifted vectors $\widetilde e_j$ in \eqref{eq:lifted-angular-vector} again has  determinant $1$.
Hence,  the determinant of $H_\xi$ equals the determinant of its Gram matrix in the basis $    \widetilde e_1,\ldots,\widetilde e_{n-1},q_x $, which is block
diagonal
as
\begin{equation*}
    \frac{n}{r^2}    \begin{pmatrix}        \omega_{D^*}(x) & 0\\        0 & 1    \end{pmatrix},
\end{equation*}by \eqref{eq:radial-metric}. Thus,   $  \det H_\xi    =    n^n r^{-2n}\det\omega_{D^*}(x). $
\eqref{eq:sqrt-det-H-Delta} holds   by   \eqref{eq:Sasaki-leading1}.
\end{proof}

\begin{cor}\label{thm:cone-metric-anisotropy}
Let $n\geq3$, $\xi=r(x,1)$. For every $   h=(v,0)+a  (x,1)  \in\mathbb{ R}^n$ with $ v\in\mathbb{ R}^{n-1}$ and $ a\in\mathbb{ R}$, if
we decompose $v=v_N\nu_p+v_T$ as in
\eqref{eq:v-normal-tangent0}, then
\begin{equation}\label{eq:cone-metric-anisotropy}
    g_{\Omega^*;\xi} (h,h)     \approx    \frac1{r^2}    \left(        a^2        +\frac{|v_N|^2}{\delta_{D^*}(x)^2}        +\frac{|v_T|^2}{\delta_{D^*}(x)}
    \right),
\end{equation}
with implicit constants independent of $x$, $r$, and $h$.  

\end{cor}
 \begin{proof}   By \eqref{eq:Sasaki-leading},   we have
$   b (x) =  \frac n2 \frac{1}{\delta_{D^*}(x)}\nu_p + O(1),$
 Consequently,   $| \langle b(x),v\rangle |^2\lesssim\frac{|v_N|^2}{\delta_{D^*}(x)^2}
 + |v_T|^2 $. This together with  \eqref {eq:Sasaki-leading1}  implies that
 \begin{equation*}\omega(v,v)+\left(a-\frac{\langle b(x),v\rangle}{n}\right)^2\approx
    a^2+\frac{|v_N|^2}{\delta_{D^*}(x)^2}        +\frac{|v_T|^2}{\delta_{D^*}(x)} .
 \end{equation*}
  The corollary is proved.
\end{proof}
\begin{cor}\label{cor:Dikin-volume}
For every fixed $0<\rho<1/4$  and 
  $\xi=r(x,1)\in{\Omega^*}$ with $x$   close to $\partial D^* $, the ellipsoid
$E_\xi(\rho)$ is comparable  to the anisotropic box
\begin{equation}\label{eq:Dikin-anisotropic-box}
 \left \{\xi+(v,0)+a  (x,1);  |a|\leq\rho r,      |v_N|\leq \rho r\delta_{D^*}(x),      |v_T|\leq \rho r\sqrt{\delta_{D^*}(x)}\right\},
\end{equation}where we use the   coordinates \eqref{eq:v-normal-tangent0} of $v$.
  The Euclidean volume $    |E_\xi(\rho)|    \approx\rho^n    \Delta_{\Omega^*} (\xi)^{n/2}.$
\end{cor}  
\begin{figure}[htbp]
  \centering
  \resizebox{\linewidth}{!}{%
\begingroup
\definecolor{coneink}{HTML}{344454}
\definecolor{planeborder}{HTML}{A9B4BF}
\definecolor{planefill}{HTML}{EDF2F6}
\definecolor{boxink}{HTML}{B54338}
\definecolor{boxfill}{HTML}{F6DAD5}
\definecolor{radialink}{HTML}{3A5E7C}
\definecolor{mutedink}{HTML}{66717C}

\begin{tikzpicture}[
  font=\small,
  line cap=round,line join=round,
  >=Latex,
  dim/.style={<->,thin,>=Latex},
  guide/.style={thin,draw=mutedink,densely dotted},
  hidden/.style={draw=boxink,line width=.65pt,dash pattern=on 2pt off 2pt},
  edge/.style={draw=boxink,line width=.9pt}
]

\def\rr{3}
\def\ss{.82}
\def\RR{.60}
\pgfmathsetmacro{\xx}{\RR*\ss}
\pgfmathsetmacro{\dd}{\RR*(1-\ss)}
\pgfmathsetmacro{\sectrad}{\RR*\rr}
\def\rh{.23}
\pgfmathsetmacro{\aa}{\rh*\rr}
\pgfmathsetmacro{\nn}{\rh*\rr*\dd}
\pgfmathsetmacro{\tt}{\rh*\rr*sqrt(\dd)}
\pgfmathsetmacro{\gap}{\rr*\dd}

\node[anchor=north,font=\small] at (4.00,.04)
  {(a)  anisotropic box for $\xi=rq_x=r(x,1) $};
\node[anchor=north,font=\small] at (12.10,.04)
  {(b) section in  hyperplane $\xi_n=r$ with $\delta=\delta_{D^*}(x)$};

\begin{scope}[
  shift={(4.15,.55)},scale=.88,
  x={(.819152cm,-.242404cm)},
  y={(.573576cm,.346189cm)},
  z={(0cm,.906308cm)}
]
  \coordinate (O) at (0,0,0);
  \coordinate (Xi) at ({\rr*\xx},0,\rr);
  \coordinate (P) at (\sectrad,0,\rr);
  \coordinate (Ray) at ({4.85*\xx},0,4.85);
  \pgfmathsetmacro{\silone}{-55-acos(\RR*tan(25))}
  \pgfmathsetmacro{\siltwo}{-55+acos(\RR*tan(25))}


\filldraw[fill=planefill,draw=planeborder,line width=.45pt]
  (-3.00,-2.60,\rr)--(3.00,-2.60,\rr)--
  (3.00,2.60,\rr)--(-3.00,2.60,\rr)--cycle;

  \foreach \ang in {\silone,\siltwo}{
    \draw[coneink,line width=.8pt,dash pattern=on 3.6pt off 3.4pt]
      (O)--({\sectrad*cos(\ang)},{\sectrad*sin(\ang)},\rr);
    \draw[coneink,line width=.9pt]
      ({\sectrad*cos(\ang)},{\sectrad*sin(\ang)},\rr)--
      ({5.80*\RR*cos(\ang)},{5.80*\RR*sin(\ang)},5.80);
  }
  \pgfmathsetmacro{\rimSlope}{-.30}
  \pgfmathsetmacro{\rimIntercept}{5.80*(1+\rimSlope*\RR*\RR*tan(25))}
  \draw[coneink,line width=.9pt]
    plot[domain=0:360,samples=140,variable=\ang]
    ({\RR*\rimIntercept*cos(\ang)/(1-\rimSlope*\RR*sin(\ang-35))},
     {\RR*\rimIntercept*sin(\ang)/(1-\rimSlope*\RR*sin(\ang-35))},
     {\rimIntercept/(1-\rimSlope*\RR*sin(\ang-35))})--cycle;

  \draw[coneink,line width=.65pt,dash pattern=on 2.6pt off 2.5pt]
    plot[domain=35:215,samples=65,variable=\ang]
    ({\sectrad*cos(\ang)},{\sectrad*sin(\ang)},\rr);

  \draw[radialink,line width=.6pt,dash pattern=on 2.3pt off 2.6pt]
    (O)--(Xi);
  \draw[radialink,line width=.7pt,-{Latex[length=2.0mm]}]
    (Xi)--(Ray) node[above left,text=radialink] {$q_x$};

  \foreach \i in {-1,1}{
    \foreach \j in {-1,1}{
      \foreach \k in {-1,1}{
        \coordinate (V\i\j\k) at
          ({\xx*(\rr+\i*\aa)+\j*\nn},{\k*\tt},{\rr+\i*\aa});
      }
    }
  }
  \draw[hidden] (V-1-11)--(V1-11);
  \draw[hidden] (V-1-11)--(V-111);
  \draw[hidden] (V-1-11)--(V-1-1-1);
  \fill[boxfill,opacity=.72]
    (V-1-1-1)--(V-11-1)--(V11-1)--(V1-1-1)--cycle;
  \fill[boxfill,opacity=.52]
    (V-11-1)--(V-111)--(V111)--(V11-1)--cycle;
  \fill[boxfill,opacity=.85]
    (V1-1-1)--(V11-1)--(V111)--(V1-11)--cycle;
  \draw[edge] (V-1-1-1)--(V-11-1)--(V-111);
  \draw[edge] (V-1-1-1)--(V1-1-1);
  \draw[edge] (V-11-1)--(V11-1);
  \draw[edge] (V-111)--(V111);
  \draw[edge] (V1-1-1)--(V11-1)--(V111)--(V1-11)--cycle;

  \coordinate (Mmm) at ({\rr*\xx-\nn},-\tt,\rr);
  \coordinate (Mpm) at ({\rr*\xx+\nn},-\tt,\rr);
  \coordinate (Mpp) at ({\rr*\xx+\nn}, \tt,\rr);
  \coordinate (Mmp) at ({\rr*\xx-\nn}, \tt,\rr);
  \draw[boxink,line width=1.05pt] (Mmm)--(Mpm)--(Mpp);
  \draw[hidden] (Mpp)--(Mmp)--(Mmm);

  \draw[coneink,line width=.95pt]
    plot[domain=215:395,samples=80,variable=\ang]
    ({\sectrad*cos(\ang)},{\sectrad*sin(\ang)},\rr);

  \fill[coneink] (O) circle[radius=1.0pt];
  \node[below left] at (O) {$0$};
  \fill[black] (Xi) circle[radius=1.45pt];

  \fill[coneink] (P) circle[radius=1.1pt];

  \node[coneink] at (0,0,5.40) {$\Omega^*$};
  \node[anchor=west,text=mutedink] at (-.9,0,\rr) {$rD^*$};
\end{scope}

\draw[dim,boxink] ($(V-111)+(.26,-.13)$)--($(V111)+(.26,-.13)$)
  node[midway,right=3pt] {$2\rho r$};
\node[anchor=east] at (4.72,2.66) {$\xi$};
\draw[coneink,line width=.4pt] (4.79,2.66)--(Xi);
\node[anchor=west] at (6.06,2.11) {$r(p,1)$};
\draw[coneink,line width=.4pt] (6.00,2.20)--(P);
\node[anchor=east,text=mutedink] at (2.21,2.00) {$\xi_n=r$};

\begin{scope}[shift={(11.15,2.95)},x=4.30cm,y=4.30cm]
  \path[fill=planefill]
    (-.43,-.49)--(-.43,.49)--
    plot[domain=.49:-.49,samples=80,variable=\w]
      ({sqrt(\sectrad*\sectrad-\w*\w)-\rr*\xx},\w)--cycle;
  \draw[coneink,line width=1.0pt]
    plot[domain=-.49:.49,samples=80,variable=\w]
      ({sqrt(\sectrad*\sectrad-\w*\w)-\rr*\xx},\w);
   
  \node[anchor=west,text=mutedink] at (-.39,.42) {$rD^*$};

  \filldraw[fill=boxfill,fill opacity=.6,draw=boxink,line width=.9pt]
    (-\nn,-\tt) rectangle (\nn,\tt);
  \draw[mutedink,line width=.55pt,-{Latex[length=1.7mm]}]
    (-.19,0)--(.65,0) node[below right,text=black] {$  \nu_p $};
  \draw[mutedink,line width=.55pt,-{Latex[length=1.7mm]}]
    (0,-.31)--(0,.54) node[right=4pt,text=black] {$T_p (\partial D^* )$};

  \draw[dim,boxink,shorten <=2.0pt,shorten >=2.0pt]
    (0,0)--(\gap,0) node[midway,above=4pt] {$r\delta$};

  \fill[black] (0,0) circle[radius=1.4pt];
  \node[anchor=north east,inner sep=3pt] at (0,0) {$\xi$};
  \fill[coneink] (\gap,0) circle[radius=1.25pt];
  \node[anchor=south west,inner sep=4pt] at (\gap,0) {$r p $};

  \draw[guide] (-\nn,-\tt)--(-\nn,-.35);
  \draw[guide] ( \nn,-\tt)--( \nn,-.35);
  \draw[dim,boxink] (-\nn,-.33)--(\nn,-.33)
    node[midway,below=4pt] {$2\rho r\delta$};
  \draw[guide] (-\nn,-\tt)--(-.29,-\tt);
  \draw[guide] (-\nn, \tt)--(-.29, \tt);
  \draw[dim,boxink] (-.27,-\tt)--(-.27,\tt)
    node[midway,left=5pt,rotate=90,anchor=south] {$2\rho r\sqrt{\delta}$};
\end{scope}
 
\end{tikzpicture}
\endgroup%
%
  }
  \caption{ 
  Rough shape of Hessian ball  $B_{\Omega^*}(\xi,\rho)\approx E_\xi(\rho)$. }
  \label{fig:hessian-ball}
\end{figure}
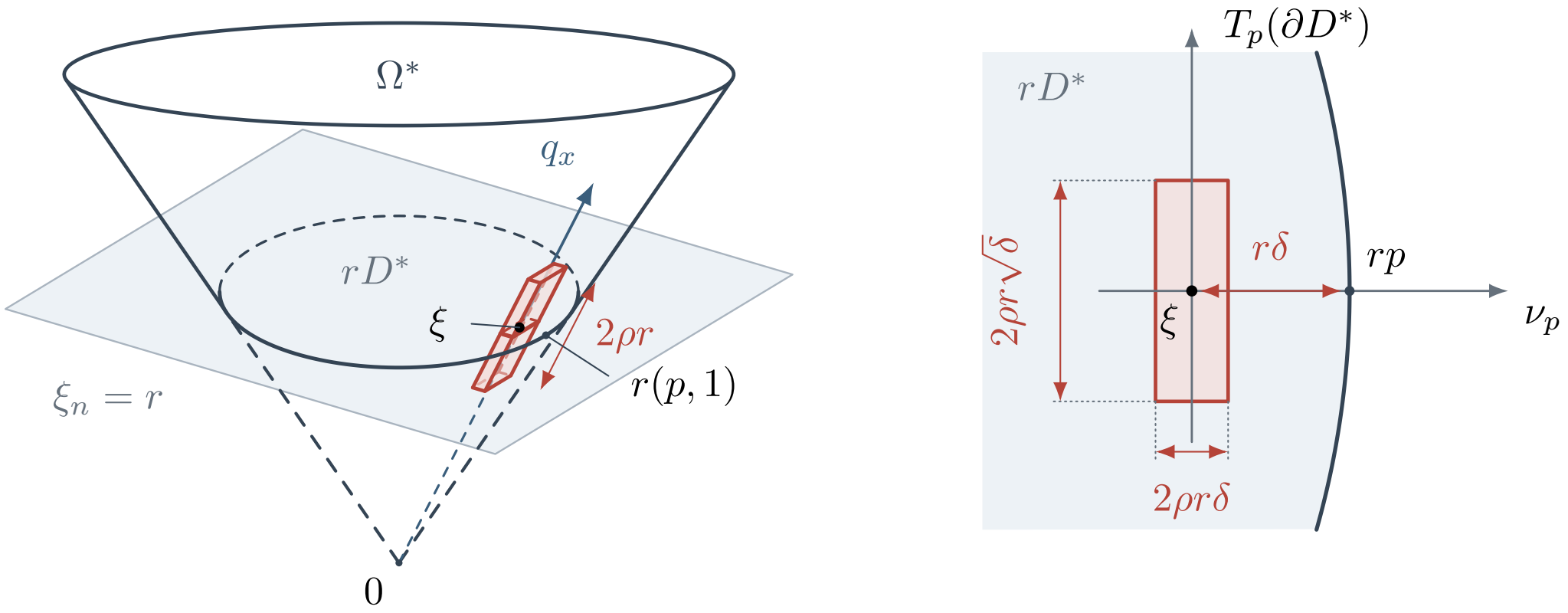
\section{Gamma integral asymptotics}
We will use  coordinates $\xi = r(x,1)\in \Omega^*$ and $  y = s(u,1)\in \Omega $, where $ x\in D^{*},\ u\in D,\ r,s > 0$. Then,    $
d\xi = r^{n - 1}dr\, dx $. For  $\alpha>-1$,  we can integrate out the variable $r$ in the integral $I_{\alpha}(y)$ in \eqref{eq:Gamma-integral-definition} to get
 \begin{equation} \label{eq:I-alpha2} \begin{split} I_{\alpha}(s(u,1))\approx \int_{D^* }\delta_{D^* }(x)^{\alpha}\int_{0}^{\infty}r^{2\alpha +n - 1}e^{-rs(1 +
 \langle x,u\rangle)}dr\, dx= \Gamma (2\alpha +n)\frac{J_{\alpha,2\alpha +n}(u)}{s^{ 2\alpha +n }} ,
 \end{split} \end{equation}by using \eqref{eq:Phi-cross-section-asymp},
 where  
  \begin{equation}\label{eq:J-alpha}
   J_{\alpha,\lambda}(u):= \int_{D^* }\frac{\delta_{D^* }(x)^{\alpha}}{(1 + \langle x, u\rangle)^{\lambda}} dx.
 \end{equation}
\begin{lem} \label{lem:Gamma-integral2} If $  \lambda- n/2 >\alpha>-1 $, then $J_{\alpha,\lambda}(u)    \approx    \delta_D(u)^{\alpha+n/2-\lambda}$. It  also holds if we exchange 
$D$ 
and $D^*$
\end{lem}

\subsection{Estimate  for section integral } For $u\in  D $, set
  \begin{equation}\label{eq:rho0}
 \rho_{0}(u):= \min_{x\in \overline{D^*} }(1 + \langle x,u\rangle) = 1 - h_{D^*  }(-u),
 \end{equation}
where $h_{D^*    }(u):= \max_{x\in \overline{D^*} } \langle x,u\rangle $ is the {\it support function} of $ D^*      $. Then, by the definition \eqref{eq:projective-dual-D} of the 
dual domain, $\rho_{0}|_{\partial  D }=0$  and $\rho_0>0$ on $   D $. By Proposition \ref{prop:smooth}, $  D  =\{u;  \rho_{0}(u)>0\}$ is also smooth  strongly convex.
Applying Proposition \ref{prop:smooth} (2) to $D^*$ and the vector $-u\neq 0$, we see that
   $\rho_{0}$ is   smooth near 
the   boundary $\partial  D   $, and there exists  a unique point $ p(u):=q(-u) \in \partial D^* $ admitting  the minimum in \eqref{eq:rho0}. Moreover,  the vector $u$ is
parallel
to the inward normal of $D^* $ at $ p(u)$ satisfying 
\begin{equation}\label{eq: minimum}
  1 + \langle p(u), u\rangle=\rho_0(u),\qquad p(u)=\nabla h_{D^*  }(-u),\qquad {\rm i.e.}\quad \nabla\rho_0(u)=\nabla h_{D^*  }(-u)=p(u).
\end{equation}
 Consequently, $\rho_{0}(u)\approx \delta_{D }(u)$ for $u$ in a fixed boundary collar of $D $.  Choose orthonormal coordinates $ (v,w)\in \mathbb{R}^{n - 2}\times
\mathbb{R}$ centered at $ p(u)$ so that the $w$-axis is the inward normal direction $u / |u|$. Locally near $p(u)$,
  \begin{equation}\label{eq:D-p}
    D^*  = \{(v,w)\in\mathbb{R}^{n - 1}:w > \phi (v)\},\qquad \phi (v) =  \langle Q(u)v,v\rangle +R(v),
 \end{equation}
where $Q(u)$ is positive definite and $|R(v)|\leq C|v|^3 $, and the constants are uniform  in $u$.

For $\rho > \rho_0(u)$, by \eqref{eq: minimum}, in terms of $ (v,w)$ coordinates,  point $x$ belongs to the   hyperplane $1 + \langle x,u\rangle = \rho$  if and only if $
w =   \frac{\rho - \rho_0(u)}{|u|}:=M $. The domain  
\begin{equation}\label{eq:Sigma}
   \Sigma_{\rho}(u):= D^* \cap \{x\in\mathbb{R}^{n -1}:1 + \langle x, u\rangle = \rho \}
\end{equation}

 \begin{figure}[h]
  \centering
\includegraphics[scale=0.8]{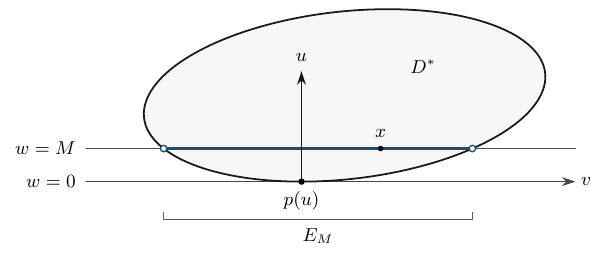}
    \label{fig:fig1}
\end{figure}
projected to the $  v$-space is the domain $E_{M} = \{v\in\mathbb{R}^{n - 2}:\phi (v)< M\}.$
  Define the   {\it section integral}
\begin{equation*}
A_{\alpha}(\rho ,u):= \int_{\Sigma_{\rho}(u)}\delta_{D^*}(x)^{\alpha}dv.
\end{equation*}

\begin{lem} \label{lem:section}
 If $n\geq 3$ and $\alpha > - 1$, then,
 $    A_{\alpha}(\rho ,u)\approx \left( \rho - \rho_0(u) \right)^{\alpha +\frac {n - 2} 2}$ 
 uniformly for $u$ in a sufficiently small boundary collar of $D $ and $0< M< M_0$ for a small $M_0 $.
\end{lem}

\begin{proof}  By the local description of $D^{*}$ in \eqref{eq:D-p}, we see 
that
$\delta_{D^*}(x)\approx M - \phi (v)  $ for
  $x$ belong to $ \Sigma_{\rho}(u) $ in \eqref{eq:Sigma}. For each $\theta\in S^{n-3}$, let  $R_M(\theta) $ be the unique positive number  such that $\phi(R_M(\theta)\theta)=M $.
Then,
\begin{equation*}
A_{\alpha}(\rho ,u)\approx  \int_{E_{M}}(M - \phi (v))^{\alpha}dv=\int_{ S^{n-3}}d\theta\int_0^{R_M(\theta) }( M- \phi (r\theta))^{\alpha}r^{n-3}dr.
\end{equation*}
Since $\phi (0)=0, \nabla\phi (0)=0$ and $a_0 I_{n-2}\leq\nabla^2\phi\leq a_0^{-1} I_{n-2} $ uniformly  for some $a_0>0$
by the strong convexity, we have $a_0 t \leq\frac d{dt} \phi (t\theta)\leq a_0^{-1}t$  for each $\theta\in  S^{n-3}$. Hence, for $0<r<R_M(\theta)$,
$$M- \phi (r\theta)=\int_r^{R_M(\theta)}\frac d{ds} \phi (s\theta)ds \approx R_M(\theta)^2-r^2.$$
 Consequently, $R_M(\theta)\approx\sqrt M $, and
\begin{equation*}\begin{split}
A_{\alpha}(\rho ,u)& 
\approx \int_{ S^{n-3}} d\theta \int_0^{R_M(\theta)}\left(    R_M(\theta)^2-r^2 \right)^{\alpha} {r}^{n-3}d {r} \approx R_M(\theta)^{2\alpha + n - 2 } \approx M ^{\alpha +\frac {n - 
2} 2},
\end{split}\end{equation*}for $\alpha > - 1$ and $0< M< M_0$,
by rescaling $ r\mapsto R_M(\theta)  {r} $.  
\end{proof}

\begin{proof}[Proof of Lemma \ref{lem:Gamma-integral2}]
For $u$   in the small 
boundary collar of $D $,  we have
  \begin{equation}\label{eq:J-alpha-lambda}
    J_{\alpha,\lambda}(u) =\frac 1{ |u|} \int_{\rho_{0}(u)}^{\rho_{0}(u) + \vartheta_0}\frac {A_{\alpha}(\rho ,u)}{\rho^{ \lambda}}d\rho+O(1),
 \end{equation}
for some  small $\vartheta_0>0$, by changing variables $(v,w)\rightarrow (v,\rho)$.   Note that near $\partial  D $,  the quantity $|u|$ is bounded above and below by positive 
constants.  Thus, apply Lemma \ref{lem:section} to get
\begin{equation}\label{eq:J-alpha2} \begin{split}  J_{\alpha,\lambda}(u) &\approx \int_{\rho_{0}(u)}^{\rho_{0}(u) + \vartheta_0}\rho^{-\lambda}(\rho
-\rho_{0}(u))^{\alpha
+\frac {n - 2} 2}d\rho +O(1)\\
&=\rho_{0}(u)^{\alpha +\tfrac n   2-\lambda}\int_{0}^{\vartheta_0 / \rho_{0}(u) }(1 + r)^{-\lambda}r^{\alpha +\frac {n - 2} 2}dr+O(1)
\approx\rho_{0}(u)^{\alpha +\tfrac n   2-\lambda}
 \end{split} \end{equation}
by taking $ \rho = \rho_{0}(u)(1 + r)$, because when $\alpha > - 1$ and $\lambda>\alpha +\frac {n  } 2$, the last integral is bounded above and below by positive
constants independently of  
$ \rho_{0}(u)\lesssim 1$.  For $u$ not in the small boundary collar of $D $, the integral $ J_{\alpha,\lambda}(u) $ is obviously bounded by compactness. \end{proof}

The following is  a  useful consequence of the  inclusion $    E_\xi (1)\subset{\Omega^* } $.

\begin{lem}\label{lem:positive-functional-Dikin}
Let $0<\rho<1$ and  $\xi\in\Omega^*$.  Then, 
\\
(1) for every $y\in\Omega$ and $h\in\mathbb{ R}^n$ satisfying $\|h\|_{\xi }\le\rho$, we have
\begin{equation}\label{eq:positive-functional-comparison}
    (1-\rho)\langle \xi , y\rangle    \le    \langle \xi+h,  y\rangle    \le    (1+\rho)\langle \xi , y\rangle;
\end{equation}
(2) For $\xi\in\Omega^*, y\in\Omega$, we have $ |H_{\xi }^{-1/2}y |\leq   \langle \xi ,y\rangle$. In particular, $\|H_{\xi }^{-1/2}\|_{op}<C_\Omega |\xi|$ for some constant 
$C_\Omega>0$ only depending on $\Omega$.
\end{lem}

\begin{proof}
If $h\neq0$, let $v=h/\|h\|_{\xi }$.  Then $\|v\|_{\xi }=1$.  By $    E_\xi (1)\subset{\Omega^* } $ in Lemma \ref{lem:metric-Dikin-comparison}   (1), we see that
$\xi\pm tv\in\Omega^*$ for every $0<t<1$.  Thus, for $y\in\Omega $,
\begin{equation*}\langle \xi  , y\rangle\pm t\langle v, y\rangle =    \langle \xi \pm tv, y\rangle>0.
\end{equation*}
Letting $t\uparrow1$, we get $|\langle v, y\rangle|\le\langle\xi,y\rangle$.  Therefore,
$    |\langle h, y\rangle|    \le    \rho\langle\xi,y\rangle,$ i.e. \eqref{eq:positive-functional-comparison} holds.

(2) For any $v$ with $|v|<\rho$, we have $ |\langle   v, H_{\xi }^{-1/2} y\rangle  |\leq   \rho \langle \xi , y\rangle$ by \eqref{eq:positive-functional-comparison}. $ |  H_{\xi 
}^{-1/2} y   |\leq    \langle \xi , y\rangle$
follows by letting $\rho\rightarrow 1$. Applying this estimate to a basis $\{y_1\cdots,y_n\}\subset\Omega$, we get the last inequality. \end{proof}

Now we can show the discrete   Gamma estimate.

\begin{prop} \label{prop:discrete-Gamma}
Let $\gamma>n^*$ and $c>0$.  Then, the discrete   Gamma estimate \eqref{eq:discrete-Gamma} holds.
\end{prop}

\begin{proof} For $\xi\in B_{\Omega^*}(\xi _j,2\delta) \subset E_{\xi_j} \left( 3 \delta \right) $, we have
$    \Delta_{\Omega^*} (\xi)\approx\Delta_{\Omega^*} (\xi_j)$ and $ (1-3\delta)\langle\xi_j, y\rangle  \leq \langle \xi, y\rangle\leq (1+3\delta)\langle
\xi _j,y\rangle $
by   Lemma~\ref{lem:positive-functional-Dikin}, and    $\int_{B_{\Omega^*}(\xi _j,2\delta)}        \Delta_{\Omega^*} (\xi)^{ -\tfrac n 2}   \,d\xi \approx 1$ by Lemma \ref{lem:metric-Dikin-comparison}. Therefore,
\begin{align*}\int_{\Omega^*}        \Delta_{\Omega^*} (\xi)^{\gamma-\tfrac n 2}        e^{-c(1-3\delta)^{-1}\langle\xi, y\rangle}        \,d\xi\lesssim
    \sum_j\Delta_{\Omega^*} (\xi_j) ^\gamma e^{-c\langle \xi_j,y\rangle}   \lesssim   \int_{\Omega^*}        \Delta_{\Omega^*} (\xi)^{\gamma-\tfrac n 2}
    e^{-c(1+3\delta)^{-1}\langle
\xi   , y\rangle}        \,d\xi.
\end{align*}
Since $\gamma-n/2>-1$,  the result follows by  the Gamma integral asymptotics in Lemma \ref{thm:Gamma-integral}.
\end{proof}
\subsection{Weights on $\Omega$ }

\begin{prop} \label{prop:primal-weight-boundary}
For $y=s(u,1)\in\Omega$ with $u\in D$ and  $s>0$, we have
\begin{equation}\label{eq:primal-weight-boundary}
 \Delta_\Omega^\vee(s(u,1))\approx s^2\delta_D(u).
\end{equation}
\end{prop}
\begin{proof}
Write $\xi=r(x,1)\in\Omega^*$, and let   $b(x)=\nabla \log\chi_{D^*}(x) $,
$ a(x) =n+\langle b(x),x\rangle $ as before.  Then, 
\begin{equation}\label{eq:Legendre-star-formula}
 \mathcal L_{\Omega^*}(r(x,1))  =\frac1r(-b(x),a(x)) =\frac{a(x)}r(x^\star,1), \qquad{\rm where }\quad x^\star:=-\frac{b(x)}{a(x)},
\end{equation}by  \eqref{eq:F-1-diff}.
The map $x\mapsto x^\star$ is projective star map from $D^*$ onto $D$ (see Sasaki \cite{Sasaki1985}). Let  $p $ be the closest  point in $\partial D^*$ to $x$,  and
$\nu_p$ be the outward normal vector. By \eqref{eq:x-normal-coordinate},  
\begin{equation}\label{eq:a-boundary0}p- x=\delta_{D^*}(x)\nu_p,\qquad  b(x)=\frac n2\frac{ \nu_p  }{ \delta_{D^*}(x)}+O(1),
\end{equation}by asymptotics \eqref{eq:Sasaki-leading} in Lemma \ref{thm:Sasaki-leading}.
Since $0\in D^*$, $h_p:=\langle p,\nu_p\rangle$ is uniformly bounded above and below by positive constants, and
\begin{equation}\label{eq:a-boundary}
 a(x)=\frac n2\frac{ h_p  }{ \delta_{D^*}(x)}+O(1), \qquad x^\star=-\frac{\nu_p}{h_p}+O(\delta_{D^*}(x))=p^\star+O(\delta_{D^*}(x)),
\end{equation}
 where $p^\star:=-\nu_p/h_p$ is  the projectively dual point of $p\in\partial D^*$ in \cite{Sasaki1985}. We must have $p^\star\in\partial 
D $ and $p(p^\star)=p$, since $\langle p,p^\star\rangle=-1$ and there exists unique $x\in\overline{D^*}$ such that $\langle x,p^\star\rangle=-1 $ by
\eqref{eq: minimum}. 
Moreover, by the identity $\langle\xi,\mathcal L_{\Omega^*}(\xi)\rangle=n$ in \eqref{eq:Legendre-basic}  in Proposition \ref{prop:Legendre-duality}, we get
\begin{equation}\label{eq:star-exact-defining}
 1+\langle x,x^\star\rangle=\frac n{a(x)}=\frac{2\delta_{D^*}(x)}{h_p}+O(\delta_{D^*}(x)^2).
\end{equation}
 Since $\rho_0$ is the defining function of $D$,   
$\rho_0(p^\star)=0, \nabla\rho_0(p^\star)=p$ by
\eqref{eq: minimum},  we have
\begin{align*}
\rho_0(x^\star)
&=\langle p,{x^\star-p^\star}\rangle+O(|x^\star-p^\star|^2)=1+\langle p, {x^\star}\rangle+O(\delta_{D^*}(x)^2)
\\&=1+\langle x, {x^\star}\rangle+\langle p-x, {x^\star}\rangle+O( \delta_{D^*}(x)^2) =\frac{\delta_{D^*}(x)}{h_p}+O(\delta_{D^*}(x)^2).
\end{align*}by using  \eqref{eq:a-boundary0}-\eqref{eq:star-exact-defining}. Hence, $ \delta_D(x^\star)\approx\rho_0(x^\star)\approx\delta_{D^*}(x).$
Now let $s=a(x)/r$ in \eqref{eq:Legendre-star-formula}.  Then,
\begin{equation*}
 \Delta_\Omega^\vee(s(x^\star,1)) =\Delta_{\Omega^*}(r(x,1))^{-1} \approx r^{-2}\delta_{D^*}(x)^{-1}= \frac {s^2}{a(x)^2}\delta_{D^*}(x)^{-1}\approx
 s^2\delta_D(x^\star)
\end{equation*}by the weight duality \eqref{eq:Legendre-Hessian}, \eqref{eq:Phi-cross-section-asymp} and \eqref{eq:a-boundary}.
Since the Legendre map $\mathcal  L_{\Omega^*}$
is a $C^2$ diffeomorphism from $\Omega^*$ onto $\Omega$ by Proposition \ref{prop:Legendre-duality}, any point of $\Omega$ has  the form $ s(x^\star,1) $.
This proves the estimate near the boundary $\partial D$.  The estimate for the interior part follows by compactness.
\end{proof}

  For $y\in\Omega ,$  write the infinitesimal metric  $    \|h\|_{y }    :=\langle K_y h,h\rangle^{1/2} $ and
\begin{equation}\label{eq:dual-Dikin-E}
    E_y^\vee (\rho)    :=    \left\{        y+K_y^{-1/2}u: |u|<\rho    \right\}    =    \left\{        y+h:\|h\|_{y }<\rho    \right\}.
\end{equation}This is the associated Dikin ellipsoid.
We denote the Hessian distance by $d_{\Omega }$.

\begin{prop}\label{prop:dual-Hessian-determinant}
Let $y=\mathcal  L_{\Omega^*}(\xi)\in\Omega $.  Then, $    \det  K_y    =\left(\det H_\xi\right)^{-1},$
and for every fixed $0<\rho<1/2$, the   Dikin ellipsoid $    E_y^\vee (\rho)$ satisfies
$    |E_y^\vee (\rho)|   \approx \rho^n    \Delta_{\Omega }^\vee (y)^{n/2}.$
\end{prop}

\begin{proof}
The identity for $ \det  K_y $  follows from \eqref{eq:Legendre-Hessian}.  By Corollary \ref{prop:Hessian-determinant}, $    \sqrt{\det
H_\xi}\approx\Delta_{\Omega^*}(\xi)^{-n/2}.$
This together with the   duality relation $\Delta_{\Omega }^\vee (y)=\Delta_{\Omega^*}(\xi)^{-1}$ implies
\begin{equation*}
    (\det K_y )^{1/2}   =(\det H_\xi  )^{-1/2}    \approx\Delta_{\Omega^*}(\xi)^{n/2}    =\Delta_\Omega^\vee(y)^{-n/2}.
\end{equation*}
Then,   $    |E_y^\vee (\rho)|    =\omega_n\rho^n      \bigl(\det K_y \bigr)^{-1/2}\approx \rho^n    \Delta_{\Omega }^\vee (y)^{n/2}$.
\end{proof}

\begin{proof}[Proof of Lemma \ref{thm:Gamma-integral}]
Substituting the estimate in Lemma \ref{lem:Gamma-integral2} into \eqref{eq:I-alpha2}, we get
$I_{\alpha}(s(u,1))\approx s^{-(2\alpha +n)}\delta_D(u)^{-\alpha -n / 2}.$
The result follows from the  
 estimate \eqref{eq:primal-weight-boundary} for   weight $ \Delta_\Omega^\vee$. \end{proof}

\section{Weighted Bergman space and weighted Bergman  kernel}
\subsection{Hardy space $H^{2}(T_\Omega)$ and weighted Bergman space}
Recall the classical Paley-Wiener theorem    \cite{KS} for
Hardy space $H^{2}(T_\Omega) $ on the tube domains, which 
consists of all holomorphic functions $F$ on $T_\Omega$ such that $$\|F\|_{H^2(T_\Omega)}    :=    \sup_{y\in\Omega}\|F(\cdot+iy)\|_2<\infty.$$
\begin{thm}
\label{prop:Paley-Wiener-H2} Let $\Omega$ be a regular   convex cone.
A holomorphic function $F$ belongs to $H^{2}(T_\Omega)$ if and only if
there exists a unique $f\in L^2(\mathbb{ R}^n)$ such that $    \supp\widehat f\subset\overline{\Omega^*}$ and
\begin{equation}\label{eq:PW-FL-representation}
    F(x+iy)    =\frac 1{(2\pi)^n}    \int_{\Omega^*}        e^{i\langle\xi ,x+i y \rangle}        \widehat f(\xi)\,d\xi,    \qquad y\in\Omega,
\end{equation}
in the $L^2$ sense on horizontal slices.  Moreover, $    \|F\|_{H^{2}(T_\Omega) }=\|f\|_2$.
\end{thm}

We first prove the following growth estimate (cf. \cite[Lemma 4.2]{BekolleEtAl2001} for the light cone case).

\begin{lem}\label{lem:local-mean-value-tube}
  For    holomorphic $F \in A_\nu^{p,q}(T_\Omega) $ with   $\nu > n^*$, $1\le p,q<\infty$ and every
$    x\in \mathbb{R}^n, y\in \Omega$,
\begin{equation}\label{eq:local-mean-value-tube}\begin{split}
\|F( \cdot + iy)\|_{p} &
\lesssim  \Big (\int_{B_\Omega({y },2\delta)}        \left\|F\left(\cdot+iy'\right)\right\|_p^q dV_\Omega (y')\Big)^{1/q} \lesssim  \Delta_\Omega^\vee(y)^{- \tfrac {\nu } q }\|F\|_{A_\nu^{p,q}(T_\Omega)} ,\\
|F(x+ iy ) |&\lesssim \Delta_\Omega^\vee(y)^{-\tfrac {\nu } q-\tfrac n{2  p }}\|F\|_{ A_\nu^{p,q}(T_\Omega)},
\end{split}\end{equation}where implicit constants only depend  on $\delta,p,q,\nu,\Omega$. 
\end{lem}

\begin{proof}  Note that
$E_{y }^\vee(\delta)\subset B_\Omega(y,2 \delta)$.  For fixed $x\in\mathbb{ R}^n$,  
$       F (x+iy +K_{y }^{-1/2} (u      +  iv) ) $
is a holomorphic function  on $|u+iv|<\delta$.
If $q\le p$, apply the submean value inequality to $|F|^q$ to get
\begin{equation*}
    |F(x +iy ) |^p \leq \frac 1{ |B(0,\delta)|^{\frac pq}}\left(\int_{|u+iv|<\delta} \left|F\left(x  +K_{y }^{-1/2}u
      +i\left(y + K_{y }^{-1/2}v \right)\right)\right|^qd udv\right)^{\frac pq}.
      \end{equation*}
Then, integrating over $x$  and applying
Minkowski's inequality in $L^{p/q}(\mathbb{ R}^n )$, we get \begin{equation*}\begin{split}
    \|F( \cdot+iy )\|_{p}   &\lesssim  \left(\int_{|u+iv|<\delta} \left(\int_{\mathbb{R}^n}\left|F\left(x 
      +i\left(y + K_{y }^{-1/2}v \right)\right)\right|^p dx \right)^{\frac q p} d udv\right)^{\frac 1q} \\
    &\lesssim
    \left(\int_{E_{y }^\vee(\delta)}        \left\|F\left(\cdot+iy'\right)\right\|_p^q\Delta_\Omega^\vee(y)^{-\tfrac n 2} dy'\right)^{\frac 1q}\lesssim 
    \Delta_\Omega^\vee(y)^{-\nu/q}\|F\|_{A_\nu^{p,q}(T_\Omega)},
 \end{split}\end{equation*}by 
 changing variables $y'=y +K_{y }^{-1/2}v$.
 If $q>p$, applying the
submean value inequality to $|F|^p$
and then H\"older's inequality, we also get this estimate. 

For the second estimate,
\begin{equation*}\begin{split}
   |F(x +iy ) |& \lesssim  \int_{|u+iv|<\delta} \left|F\left(x  +K_{y }^{-1/2}u
      +i\left(y + K_{y }^{-1/2}v \right)\right)\right| d udv .\\
    &\lesssim \int_{| v|<\delta}\left(\int_{|u |<\delta} \left|F\left(x  +K_{y }^{-1/2}u
      +i\left(y + K_{y }^{-1/2}v \right)\right)\right|^p d u\right)^{\frac 1p}dv\\  &\lesssim \left(\int_{| v|<\delta}\left(\int_{\mathbb{R}^n} \left|F\left(x  
      +i\left(y + K_{y }^{-1/2}v \right)\right)\right|^p\Delta_\Omega^\vee(y)^{-\tfrac n 2} d x\right)^{\frac qp}dv\right)^{\frac 1q}
     \\  &\lesssim \Delta_\Omega^\vee(y)^{-\frac \nu q-\frac n2 \frac 1p}\|F\|_{A_\nu^{p,q}(T_\Omega)},
 \end{split}\end{equation*}
by  H\"older's inequality.
\end{proof}

We will also use the following   monotonicity  (cf. \cite[Corollary 4.4]{BekolleEtAl2001} for the light cone  case).

\begin{lem} \label{lem:tube-Lp-monotonicity}
Let $F\in A_\nu^{p,q}(T_\Omega) $  with $\nu > n^*$ and $1 \le p, q < \infty$. Then, $  F( \cdot +iy)$   belongs to $H^p$ Hardy space on $T_\Omega$ for every $y \in\Omega$. Moreover, 
if
$ h\in\Omega$, we have
\begin{equation}\label{eq:tube-Lp-monotonicity}
    \|F(\cdot+i(y+h))\|_p    \le    \|F(\cdot+iy)\|_p.
\end{equation}
\end{lem}

\begin{proof} If differentiate \eqref{eq:Delta-primal-intro}, we get
$$   \frac d{dt}\log \Delta_\Omega^\vee(y+th)
=\frac2n \langle\mathcal{L}^{-1}(y+th),h\rangle>0 $$ for $t>0$, 
 by using \eqref{eq:Legendre-inverse0}. So,  $\Delta_\Omega^\vee(y+th)\ge \Delta_\Omega^\vee(y)$ for any $h\in\Omega$ 
and $t>0$.
By the first estimate in Lemma \ref{lem:local-mean-value-tube}, we get 
$$\sup_{t\ge0} \|F(\cdot+i(y+th))\|_p   \lesssim \Delta_\Omega^\vee(y)^{-\tfrac \nu q}\|F  \|_{ A_\nu^{p,q}(T_\Omega) }$$  for any $h\in\Omega$.
Thus, $ G(z):= F( z+iy)$   belongs to $H^p$ Hardy space on $T_\Omega$. As in \cite[Corollary 4.4]{BekolleEtAl2001}, it follows from the properties
of  $H^p$ Hardy spaces \cite{SW71} that $ \|G(\cdot+i(y+h))\|_p    \le    \|G(\cdot+iy)\|_p$ for any $ h\in\Omega$. Since $y$ is arbitrary in $\Omega$,  
\eqref{eq:tube-Lp-monotonicity} follows.
   \end{proof}

\begin{lem}
\label{lem:H2-A-density}
Let $\nu>n^*$ and $1\le p,q<\infty$.  Then, $   A_\nu^{2}(T_\Omega)\cap A_\nu^{p,q}(T_\Omega)$ is dense in $A_\nu^{p,q}(T_\Omega)$.
\end{lem}
\begin{proof}  
Fix $y_0\in\Omega$ and choose linearly independent vectors
$\eta_1,\dots,\eta_n\in\Omega^*$.  Let $\phi\in\mathcal S(\mathbb{ R}^n)$ be supported in the unit ball and satisfy
$\int\phi=1$. Set $\phi_\sigma(x):=\sigma^{-n}\phi(x/\sigma)$. Let $F\in A_\nu^{p,q}(T_\Omega)$ and let $\langle\cdot  ,\cdot \rangle$ be $\mathbb C$-bilinear form.  For
$\varepsilon,\sigma,a>0$ and a sufficiently large integer $N$, set
\begin{align*}
    F_{\varepsilon,\sigma,a}(z)    :=   G_{a,N}(z)    \int_{\mathbb{ R}^n}F(z-t+i\varepsilon y_0)\phi_\sigma(t)\,dt,\quad {\rm where}\quad G_{a,N}(z)    := \prod_{k=1}^n    \frac 
    1{\bigl(1-ia\langle\eta_k,z\rangle\bigr)^{ N}},
\end{align*}
for $z\in T_\Omega$.     $F_{\varepsilon,\sigma,a}$ is   holomorphic on $T_\Omega$, since it is obviously annihilated by   $\overline{\partial}_{z_j}$.
Note that 
\begin{equation*}
    |1-ia\langle \eta_k,x+iy\rangle|^2       =  (1+a |\langle\eta_k,y\rangle|)^2+a^2\langle\eta_k,x\rangle^2,
\end{equation*}by  $\eta_k\in\Omega^*$. Since  the $\eta_k$ form a basis, if   choose $N$ sufficiently large, we get
$     \|G_{a,N}(\cdot+iy)\|_2^2\lesssim   (1+|y|)^{- (2N-1)}  $ and  $  |G_{a,N}(z)|\le1$.
Then, $G_{a,N}\in H^2(T_\Omega)$,  and also $G_{a,N}\in A_\nu^{2}$ by
\begin{equation*}
    \| G_{a,N}\|_{A_\nu^{2}}^2\lesssim\int_0^\infty\int_D\delta_D(u)^{\nu-n/2}
 r^{2\nu-1}(1 + r)^{- (2N-1) }dudr<\infty
\end{equation*} if we take $ 2N-1 >2\nu $.
On the other hand,
$    \|F(\cdot+i(y+\varepsilon y_0))\|_p    \le    \|F(\cdot+i\varepsilon y_0)\|_p $ for $ y\in\Omega $  by the monotonicity in Lemma \ref{lem:tube-Lp-monotonicity}.
Hence,
\begin{equation*}
    \left \|        \int_{\mathbb{ R}^n} F(\cdot-t+i(y+\varepsilon y_0))\phi_\sigma(t)\,dt    \right\|_\infty    \le    \|F(\cdot+i\varepsilon y_0)\|_p\|\phi_\sigma\|_{p'} ,
\end{equation*}by Young's inequality, This  implies that
$F_{\varepsilon,\sigma,a}\in H^2\cap A_\nu^{2}(T_\Omega)$.  Since $|G_{a,N}|\le1$, we must have
$ \|  F_{\varepsilon,\sigma,a}(\cdot+iy)\|_p\leq\|F(\cdot+i(y+\varepsilon y_0))\|_p\|\phi_\sigma\|_{1}.$
Consequently, $F_{\varepsilon,\sigma,a}\in A_\nu^{p,q}(T_\Omega)$.

It remains to prove the approximation.  For fixed $y\in\Omega$, the map $t\mapsto F(\cdot+i(y+ty_0))$ is continuous in $L^p$ at $t=0$.  This follows from the
standard  $H^p$ continuity  \cite{SW71}, since $  F( \cdot +iy)$   belongs to $H^p$ by Lemma \ref{lem:tube-Lp-monotonicity}. By the monotonicity in Lemma
\ref{lem:tube-Lp-monotonicity} again,
\begin{equation*}
    \|F(\cdot+i(y+\varepsilon y_0))-F(\cdot+iy)\|_p    \le2\|F(\cdot+iy)\|_p.
\end{equation*}
Applying  Lebesgue's dominated convergence theorem with respect to
$d\mu_{\nu-n/2}(y)$, if denote $ F_\varepsilon (z):=F(z+i \varepsilon y_0 )$ we see that $  F_\varepsilon\rightarrow F$  as $\varepsilon\rightarrow0$ in $A_\nu^{p,q}(T_\Omega )$. Moreover,   convolution by
$\phi_\sigma$ is   continuous in the vector valued space
$L^q(\Omega,d\mu_{\nu-n/2}(y);L^p(\mathbb{ R}^n))$, and since $G_{a,N}(z)\to1$ pointwise as $a\to0$ and $|G_{a,N}|\le1$,
multiplication by $G_{a,N}$    converges to the identity in the same space by applying dominated convergence theorem again.
Choosing successively $\varepsilon_m,\sigma_m,a_m\downarrow0$, we see that  $F_{\varepsilon_m,\sigma_m,a_m}\to F$ in $A_\nu^{p,q}(T_\Omega)$.
\end{proof}
\subsection{Weighted Paley-Wiener theorem
and weighted Bergman kernel  }In the symmetric case, one has $M_\nu(\xi)=c_\nu\Delta(\xi)^{-\nu}$. But in the   nonhomogeneous case, we only have the
  estimate.

\begin{lem} \label{lem:Mnu-asymptotic}
Let $\nu>n^*$.  Then, for $  t>0$  and for every $\xi\in\Omega^*$, $    M_\nu(t\xi)=t^{-2\nu}M_\nu(\xi) $ and 
$    M_\nu(\xi)\approx \Delta_{\Omega^*}(\xi)^{-\nu}.$
\end{lem}
\begin{proof}
The homogeneity follows directly from \eqref{eq:Mnu-def} by the change of variables $y=t^{-1}y'$ and the identity
$\Delta_\Omega^\vee(t^{-1}y)=t^{-2}\Delta_\Omega^\vee(y)$.

For the asymptotic estimate, write $\xi=r(x,1)$ with $x\in D^*$ and
$r>0$. For $y=s(u,1)$ with $u\in D$ and $s>0$, note  that $    \Delta_\Omega^\vee(s(u,1))\approx s^2\delta_D(u)$ by
\eqref{eq:primal-weight-boundary} in Proposition \ref{prop:primal-weight-boundary}. Hence,
\begin{equation*}\begin{split}
 M_\nu(r(x,1)) &\approx \int_D\int_0^\infty   e^{-2rs(1+\langle x,u\rangle)}   \bigl(s^2\delta_D(u)\bigr)^{\nu-n/2}s^{n-1}\,ds\,du \\& \approx r^{-2\nu}
 \int_D   \frac{\delta_D(u)^{\nu-n/2}}        {(1+\langle x,u\rangle)^{2\nu}}\,du \approx r^{-2\nu}\delta_{D^*}(x)^{-\nu} \approx \Delta_{\Omega^*}(r(x,1))^{-\nu},
 \end{split}\end{equation*}
by using the estimate in Lemma \ref{lem:Gamma-integral2} for  $ \alpha=\nu-n/2>-1, \lambda=2\nu$.  The lemma  is proved.
\end{proof}

\begin{proof}[Proof of Theorem \ref{thm:weighted-PW}] (1)
$A_\nu^2(T_\Omega) $ is a  Hilbert space by the  pointwise estimate \eqref{eq:local-mean-value-tube}. 
Assume first that $g\in L^2(\Omega^*,M_\nu d\xi)$.   For any $y\in\Omega$, 
\begin{align*}
 \int_{\Omega^*}|g(\xi)|e^{-\langle y,\xi\rangle}\,d\xi &\le \left(\int_{\Omega^*}|g(\xi)|^2M_\nu(\xi)\,d\xi\right)^{1/2} \left(\int_{\Omega^*}e^{-2\langle
 y,\xi\rangle}
 M_\nu(\xi)^{-1}\,d\xi\right)^{1/2} <+\infty,
\end{align*}by the Cauchy-Schwarz inequality and  Gamma integral asymptotics \eqref{thm:Gamma-integral}, where 
  $ M_\nu(\xi)^{-1}\approx \Delta_{\Omega^*}(\xi)^{ \nu}$
  by Lemma \ref{lem:Mnu-asymptotic}. Thus, $e^{-\langle \cdot,y\rangle}g\in  L^1(\Omega^* ) $ and so \eqref{eq:weighted-PW-representation}
converges locally uniformly in $z\in T_\Omega$,  which  defines a holomorphic function.

On the other hand, since
$    M_\nu(\xi)^{-1}\approx \Delta_{\Omega^*}(\xi)^{ \nu}\lesssim |\xi|^{ 2\nu}$, and for fixed $y\in\Omega$, 
    $\langle \xi, y  \rangle > c_y |\xi|$ for all   $ \xi\in \Omega^*$ by Lemma \ref{lem:cone-compact}, we see that $e^{-2\langle y,\xi\rangle} M_\nu(\xi)^{-1}$ is bounded on  $  
    \Omega^*$. Thus,  
\begin{align*}
 \int_{\Omega^*}|g(\xi)|^2e^{-2\langle y,\xi\rangle}\,d\xi &\le C_y \int_{\Omega^*}|g(\xi)|^2M_\nu(\xi)\,d\xi  <+\infty,
\end{align*}for some constant $C_y>0$ depending on $y$, i.e. $g  e^{- \langle\cdot, y\rangle}\chi_{\Omega^*} \in L^2(\mathbb{R}^n )   $ for each $y$. 

Since $F(\cdot+iy)$ is the inverse  Fourier transform of $g  e^{- \langle\cdot, y\rangle}\chi_{\Omega^*}    $ for fixed $y$ by   \eqref{eq:weighted-PW-representation}, we have
\begin{equation}\label{eq:weighted-PW-representation1}
 \|F(\cdot+iy)\|_2^2 =\frac 1{(2\pi)^n} \int_{\Omega^*}|g(\xi)|^2 e^{-2\langle\xi,y\rangle}\,d\xi,
\end{equation}by Plancherel's formula.  Integrating over $y$ with respect to the measure $ d\mu_{\nu-\frac n2} (y)$, we get
 \begin{equation}\label{eq:weighted-PW-representation2} \|F \|_{A_\nu^{2}} ^2= \frac 1{(2\pi)^n}
 \int_{\Omega}\int_{\Omega^*} |g(\xi)|^2 e^{-2\langle\xi , y\rangle} d\xi  d\mu_{\nu-\frac n2} (y)= \frac 1{(2\pi)^n}\|g \|^2 _{
L^2(\Omega^*, M_\nu \,d\xi)}
\end{equation}
by Fubini's theorem. 
  \eqref{eq:weighted-PW-id} is proved. Let $\check{g}$ be the distribution whose  Fourier transform is $g$ extended to $\mathbb{R}^n$ by zero outside $\Omega^*$.
Then,  $\check{g}\in B_\nu^{2,2}$  since
\begin{equation}
 \|\check{g}\|_{ B_\nu^{2,2}} ^2= \frac 1{(2\pi)^n}\int_{\mathbb{ R}^n}|g(\xi)|^2
\sum_j \Delta_{\Omega^*}(\xi_j)^{-\nu} |\psi_j(\xi)|^2d\xi \approx\int_{\mathbb{ R}^n}|g(\xi)|^2 
 M_\nu (\xi)d\xi,\end{equation}
Here, $N_0^{-1}\leq\sum_j |\psi_j(\xi)|^2\leq 1$  and     $M_\nu(\xi)\approx \Delta_{\Omega^*}(\xi )^{-\nu} \approx \Delta_{\Omega^*}(\xi_j )^{-\nu} $   on  supp $\psi_j$ by Lemma 
\ref{lem:Delta-local-comparability}.

Conversely, let $F\in A_\nu^2(T_\Omega)$.  
Then, 
$  F( \cdot +iy_0)$ belongs to $H^2(T_\Omega)$ by     Lemma \ref{lem:tube-Lp-monotonicity}.  By the classical
Paley-Wiener Theorem  \ref{prop:Paley-Wiener-H2}, there exists
$g_{y_0}\in L^2(\Omega^*,d\xi)$ such that
  \begin{equation}\label{eq:Paley-WienerH2}
   F(x+i(y_0+y))
 =\frac 1{(2\pi)^n} \int_{\Omega^*}e^{i\langle x,\xi\rangle}
 e^{-\langle y,\xi\rangle}g_{y_0}(\xi)\,d\xi.
 \end{equation}
If $y_1$ is another  point of $\Omega$, compared with \eqref{eq:Paley-WienerH2} for  $y_1$, we see that
$e^{\langle y_0,\xi\rangle}g_{y_0}(\xi)
=e^{\langle y_1,\xi\rangle}g_{y_1}(\xi)$ almost everywhere.  Hence,  there
is a unique measurable $g$ on $\Omega^*$ such that
$g_{y_0}(\xi)=e^{-\langle y_0,\xi\rangle}g(\xi)$. Then,
\eqref{eq:weighted-PW-representation} follows from \eqref{eq:Paley-WienerH2}. By $F\in A_\nu^2(T_\Omega)$, we see that  $  F( \cdot +iy )\in L^2(\mathbb{R}^n )$ for almost all
  $y\in\Omega$. Then, \eqref{eq:weighted-PW-representation1} holds by  Plancherel's formula. Consequently,  $g\in L^2(\Omega^*,M_\nu d\xi)$ by 
  \eqref{eq:weighted-PW-representation2}.

 (2)
Fix $z\in T_\Omega$ and set $ k_z(\xi) :=   M_\nu(\xi)^{-1} e^{-i\langle\xi,\overline z \rangle}.$
Then,
\begin{equation*}
 \int_{\Omega^*}|k_z(\xi)|^2M_\nu(\xi)\,d\xi \lesssim
 \int_{\Omega^*}e^{-2\langle\xi,{\rm Im } z \rangle} \Delta_{\Omega^*}(\xi)^\nu\,d\xi\approx \Delta_{\Omega }^\vee({\rm Im } z)^{-\nu-\frac n2} <+\infty,
\end{equation*} by Lemma~\ref{lem:Mnu-asymptotic} and Lemma~\ref{thm:Gamma-integral}.
Thus, $\mathcal E_0 \check{k}_z\in A_\nu^2(T_\Omega)$ by part (1). Moreover, for every
$F \in A_\nu^2(T_\Omega)$, we can write $F=\mathcal E_0\check{ g}$ with $\check{g}\in B_\nu^{2,2}$ by part (1). Then, 
\begin{align*}
 \langle F,\mathcal E_0 \check{k}_z\rangle_{A_\nu^2(T_\Omega)}
 &= \frac 1{(2\pi)^n} \int_{\Omega^*}   g(\xi)\overline{k_z(\xi)}M_\nu(\xi)\,d\xi =\frac 1{(2\pi)^n} \int_{\Omega^*}e^{i\langle \xi, z\rangle}g(\xi)\,d\xi =F(z),
\end{align*}by part (1) again.
Therefore, $\overline{(\mathcal E_0 \check{k}_z)(w)}$ is the Bergman kernel, which is   given by \eqref{eq:weighted-Bergman-kernel}.
\end{proof}

\subsection{Discretization of  weighted mixed Bergman  norm }
  \begin{thm} \label{thm:Bergman-discretization}
Let
$    \nu>n^*,   $ $    1\le p,q<\infty,$
and let $\{y_j\} $ be a 
$\delta$-lattice in $(\Omega,d_\Omega)$.  Then, for every $F\in A_\nu^{p,q}(T_\Omega)$, we have
\begin{equation}\label{eq:Bergman-discrete-norm}
    \|F\|_{A_\nu^{p,q}(T_\Omega)}    \approx        \left   ( \sum_{j }        \Delta_\Omega^\vee(y_j)^\nu        \|F(\cdot+iy_j)\|_p^q\right)^{  1/q}.
\end{equation}
\end{thm}
\begin{proof} For  $y\in    B_{\Omega }(y_ j,2\delta )$, we have
$\Delta_\Omega^\vee(y)\approx\Delta_\Omega^\vee(y_j)$   by applying Lemma \ref{lem:Delta-local-comparability} to $ \Delta_\Omega^\vee(y ) =  
\Delta_{\Omega^*}(\mathcal{L}_{\Omega^*}^{-1} y  )^{-1} $ and using the isometry of $\mathcal{L}_{\Omega^*}^{-1}$.  Multiplying the first inequality in \eqref{eq:local-mean-value-tube} 
with $y =y_j$ by
$\Delta_\Omega^\vee(y_j)^\nu$ and then taking summation over $j$, we get
\begin{equation}\label{eq:discrete-less-continuous}\begin{split}
    \sum_j        \Delta_\Omega^\vee(y_j)^\nu        \|F(\cdot+iy_j)\|_p^q & \lesssim \sum_j    \int_{B_\Omega({y_j  },2\delta)}        \left\|F\left(\cdot+iy \right)\right\|_p^q 
    \Delta_\Omega^\vee(y )^\nu     d\mu_{-\tfrac n2} (y) \\& \lesssim     \int_{ \Omega }        \left\|F\left(\cdot+iy \right)\right\|_p^q    d\mu_{\nu-\tfrac n2} (y)  
    =\|F\|_{A_\nu^{p,q}(T_\Omega)}^q
\end{split}\end{equation}
by the uniformly finite overlap
property of balls $B_\Omega({y_j  },2\delta)$'s.

On the other side,   $ B_{\Omega }(y,2\delta  )\subset E_y(3\delta)$ for every $y$ by Lemma \ref{lem:metric-Dikin-comparison} (3) for $\Omega$.  Fix a number $c\in(0,1)$ with
$3\delta<1-c$.  Note that   dilations are   isometries for the Hessian metric, because
$K_{ty}=t^{-2}K_y$.  Hence, the points $\{y_j/c\}$ also form a $\delta$-lattice. Thus,  the ellipsoids $E_{y_j/c}(3\delta)$ cover
$\Omega$ and have uniformly finite overlap. 
For $    y\in E_{y_j/c}(3\delta),$ write $y=y_j/c+h$ with $\|h\|_{y_j/c}\le 3\delta$.  Then
$    y-y_j    =(1-c)\left(        \frac{y_j}{c}+\frac{h}{1-c}    \right).$
Since $3\delta/(1-c)<1$,   the vector $       \frac{y_j}{c}+\frac{h}{1-c}   \in E_{y_j/c}(3\delta/(1-c))\subset \Omega$ by  Lemma \ref{lem:metric-Dikin-comparison}  (1).  Therefore,
$y-y_j\in\Omega$, and so by the     monotonicity in  Lemma~\ref{lem:tube-Lp-monotonicity}, we have
\begin{equation}\label{eq:cell-monotonicity}
    \|F(\cdot+iy)\|_p    \le    \|F(\cdot+iy_j)\|_p.
\end{equation}

Now for $y$ in $E_{y_j/c}(3\delta)$, we have
$    \Delta_\Omega^\vee(y)  \approx    \Delta_\Omega^\vee(y_j/c)    =c^{-2}\Delta_\Omega^\vee(y_j).$
Hence,
\begin{align*}
    \|F\|_{A_\nu^{p,q}(T_\Omega)}^q    &\approx \sum_j   \int_{E_{y_j/c}(3\delta)}       \|F(\cdot+iy)\|_p^q        \Delta_\Omega^\vee(y)^{\nu-n/2}\,d y  \lesssim \sum_j
    \Delta_\Omega^\vee(y_j)^\nu        \|F(\cdot+iy_j)\|_p^q.
\end{align*}
This together with \eqref{eq:discrete-less-continuous} implies
\eqref{eq:Bergman-discrete-norm}.
\end{proof}

\section{Littlewood-Paley decomposition}

\subsection{Anisotropic cone lattice and    partition of unity}
From now on, fix a $0<\delta<  10^{-3}$ and a   $\delta$-lattice $\{\xi _j\} $ in $(  \Omega^*  ,d_{\Omega^*})$.   Then,
  \begin{equation}\label{eq:block-chain}
    B_{\Omega^*}(\xi _j,2\delta)    \subset    E_{\xi_j}  (a)    \subset    E_{\xi _j}  (b)    \subset    B_{\Omega^*}(\xi_j,10\delta)
\end{equation}
for every $j$, if we take $a=3\delta, b=5\delta$, by Lemma \ref{lem:metric-Dikin-comparison} (3).
Denote $    Q_j:=E_{\xi_j} (a)   $ and $    Q_j^*:=E_{\xi _j} (b).$

\begin{prop}\label{prop:anisotropic-covering}
$\{Q_j\} $ covers $\Omega^*$  and   $\{Q_j^*\} $ has uniformly finite overlap, i.e. there  exists $N<\infty$, depending only on $\Omega$ and the fixed parameter $\delta$, such that
$    \#\{k:Q_k^*\cap Q_j^*\neq\varnothing\}\le N$ for every $j$.  Moreover, $    |Q_j^*|        \approx    \Delta_{\Omega^*} (\xi _j)^{n/2} $ and  for $\xi \in
Q_j^*$, we have $    \Delta_{\Omega^*} (\xi )    \approx    \Delta_{\Omega^*} ( \xi _j) .$
All implicit constants are independent of $j$. 
\end{prop}

\begin{proof}
Since the metric balls $B_{\Omega^*}(\xi _j,2\delta)$ cover $ \Omega^*  $, the first inclusion in \eqref{eq:block-chain} implies
$ {\Omega^*}=\bigcup_jQ_j$. If $Q_j^*\cap Q_k^*\neq\varnothing$, then $    B_{\Omega^*}(\xi _j,10\delta)    \cap    B_{\Omega^*}(\xi _k,10\delta)
\neq\varnothing $ by
\eqref{eq:block-chain}.
The finite intersection property follows from Lemma \ref{lem:lattice-existence}.
The   Euclidean volume of the ellipsoid $Q_j^*$ is $    |Q_j^*|    =\omega_n b^n(\det H_{\xi_j})^{-1/2}.$ The equivalence $    \Delta_{\Omega^*} (\xi )    \approx    
\Delta_{\Omega^*} ( \xi _j)  $ follows
from Lemma \ref{lem:Delta-local-comparability}.
\end{proof}

Choose a function $\vartheta\in C_c^\infty(\mathbb{ R}^n)$ such that
$    0\le\vartheta\le1,       \vartheta(u)=1$ for $|u|\le a$ and $\supp\vartheta\subset B(0,b).$ For every $j$, define
\begin{equation}\label{eq:precutoff}
    \varphi_j(\xi)    :=    \vartheta\left(H_{\xi_j}^{1/2}(\xi-\xi_j)\right),\qquad \psi_j(\xi)    :=    \frac{\varphi_j(\xi)}{\mathcal R(\xi)},
\end{equation} for $ \xi\in\Omega^* $, where $    \mathcal R(\xi)    :=\sum \varphi_j(\xi)$. Such $\{\psi_j\}$ and $\{\xi_j\}$ are called an {\it admissible Littlewood-Paley 
system}.
\begin{lem}\label{lem:R-uniform-bounds} (1)
There exists $N_0<\infty$ such that    for any $ \xi\in\Omega^*$, $    1\le \mathcal R(\xi)\le N_0.$
\\
 (2) For every $j $,
$   \psi_j\in C_c^\infty(\Omega^*),$ $    \supp \psi_j\subset Q_j^*,$ $    0\le \psi_j\le1 $, and satisfies
$    \sum_{j } \psi_j(\xi)=1$ for all $\xi\in\Omega^*,$
where the sum   is locally uniformly finite.
\end{lem}
\begin{proof} (1)
For every $\xi\in\Omega^*$, there exists $j$ with $\xi\in Q_j$.
Therefore, $\varphi_j(\xi)=1$ and $\mathcal R(\xi)\ge1$.  On the other
hand, if $\varphi_j(\xi)\neq0$, then $\xi\in Q_j^*$.  By the finite overlap
property in  Proposition~\ref{prop:anisotropic-covering}, there exist at most
$N_0$ terms that can be nonzero at each point.  Since each
$0\le\varphi_j\le1$, the upper bound of $\mathcal R$ follows.

(2)  Since
$\supp\varphi_j\subset Q_j^*\Subset\Omega^*$, the quotient  $\psi_j $ in
\eqref{eq:precutoff} extends smoothly by zero to $\mathbb{ R}^n$.
\end{proof}

\begin{lem}\label{lem:transition-matrices}
There exists $C\ge1$ such that, whenever $Q_j^*\cap Q_k^*\neq\varnothing$, we have
\\
(1) $    C^{-1}H_{\xi_j}   \leq    H_{\xi_k}  \leq    CH_{\xi_j}.$
\\
(2) $\left|H_{\xi_k}^{1/2}(\xi_j-\xi_k)\right|    \le C.$
\end{lem}
\begin{proof} (1)
If $Q_j^*\cap Q_k^*\neq\varnothing$, then $d_{\Omega^*}(\xi_j,\xi_k)\le 20\delta<\frac 1{50}$ by the assumption of $\delta$.  Then, the    Hessian  estimate in Lemma
\ref{lem:metric-Dikin-comparison} (2) implies (1).

(2) By the inclusion in Lemma
\ref{lem:metric-Dikin-comparison} (3) at $\xi_k$ and the bound $d_{\Omega^*}(\xi_j,\xi_k)\le  1/{50}$, we see that $\xi_j\in E_{\xi_k}(3 /100)$,  and so
$   \bigl|H_{\xi_k}^{1/2}(\xi_j-\xi_k)\bigr|   = \|\xi_j-\xi_k\|_{\xi_k } \le 3/100,$
which is (2).
\end{proof} The following is the Littlewood-Paley decomposition  for functions in $    \mathcal D_{\Omega^*}.$
\begin{prop}\label{prop:LP-resolution-test-class}
If $f\in\mathcal D_{\Omega^*} $, then $     f    =    \sum_{j } f*\check{\psi}_j $ in $\mathcal S(\mathbb{ R}^n)$, where only finitely many terms in the sum
  are nonzero.    Equivalently, $    \widehat f    =    \sum_{j }\widehat f\, \psi_j.$
\end{prop}
\begin{proof}
Since the compact set $\supp\widehat f\Subset\Omega^*$ meets only finitely many
of   $Q_j^*$'s,  the summation  $      \sum_{j }\widehat f\, \psi_j $ is finite, and $    \widehat f    =    \sum_{j }\widehat f\, \psi_j
$ holds by $\{\psi_j\}$    a  partition of unity of $\Omega^*$. Taking the inverse Fourier transform, we get the result.
\end{proof}

\subsection{Estimates for  Littlewood-Paley kernel $   \check{ \psi}_j $}  
\begin{lem}\label{prop:uniform-normalized-derivatives}
For every integer $k\ge0$, the family  of functions 
\begin{equation}\label{eq:mj}
      m_j(u):=\psi_j\left(\xi_j+H_{\xi_j}^{-1/2}u\right) =    \frac{\vartheta(u)}    {\mathcal R\left(\xi_j+H_{\xi_j}^{-1/2}u\right)},
\end{equation}
 for $| u|<b $, is bounded in $C_c^k(B(0,b))$.
\end{lem}
\begin{proof}
Let $    J_j:=\{k:Q_k^*\cap Q_j^*\neq\varnothing\}.$ By Proposition~\ref{prop:anisotropic-covering}, $\sharp J_j $ are uniformly bounded. Note that
\begin{align}\label{eq:R-j-k}
    \mathcal R\left(\xi_j+H_{\xi_j}^{-1/2}u\right)    & =    \sum_{k\in J_j}    \vartheta\Bigl(        H_{\xi_k}^{1/2}(\xi_j-\xi_k)
    +H_{\xi_k}^{1/2}H_{\xi_j}^{-1/2}u    \Bigr)
\end{align}  where
the linear maps $H_{\xi_k}^{1/2}H_{\xi_j}^{-1/2}$ and the
vectors $    H_{\xi_k}^{1/2}(\xi_j-\xi_k)$   are uniformly bounded by Lemma~\ref{lem:transition-matrices}.  Since $\vartheta$ is a fixed $C_c^\infty$ function,
every derivative of each
summand of \eqref{eq:R-j-k} is uniformly bounded. Moreover, the number of summands is uniformly bounded. Hence, 
\begin{equation*}
    \sup_{j\ }    \sup_{|u|<b}  \left  |\partial_u^\alpha \left( \mathcal R\left(\xi_j+H_{\xi_j}^{-1/2}u\right)\right)\right|    \le C_\alpha,
\end{equation*}for every multi-index $\alpha$.
   By Lemma~\ref{lem:R-uniform-bounds}, $\mathcal R $ has the uniform upper  and lower bounds. Now
differentiating  the quotient \eqref{eq:mj} repeatedly,  we see  that
$    \sup_{j }    \sup_{|u|<b}  |\partial_u^\alpha m_j(u)|    $ is bounded.
\end{proof}

\begin{prop}\label{thm:uniform-L1-LP-kernels}
For every integer $k\ge0$,  there exists $C_k<\infty$ such that for every $j$,
\begin{align}\label{eq:anisotropic-kernel-decay} 
    |\check{\psi}_j(x)|   & \le    C_k    (\det H_{\xi_j})^{-1/2}    \left(        1+\left|H_{\xi_j}^{-1/2}x\right|    \right)^{-k},  \qquad x\in\mathbb{ R}^n,
\\  \label{eq:anisotropic-kernel-decay1}  \|\check{\psi}_j\|_{p}  &  \lesssim    \Delta_{\Omega^*} (\xi_j)^{\frac n2(1-\frac1{ p})},  \qquad \qquad \qquad \qquad  \qquad 1\le 
p\le\infty.
  \end{align}
Consequently, $    \|f*\check{\psi}_j\|_{p}     \lesssim\|f\|_{p} $    for $1\le p\le\infty $.
\end{prop}

\begin{proof} By definition and   changing variables $    \xi=\xi_j+H_{\xi_j}^{-1/2}u $, we get
\begin{equation}\label{eq:kernel-normalized-formula}
   \check{ \psi}_j(x)    = \frac 1{(2\pi)^n} \int e^{i\langle \xi,x\rangle}\frac {  \vartheta\left(H_{\xi_j}^{1/2}(\xi-\xi_j)\right)}{\mathcal R(\xi)} d\xi= (\det
   H_{\xi_j})^{-1/2}    e^{i\langle \xi_j,x\rangle}     \check m_j\left(H_{\xi_j}^{-1/2}x\right).
\end{equation}
Since   $\|m_j\|_{C_c^{2k}(B(0,b))}$  is  uniformly bounded  by  Lemma \ref{prop:uniform-normalized-derivatives},  we get
\begin{equation}\label{eq:uniform-checkm-decay}
    |\check m_j(v)| =(2\pi)^{-n}(1+|v|^2)^{-k}\left|\int e^{i\langle u,v\rangle}(1-\Delta_u)^k m_j(u)\,du \right |   \le C_k(1+|v|)^{-k}
\end{equation}
uniformly in $j$, by  integration by parts repeatedly, where $\Delta_u$ is the standard Laplacian in $u$.  Substituting \eqref{eq:uniform-checkm-decay} into 
\eqref{eq:kernel-normalized-formula}, we get
\eqref{eq:anisotropic-kernel-decay}. Then,
\begin{equation}\label{eq:anisotropic-kernel-decay0} 
    \|\check{\psi}_j\|_p   \le    C_k(\det H_{\xi_j})^{-1/2}       \left  \| \check m_j\left(H_{\xi_j}^{-1/2} \cdot \right) \right\|_p
    \lesssim \left(\det H_{\xi_j}\right)^{\frac1{2p}-\frac12}.
\end{equation}by using \eqref{eq:kernel-normalized-formula}, if we take $pk>n$ and change variables $x=H_{\xi_j}^{1/2}v$.
  The last estimate follows from Young's inequality and $\|\check{\psi}_j\|_{1}$ uniformly bounded.
\end{proof}

 \section{   Besov spaces}\label{section:Littlewood-Paley decomposition}
\subsection{Besov spaces with spectrum in the dual cone}
Since every $ \psi_j$ is compactly supported in the interior of $\Omega^*$, the convolution $f*\check{\psi}_j$ depends only on the class of $f$
modulo $\mathcal S'_{\partial\Omega^*}$. For $\nu\in\mathbb{ R}$ and $1\le p,q <\infty$,
the {\it Besov space} $B_\nu^{p,q} $ is the space of equivalence classes
$    B_\nu^{p,q}     :=    \{        f\in\mathcal S'_{\overline{\Omega^*}}:        \|f\|_{B_\nu^{p,q}}<\infty     \}    \big/\mathcal
    S'_{\partial\Omega^*},$
 where $ \|\cdot\|_{B_\nu^{p,q}}$ is defined by \eqref{eq:Besov}.

\begin{prop}\label{prop:Besov-nullspace}
For $f\in\mathcal S'_{\overline{\Omega^*}}$, $    \|f\|_{B_\nu^{p,q}}=0$ if and only if $        f\in\mathcal S'_{\partial\Omega^*}.$
Consequently, \eqref{eq:Besov} induces a   norm on the quotient space.
\end{prop}
\begin{proof}
If $\supp\widehat f\subset\partial\Omega^*$, then $\widehat f\, \psi_j=0$ for every $j$  and so  $f*\check{\psi}_j=0$. Thus, $    \|f\|_{B_\nu^{p,q}}=0$.
Conversely, assume that $f*\check{\psi}_j=0$ for every $j$. For any given  $\eta\in C_c^\infty(\Omega^*)$, since only finitely many $Q_j^*$ meet
$\supp\eta$,   $    \eta    =    \eta\sum_j \psi_j$ is a finite sum.  It follows that $\eta\widehat f=0$.  Hence, the restriction of
$\widehat f$ to $\Omega^*$ vanishes.  Because $\supp\widehat f\subset\overline{\Omega^*}$, we conclude that $\supp\widehat f\subset\partial\Omega^*$.
\end{proof}

We   also use another family of enlarged nonnegative cutoffs  $\{ \chi_j\}$ satisfying
  \begin{equation}\label{eq:fat-cutoffs}
   \chi_j\equiv1 \quad  {\rm on}\quad  Q_j^*,  \qquad   \supp \chi_j\subset E_{\xi_j} (b_1), 
\qquad\left\|\chi_j\left(\xi_j+H_{\xi_j}^{-1/2}\cdot\right)\right\|_{C ^k(B(0,b_1))}\lesssim 1,
 \end{equation}
for   $b_1=6\delta >b=5\delta  $, $k=1,2,\dots$, where the implicit constants only depend  on $k$.    In particular, $    \sup_j\|\check{\chi}_j\|_1<\infty $ by Proposition 
\ref{thm:uniform-L1-LP-kernels}.
The   definition of the space $B_\nu^{p,q} $ is   independent of  the choice of an admissible   Littlewood-Paley system (cf. \cite[Lemma~3.8]{BekolleEtAl2004} for the symmetric 
case) by the following proposition. 

\begin{prop}\label{thm:Besov-independence}  For two  admissible Littlewood-Paley
systems $\{\xi_j,\psi_j\}$ and $\{\zeta_k,\varphi_k\}$, we have 
\begin{equation}\label{eq:Besov-equivalent-systems}
           \|f\|_{B_\nu^{p,q}} \approx \left(\sum_j\Delta_{\Omega^*} (\xi_j)^{-\nu}        \|f*\check{\psi}_j\|_p^q \right)^{\frac 1q}   \approx           
           \left(\sum_k\Delta_{\Omega^*}
           (\zeta_k)^{-\nu}
        \|f*\check{\varphi}_k\|_p^q\right)^{\frac 1q} .
\end{equation} 
\end{prop}

\begin{proof}  For any fixed $k$, let
$    J(k)    :=    \{        j:        \supp \psi_j        \cap        \supp \varphi_k        \neq\varnothing    \} $. Then, $|J(k)|\le N$ by the finite overlap property for   a 
$\delta$-lattice and a $\delta'$-lattice with $0<\delta, \delta'<10^{-3}$.  Hence,   $   \check{ \varphi}_k    =    \sum_{j\in J(k)}\check{\varphi}_k*\check{\psi}_j $, and so
\begin{equation}\label{eq:cross-system-local}
    \|f*\check{\varphi}_k\|_p\le    \sum_{j\in J(k)}\|f*\check{\varphi}_k*\check{\psi}_j\|_p     \le    C\sum_{j\in J(k)}\|f*\check{\psi}_j\|_p,
\end{equation}
by Young's inequality and the uniform  bound of $\|\check{\varphi}_k\|_1$.
Whenever $j\in J(k)$, $d_{\Omega^*}(\xi_j,\zeta_k)<10\delta+10\delta'<1/50$. Thus,  we can apply Lemma~\ref{lem:Delta-local-comparability} to get $
    \Delta_{\Omega^*} (\zeta_k)    \approx    \Delta_{\Omega^*} (\xi_j) $, and so
\begin{equation*}     \sum_k\Delta_{\Omega^*} (\zeta_k)^{-\nu}
        \|f*\check{\varphi}_k\|_p^q\lesssim
    \sum_j\Delta_{\Omega^*} (\xi_j)^{-\nu}        \|f*\check{\psi}_j\|_p^q.
\end{equation*}
  The converse inequality follows by exchanging $\{\psi\}_j $ and  $\{\varphi\}_k$.
\end{proof}

\subsection{Canonical representative  of   Besov classes}  Besov space can be embedded in the usual space of tempered distributions under the   restriction of indices.

\begin{thm} 
\label{prop:Besov-canonical-Sprime}
Assume $\nu>n^*,$    $    1\leq p<\infty,$ $    1\le q<\widetilde q_{\nu,p}$, where $\widetilde q_{\nu,p}$ is given in Theorem \ref {thm:boundary-values}.  If $f\in B_\nu^{p,q} $, then the series
\begin{equation}\label{eq:canonical-representative-series}
    \mathfrak R f    :=    \sum_{j } f*\check{\psi}_j
\end{equation}
converges in $\mathcal S'(\mathbb{ R}^n)$  and satisfies $    \supp\widehat{ \mathfrak R f}\subset\overline{\Omega^*}.$   Moreover,  $    \mathfrak R:    B_\nu^{p,q} 
\longrightarrow\mathcal S'(\mathbb{ R}^n)   $
     is continuous, injective, and does not depend on the  choice of the  admissible
Littlewood-Paley system.
\end{thm}

$ \mathfrak R f$
is called  the  {\it canonical representative} of a  Besov class $f$.
To prove the theorem, we need $L^p$ estimates for Littlewood-Paley block $ f*\check{\psi}_j $.

\begin{lem}\label{lem:Schwartz-flatness-Delta}
Let $f\in\mathcal S_{\Omega^*}:=     \{        f\in\mathcal S(\mathbb{ R}^n):        
\supp\widehat f\subset\overline{\Omega^*}    \}$. Then, for every multi-index $\gamma$ and every $M,N\ge0$, there exists a Schwartz seminorm $p_L $ and a constant
$C>0$  only depending on $\gamma, M,N,\Omega^* $ such that
\begin{equation}\label{eq:Schwartz-flatness-Delta}
    |\partial^\gamma  \widehat{f}(\xi)|    \le    C\,p_L(  \widehat{f})\,    \frac {   \Delta_{\Omega^*} (\xi)^M }{   (1+|\xi|)^{ N}},    \qquad \xi\in\Omega^*.
\end{equation}
\end{lem}
\begin{proof}
Because $ \widehat{ f}$ is smooth on $\mathbb{ R}^n$ and vanishes identically on the open complement of $\overline{\Omega^*}$, all of its derivatives vanish
on $\partial\Omega^*$. By Taylor's formula at a nearest boundary point, we get that for any integer $L_0$,
\begin{equation}\label{prop:Taylor-nearest-boundary}
    |\partial^\gamma \widehat{ f}(\xi)|    \le    C\,p_{L}( \widehat{ f})\,    \dist(\xi,\partial\Omega^*)^{L_0}    (1+|\xi|)^{-N},
\end{equation}
when $\dist(\xi,\partial\Omega^*)\le1$,  for suitable  Schwartz seminorm $p_L $. On the other hand, 
\begin{equation*}
    \dist(\xi,\partial\Omega^*)^2    \lesssim    s^2\delta_{D^*}(u)^2    \lesssim    s^2\delta_{D^*}(u)    \approx    \Delta_{\Omega^*} (\xi),
\end{equation*}
if write $\xi=s(u,1)$ with $u\in D^*$, by  \eqref{eq:Phi-cross-section-asymp}-\eqref{eq:cone-distance}. 
Substituting it into \eqref{prop:Taylor-nearest-boundary} with
  $L_0>2M$, we get   \eqref{eq:Schwartz-flatness-Delta}.  On the region where $\dist(\xi,\partial\Omega^*)\geq 1$, the same 
  conclusion follows from the rapid decay of Schwartz functions   and $\Delta_{\Omega^*} (\xi)\gtrsim1$.  \end{proof}

\begin{prop}\label{prop:localized-Schwartz}
Let $f\in\mathcal S_{\Omega^*}$, $1\le p\le\infty$.  Then, for every
$M,N\ge0$,  there exist constant $C>0$, only depending on $ M,N,\Omega^*,p,$ and Schwartz seminorm $p_L $  such that
\begin{equation}\label{eq:localized-Schwartz}
    \|f*\check{\psi}_j\|_p    \le    C\,p_L( \widehat{ f})\,  \frac {    \Delta_{\Omega^*}(\xi_j)^{M+\tfrac{n}{2 }(1-\tfrac 1p)}  }{  (1+|\xi_j|)^{ N}}.
    \end{equation}
\end{prop}
\begin{proof}
Note that
\begin{equation*}
    f*\check{\psi}_j(x)=\frac 1{(2\pi)^n} \int_{\mathbb{R}^n} e^{i\langle \xi,x\rangle}\widehat{f}(\xi)\frac {  \vartheta\left(H_{\xi_j}^{ 1/2}(\xi-\xi_j)\right)}{\mathcal
    R(\xi)} d\xi     =    (\det H_{\xi_j})^{-1/2}    e^{i\langle\xi_j,x\rangle}    \check a_j(H_{\xi_j}^{-1/2}x),
\end{equation*} by changing variables $\xi=\xi_j +H_{\xi_j}^{- 1/2}  u $, where $ \check a_j$ is the inverse Fourier transform of
$    a_j(u)    :=      \widehat{f}  (\xi_j+H_{\xi_j}^{-1/2}u )m_j(u),$
and $m_j$ is the normalized multiplier in \eqref{eq:mj}.  The support of $a_j$ is contained in the fixed Euclidean ball $B(0,b)$.  Applying the estimate in
Lemma~\ref{lem:Schwartz-flatness-Delta} to $a_j$,  we get  
\begin{equation}\label{eq:aj-C-L}
   \sup_{|\gamma|\leq L_0}  \| \partial^\gamma a_j\|_\infty     \le    C\,p_L(  \widehat{f})\,   \Delta_{\Omega^*}(\xi_j)^M(1+|\xi_j|)^{-N+L_0}.
\end{equation}by Lemma \ref{lem:positive-functional-Dikin} (2) and the local constancy of
$\Delta_{\Omega^*} (\xi )$ and $|\xi|$ on $Q_j^*$.
Taking $L_0>n$, we get
\begin{equation*}
    |\check a_j(v)|    \le    C\,p_L(\widehat f)\,   \Delta_{\Omega^*}(\xi_j)^M(1+|\xi_j|)^{-N+L_0}(1+|v|)^{-L_0},
\end{equation*}   by the argument in \eqref{eq:uniform-checkm-decay}.  Consequently,
\begin{equation*}
    \|f*\check{\psi}_j\|_p    \le    C\,p_L(\widehat f)\,   \Delta_{\Omega^*}(\xi_j)^M(1+|\xi_j|)^{-N+L_0}    (\det H_{\xi_j})^{\frac1{2p}-\frac12}.
\end{equation*} by changing variables $x=H_{\xi_j}^{1/2}v$.   Since $ (\det H_{\xi_j})^{\frac1{2p}-\frac12}    \approx
\Delta_{\Omega^*}(\xi_j)^{\tfrac{n}{2 }(1-\tfrac 1p)} $,  the estimate with  $N$ replaced by $N+L_0$  gives us \eqref{eq:localized-Schwartz}.
\end{proof}

\begin{cor}\label{cor:S-Omega-in-all-Besov}
For every $\nu\in\mathbb{ R}$ and $1\le p,q<\infty$, we have  continuous inclusion $    \mathcal S_{\Omega^*}\subset B_\nu^{p,q} $   with respect
to the Schwartz topology.
In particular, every $f\in\mathcal S_{\Omega^*}$ has the Littlewood-Paley expansion \eqref{eq:LP-Schwartz-convergence}, which converges  in $\mathcal S(\mathbb{
R}^n)$.
\end{cor}

\begin{proof}  
Substitute \eqref{eq:localized-Schwartz} into the Besov norm    \eqref{eq:Besov} to get
\begin{equation}\label{eq:sum-Delta-j}\begin{split}
   \|f\|_{B_\nu^{p,q}}^q  & \lesssim p_L( \widehat{ f})^q   \sum_j  \frac {  \Delta_{\Omega^*}(\xi_j)^{ \beta} }{   (1+|\xi_j|)^{ qN}} \lesssim   p_L( \widehat{ f})^q   \sum_j  
   \frac 
   {  \Delta_{\Omega^*}(\xi_j)^{ \beta-\frac n2} }{   (1+|\xi_j|)^{ qN}} |B_{\Omega^*}(\xi _j, \delta/2)| \\
   &\lesssim     p_L( \widehat{ f})^q  \int_{\Omega^*}  \frac {  \Delta_{\Omega^*}(\xi )^{\beta-\frac n2} }{   (1+|\xi |)^{ qN}} d\xi    
   \leq p_L( \widehat{ f})^q \int_0^\infty \int_{D^*}  \frac {  \delta_{D^*}(x)^{ \beta-\frac n2}  s^{ 2\beta-1} }{   (1+s)^{ qN}} dsdx\lesssim p_L( \widehat{ f})^q
 \end{split}\end{equation}if we choose $M$ so large that
$   \beta:= -\nu+q\left(M+\frac{n}{2p'}\right) >n/2-1$, and then $N$ so large that $qN>2\beta$,  by the mutual  disjointness of balls $B_{\Omega^*}(\xi _j, \delta/2)$'s and
\eqref{eq:Phi-cross-section-asymp}.  Here $D^*$ is smooth and bounded. Thus, the inclusion is continuous with respect to the Schwartz topology.    

To prove \eqref{eq:LP-Schwartz-convergence}, note first that the identity holds   because $\sum_j \psi_j=1$ on $\Omega^*$ and $\widehat f$ vanishes
to infinite order on the boundary.  Since the
estimate  \eqref{eq:Schwartz-flatness-Delta}  also holds after multiplying by powers of $\xi$,  we see that  every Schwartz seminorm of   $\widehat{f} 
-\sum_{j\leq N} 
\widehat{f  }{\psi}_j $ tends to zero.  
\end{proof}

We also need  the estimate for   Schwartz functions without
the assumption of  vanishing at
$\partial\Omega^*$.

\begin{lem}\label{lem:Schwartz-fat-localization}
Let $1\le r\le\infty$.  For every $N\ge0$, there is a Schwartz seminorm
$p_L$ such that
\begin{equation}\label{eq:Schwartz-fat-localization}
    \|\varphi*\check{\chi}_j\|_r    \lesssim p_L(\varphi)\,   \frac {   \Delta_{\Omega^*}(\xi_j)^{\frac n{2  r'}}}{    (1+|\xi_j|)^{ N}},
\end{equation} for any $\varphi\in\mathcal S(\mathbb{ R}^n)$, 
where $\{\chi_j\}$ are     cutoffs given by 
\eqref{eq:fat-cutoffs}, and the implicit constant only depends on $N,r,\Omega^*, L$ and $\{\chi_j\}$.
\end{lem}

\begin{proof} Note that
\begin{equation}\label{eq:phi-j,y}
      \varphi*\check{\chi}_j(x)    =\frac{1}{(2\pi)^n}\int  e^{i\langle\xi ,x\rangle}  \widehat{\varphi}(\xi) \chi_j(\xi)d\xi    =
    (\det H_{\xi_j})^{-1/2}    e^{i\langle\xi_j, x\rangle}    \check a_{j,\varphi}\left(H_{\xi_j}^{-1/2}x\right),
\end{equation} as in \eqref{eq:P-j,y}, where $\check a_{j,\varphi}$ is the inverse Fourier transform of 
\begin{equation}\label{eq:phi-j,y2}
    a_{j,\varphi}(u)    :=    \widehat \varphi\left(\xi_j+H_{\xi_j}^{-1/2}u\right)    \chi_j\left(\xi_j+H_{\xi_j}^{-1/2}u\right),
\end{equation}
 supported  in $|u|<b_1$. By the uniform derivative
estimate for $\chi_j$'s in \eqref {eq:fat-cutoffs}, together with the Schwartz decay of
$\widehat \varphi$,  we see that
for every integer $M_0$,
\begin{equation*}
    |\check a_{j,\varphi}(v)|  \lesssim (1+|\xi_j|)^{-N}(1+|v|)^{-M_0}p_L(\varphi)   .
\end{equation*}
  Taking the $L^r$ norm and
using $\sqrt{\det H_{\xi_j}}\approx \Delta_{\Omega^*}(\xi_j)^{-n/2}$, we get
\eqref{eq:Schwartz-fat-localization}.
\end{proof}

\begin{proof}[Proof of Theorem \ref{prop:Besov-canonical-Sprime}]
Let $\varphi\in\mathcal S(\mathbb{ R}^n)$.  Since
$ \chi_j\equiv1$ on $\supp \psi_j$, $    \langle f*\check{\psi}_j,\varphi\rangle    =    \langle f*\check{\psi}_j,\varphi*\check{\chi}_j\rangle.$ Hence, we have
\begin{equation}\label{eq:Sprime-pairing-one-block}
    |\langle f*\check{\psi}_j,\varphi\rangle|     \lesssim   \|f*\check{\psi}_j\|_p   \Delta_{\Omega^*}(\xi_j)^{\frac n{2p}}(1+|\xi_j|)^{-N} p_L(\varphi) ,
\end{equation}
by H\"older's inequality and Lemma~\ref{lem:Schwartz-fat-localization} with $r=p'$.
Suppose first that $1<q<\infty$.  Set $    a_j:=\Delta_{\Omega^*}(\xi_j)^{-\nu/q}\|f*\check{\psi}_j\|_p.$
Then, $\{a_j\}\in\ell^q$ by $f\in B_\nu^{p,q}$, and
\begin{equation}\label{eq:canonical-representative0}
\begin{aligned}
    \sum_j|\langle f*\check{\psi}_j,\varphi\rangle|    &  \lesssim p_L(\varphi)\|f\|_{B_\nu^{p,q}}
    \left(        \sum_j     \frac {   \Delta_{\Omega^*}(\xi_j)^\beta}{(1+|\xi_j|)^{ Nq'} }   \right)^{1/q'}\\ &\lesssim p_L(\varphi)\|f\|_{B_\nu^{p,q}} \left(  \int_{\Omega^*}  
    \frac 
    {\Delta_{\Omega^*}(\xi )^{\beta-n/2}}{(1+|\xi |)^{ Nq'}} d\xi \right)^{1/q'}
    \lesssim p_L(\varphi)\|f\|_{B_\nu^{p,q}},
\end{aligned}
\end{equation}
where $    \beta    =q'\left(\frac\nu q+\frac n{2p}\right).$ The hypothesis $q<\widetilde q_{\nu,p}$ is exactly $\beta>n/2-1$, under which the last integral is finite
once $N$ is sufficiently large,  by the estimate for $\Delta_{\Omega^*}(\xi ) $ in  \eqref{eq:cone-distance}. Similarly, 
\begin{equation}\label{eq:tail}
\Big |\Big\langle\sum_{ j>m} f*\check{\psi}_j,\varphi\Big\rangle\Big|
  \lesssim p_L(\varphi)
\Big(\sum_{j>m} \Delta_{\Omega^*}(\xi_j)^{-\nu}\|f*\check{\psi}_j\|_p^q\Big)^{1/q}\rightarrow 0
\end{equation}
as $m\rightarrow+\infty$. So
 \eqref{eq:canonical-representative-series} converges  in $\mathcal S'$ and $\mathfrak R$ is continuous.
Note that for fixed $k$,
\begin{equation*}
   (\mathfrak R  f)*\check{\psi}_k=\sum_j f*\check{\psi}_j *\check{\psi}_k
=\mathcal F^{-1}\left(\psi_k\sum_j \psi_j\widehat f\right)= f*\check{\psi}_k.
\end{equation*}
 It is a finite summation. So $
 \mathfrak R  f-f\in \mathcal S'_{\partial\Omega^*}$. Hence, $\mathfrak R$ is injective.

For $q=1$, \eqref{eq:canonical-representative0} follows directly from \eqref{eq:Sprime-pairing-one-block}, since
$    \nu+\frac n{2p}>n^*$ and the remaining factor can be bounded uniformly after choosing $N$ large. 

For $f\in\mathcal D_{\Omega^*}$,  the series \eqref{eq:canonical-representative-series} is finite and equals
$f$, independent  of   admissible Littlewood-Paley system.  Since
$\mathcal D_{\Omega^*}$ is dense in $B_\nu^{p,q} $ by the following \ref{prop:Besov-Banach-density},  and $\mathfrak R$ associated with any admissible system is continuous, the
realization is independent of the choice of the admissible   system.
\end{proof}

\subsection{Besov duality and generalized wave operators} 

Theorem \ref{thm:besov-properties}  follows from the following three propositions. The following  proposition can be 
proved similarly   as in  \cite[Proposition 3.25]{BekolleEtAl2004}. We omit details.
    
\begin{prop}\label{prop:Besov-Banach-density}
For $1\le p,q<\infty$ and $\nu\in\mathbb{ R}$,  $B_\nu^{p,q} $ is a Banach space with $\mathcal D_{\Omega^*}$   dense in it.  
\end{prop}

Define the {\it distributional pairing} for $ f\in  B_s^{p,q}      $ and $g\in  B_{-s q'/q}^{p',q'} $ as
\begin{equation}\label{eq:pairing}
   \langle f,g\rangle:=\sum_j\int_{ \mathbb{R}^n} f*\check\psi_j(x)\overline{ g*\check\chi_j(x)}\,dx.
\end{equation} It is well-defined since the series converges absolutely by\begin{align*}
|\langle f,g\rangle|&\le\sum_j
 \Delta_{\Omega^*}(\xi_j)^{-s/q}\|f*\check\psi_j\|_p \cdot
 \Delta_{\Omega^*}(\xi_j)^{s/q}\|g*\check\chi_j\|_{p'}  \le C\| f\|_{B_s^{p,q}}\| g\|_{B_{-sq'/q}^{p',q'}}.
\end{align*}This representation is independent of the choice of $\psi_j, \chi_j$. As in  \cite[P. 336]{BekolleEtAl2004},  the correspondence $ B_{-sq'/q}^{p',q'}\ni g\mapsto  
\langle   \cdot,g\rangle\in \bigl(B_s^{p,q} \bigr)^*$
 is well-defined and injective.
\begin{prop}
\label{thm:Besov-duality}
Let $s\in\mathbb R$ and $1<p,q<\infty$.  Then,
$    \bigl(B_s^{p,q} \bigr)^*    \simeq    B_{-s q'/q}^{p',q'} $ with equivalent norms 
under the  distributional pairing \eqref{eq:pairing}.
\end{prop}
\begin{proof}  Define $ \mathcal A_s f :=\bigl\{\Delta_{\Omega^*}(\xi_j)^{-s/q}          (f*\check\psi_j)\bigr\}_{j }.$
By definition, $\mathcal A_s$ is bounded from $B_s^{p,q}$ into
$\ell^q( L^p(\mathbb{R}^n))$. It is easy to see that  the  operator
$ \mathcal R_s\{u_j\} :=\sum_j\Delta_{\Omega^*}(\xi_j)^{s/q}          u_j*\check\chi_j$
is bounded from $\ell^q( L^p(\mathbb{R}^n))$ into $B_s^{p,q}$, i.e. $\|\mathcal R_s\{u_j\}\|_{B_s^{p,q}} \lesssim \|\{u_j\}\|_{\ell^q( L^p(\mathbb{R}^n))}$,  by the uniform
boundedness of $\|\check\chi_j\|_{ 1}$.  Moreover,
$  \mathcal R_s\mathcal A_s f=\sum_jf*\check\psi_j*\check\chi_j=f 
$ by Theorem \ref{prop:Besov-canonical-Sprime}, 
i.e. $\mathcal R_s\mathcal A_s$ is the identity on $B_s^{p,q}$ modulo
$\mathcal S'_{\partial\Omega^*}$.   Given $ \Lambda\in(B_s^{p,q})^*$,
 $\ell(\mathcal A_sf):= \Lambda(\mathcal R_s\mathcal A_sf)$  defines a bounded functional on a subspace $\mathcal A_sB_s^{p,q}$ of  
  $\ell^q(L^p(\mathbb{R}^n))$, and by
  Hahn-Banach theorem, it can  be extended to an element in $(\ell^q(L^p(\mathbb{R}^n)))^*$. So there exists $\{v_j\}\in\ell^{q'}(L^{p'}(\mathbb{R}^n)) $  such that
 \begin{equation}\label{eq:pairing2}
    \ell(\mathcal A_sf)=\sum_j\Delta_{\Omega^*}(\xi_j)^{-s/q}\int_{ \mathbb{R}^n}  f*\check\psi_j\,\overline{v_j}.
 \end{equation}
 If we take $g:=\sum_j\Delta_{\Omega^*}(\xi_j)^{-s/q}v_j* \check\psi_j $, then  $g\in B_{-s q'/q}^{p',q'}$ and $\Lambda(f)=\langle f,g\rangle$  by the pairing \eqref{eq:pairing}.
\end{proof} 
 
  We  need  the estimate  for  
  derivatives of $M_\beta^{-1}$ on a Hessian ball to prove property of the generalized wave operator $\square_\beta$ in Theorem \ref{thm:besov-properties}.
\begin{lem}
\label{lem:Mnu-normalized-derivatives}
For $0<r_0<1/2 $, $\beta>n^*$ and $ k\in \mathbb{N}_0$,  we have
\begin{equation*}\left \| M_\beta (\xi_j+H_{\xi_j}^{-1/2}\cdot )  \right\|_{C ^k(B(0,r_0))}\lesssim M_\beta(\xi_j),\qquad
  \left \| M_\beta (\xi_j+H_{\xi_j}^{-1/2}\cdot )^{-1} \right\|_{C ^k(B(0,r_0))}\lesssim M_\beta(\xi_j)^{-1 }. 
\end{equation*}
\end{lem}

\begin{proof}
We have
\begin{equation*}
M_\beta\left(\xi_j+H_{\xi_j}^{-1/2}u\right)\approx  \Delta_{\Omega^*}\left(\xi_j+H_{\xi_j}^{-1/2}u\right)^{-\beta}\approx \Delta_{\Omega^*}(\xi_j)^{-\beta}\approx M_\beta(\xi_j)
\end{equation*}by     Lemma 
\ref{lem:Mnu-asymptotic} and Lemma \ref{lem:Delta-local-comparability}.
  Now  for every multi-index $\alpha$, $|u|<r_0$,     differentiate \eqref{eq:Mnu-def} under the integral sign  
to get
 \begin{equation*}   \begin{split} \left  | \partial_u^\alpha\left (  M_\beta\left(\xi_j+H_{\xi_j}^{-1/2}u\right) \right)\right|
    & =2^{|\alpha|}\left |\int_\Omega  \left(H_{\xi_j}^{-1/2}y\right)^\alpha
 e^{-2\langle\xi_j+H_{\xi_j}^{-1/2}u,y\rangle}
 d\mu_{\beta-\frac n2} (y)\right|\\
 & \lesssim\int_\Omega  \langle\xi_j,y\rangle^ { |\alpha| }e^{-2(1-r_0)\langle\xi_j,y\rangle}
 d\mu_{\beta-\frac n2} (y)\\&
 \lesssim M_\beta((1-r_0)\xi_j/2) \lesssim M_\beta(\xi_j),
 \end{split} \end{equation*}
  by  the estimate $ (1-r_0)\langle\xi_j,y\rangle \le \langle\xi_j+H_{\xi_j}^{-1/2}u,y \rangle $ for every $y\in\Omega$ in Lemma \ref{lem:positive-functional-Dikin} (1) and the 
  homogeneity of $M_\beta$,
since $t^m e^{-2(1-r_0)t} \lesssim e^{-(1-r_0)t}$ for $t\ge0$.  
The second estimate   follows from  repeated differentiation of $ M_\beta^{-1}$.
\end{proof}

\begin{prop}\label{prop:Generalized Wave Operator}
Suppose that  $\nu  \in \mathbb{R}$, $\beta>n^*$ and $1 \leqslant p, q < \infty$.
Then,  there is a constant $C > 0$ such that for every 
$f \in B_{\nu}^{p,q}$, we have
$C^{-1} \| f \|_{B_{\nu}^{p,q}}
\leqslant \| \square_\beta f \|_{B_{\nu + \beta q}^{p,q}}
\leqslant C \| f \|_{B_{\nu}^{p,q}}.$
In particular, it extends to an isomorphism
$\square_\beta : B_{\nu}^{p,q}  \to B_{\nu + \beta q}^{p,q} $.
\end{prop}
\begin{proof} Note that for $\beta>n^*$,  the normalized multipliers
$$ u\mapsto M_\beta(\xi_j)\,M_\beta\left(\xi_j+H_{\xi_j}^{-1/2}u\right)^{-1}\chi_j\left(\xi_j+H_{\xi_j}^{-1/2}u\right)$$
form a bounded family in $C ^N(B(0,b))$ for every $N$ by Lemma~\ref{lem:Mnu-normalized-derivatives},  we have
\begin{equation}\label{eq:Tnu-local-L1}
 \left\| \mathcal F^{-1}(\chi_j M_\beta^{-1}) \right\|_1 \lesssim M_\beta(\xi_j)^{-1} \approx \Delta_{\Omega^*}(\xi_j)^\beta,
\end{equation}as 
\eqref{eq:uniform-checkm-decay}-\eqref{eq:anisotropic-kernel-decay0} in the proof of Proposition \ref{thm:uniform-L1-LP-kernels}.

Now for $f \in \mathcal{D}_{\Omega^*}$,
applying the Littlewood-Paley decomposition, we get
\begin{equation}\label{eq:F-L1-0} \begin{split}  \| \square_\beta f \|_{B_{\nu + \beta q}^{p,q}}^{q}
&= \sum_j \Delta_{\Omega^*}(\xi_j)^{-(\nu + \beta q)}
   \| \mathcal{F}^{-1}(\widehat{f} {\psi}_j M_\beta^{-1}) \|_p^q \\
&\leqslant \sum_j \Delta_{\Omega^*}(\xi_j)^{-(\nu + \beta q)}
   \| f * \check{\psi}_j \|_p^q
   \| \mathcal{F}^{-1}( {\chi}_j M_\beta^{-1}) \|_1^q \\&\lesssim  \sum_j\Delta_{\Omega^*}(\xi_j)^{-\nu }
         \|f*\check\psi_j\|_p  ^q  \approx \|f\|_{B_\nu^{p,q}}^q,
 \end{split} \end{equation}by Young's inequality and estimate \eqref{eq:Tnu-local-L1}, where $\{\chi_j\}$ are enlarged cutoffs in \eqref{eq:fat-cutoffs}.

Since $\square_  \beta ^{-1}: B_s^{p,q}       \longrightarrow B_{s-\beta q}^{p,q} $ is the Fourier multiplier with symbol $ M_\beta(\xi)
\approx
\Delta_{\Omega^*}(\xi )^{-\beta}$,  we can prove $\| \square_  \beta ^{-1}  f  \|_{B_{\nu}^{p,q}}\lesssim  \|    f \|_{B_{\nu +\beta q}^{p,q}}  $ as 
\eqref{eq:F-L1-0} 
in the same way.

Now given any $f \in  B_{\nu}^{p,q} $, we denote by $\square_  \beta  f$
a representative from the equivalence class of $\sum_j \square_  \beta (f * \check\psi_j)$. It
is a Cauchy series in the $B_{\nu + \beta q}^{p,q}$-seminorm by \eqref{eq:F-L1-0} and Proposition \ref{prop:Besov-Banach-density}. Then, \eqref{eq:F-L1-0} holds for all elements of 
$B_{\nu}^{p,q}$.

The injectivity and surjectivity follow from the fact that $\square_\beta$ has a two-sided inverse $\square_  \beta ^{-1}$ on the dense subspace
$\mathcal{D}_{\Omega^*}$, which extends by continuity to all of $B_{\nu}^{p,q}$.
\end{proof}

\section{Shilov boundary values of weighted    Bergman spaces}\label{section:boundary-values}

\subsection{Analytic extension  of  Besov classes} 

Since $ \chi_j=1$ on $\supp \psi_j$ for each $j$,  we have
\begin{equation}\label{eq:E-one-block}
    \mathcal{E}_0(f*\check{\psi}_j)(\cdot + iy)   :   =   \mathcal{  F }^{-1}\left(\widehat{f} {\psi}_je^{-\langle \cdot, y\rangle}\right) =  \mathcal{  F }^{-1}\left(\widehat{f} 
    {\psi}_je^{-\langle \cdot, y\rangle}\chi_j\right)= (f*\check{\psi}_j)*P_{j,y},
\end{equation} where $  \mathcal{  F }^{-1}$ is the inverse Fourier transform for distributions, and $P_{j,y}:=\mathcal{  F }^{-1}( e^{-\langle \cdot, y\rangle} \chi_j   )   $  
for $ 
y\in\Omega $. This is because   the Fourier inversion formula 
holds for distributions (cf. \cite[Theorem 7.1.10]{Hormander}).
The   analytic extension $\mathcal E$ is well-defined for Besov classes by the following theorem.

\begin{thm}\label{prop:FL-extension-pointwise}
Assume
$    \nu>n^*,  $ $    1\le p<\infty,  $ $    1\le q<\widetilde q_{\nu,p} $, where $\widetilde q_{\nu,p}$ is given in Theorem \ref {thm:boundary-values}.
For $f\in B_\nu^{p,q} $, the series in \eqref{eq:FL-extension} 
converges absolutely and locally uniformly on $T_\Omega$ to a holomorphic function satisfying  \begin{align}
    &   |\mathcal Ef(x+iy)|  \le    C \Delta_\Omega^\vee(y)^{-\frac \nu q-\frac{n}{2p }}\|f\|_{B_\nu^{p,q}},\label{eq:FL-pointwise-estimate}\\
     &  \|   \mathcal Ef(\cdot +iy)\|_{B_\nu^{p,q}}  \le C\|f\|_{B_\nu^{p,q}}, \qquad\qquad {\rm for\hskip 2mm all }\quad    y\in\Omega, \label{eq:FL-pointwise-estimate1}       \\&
     \mathcal Ef(\cdot +iy)=\sum_j   \mathcal Ef(\cdot +iy)*\check{\psi}_j,\qquad{\rm in}\quad \mathcal S'( \mathbb{  R}^n),\label{eq:FL-pointwise-estimate2}
       \end{align}
and $   \mathcal Ef(\cdot +iy)\longrightarrow  f$    in $ B_\nu^{p,q}$ and  $\mathcal S'(\mathbb{ R}^n)$ as $y\to0$ in $\Omega$, if $f$ is identified with its canonical tempered representative.
For $f\in\mathcal D_{\Omega^*}$,   $\mathcal E f$ agrees with $\mathcal E_0f$ in \eqref{eq:FL-extension-test}. $\mathcal E f$  is independent
of the representative of the Besov class and of the admissible
Littlewood-Paley system.  
\end{thm}

To prove this theorem, we need to  estimate the kernel $P_{j,y}    $ of  localized multiplier $ e^{-\langle \cdot, y\rangle} \chi_j $.
\begin{lem}\label{lem:FL-block-kernel}
 For  $1\le r\le\infty$, there exist constants $C,c>0$ independent of $j$ and $y$ such
that
\begin{equation}\label{eq:FL-block-kernel-Lr}
    \|P_{j,y}\|_r    \le     C\,    \Delta_{\Omega^*}(\xi_j)^{\frac n{2  r'}}     e^{-c\langle \xi_j , y\rangle}.
\end{equation}
\end{lem}

\begin{proof} We can write
  \begin{equation}\label{eq:P-j,y}
   P_{j,y}(x)    =\frac{1}{(2\pi)^n}\int_{\mathbb{R}^n}  e^{i\langle \xi ,x\rangle} e^{-\langle \xi, y\rangle} \chi_j(\xi)d\xi
  =  (\det H_{\xi_j})^{-1/2}    e^{i\langle\xi_j ,x\rangle}    \check A_{j,y}\left(H_{\xi_j}^{-1/2}x\right),
 \end{equation}by changing variables $\xi=\xi_j+H_{\xi_j}^{-1/2}u$, where $\check A_{j,y}$ is the inverse Fourier transform of
\begin{equation}\label{eq:A-j,y}
    A_{j,y}(u)    :=    e^{-\left\langle\xi_j+H_{\xi_j}^{-1/2}u, y\right\rangle}     \chi_j \left(\xi_j+H_{\xi_j}^{-1/2}u\right),
\end{equation}  whose  support is contained in the fixed ball $B(0,b_1)$ with $b_1=6 \delta <10^{-2}$.
Note that
\begin{equation}\label{eq:Hessian-estimate}
   \left\langle\xi_j+H_{\xi_j}^{-1/2}u ,y\right\rangle    \ge    (1-b_1)\langle\xi_j, y\rangle,\qquad \left|H_{\xi_j}^{-1/2}y\right|\leq   \langle \xi_j,y\rangle,
\end{equation}
for $u \in B(0,b_1)$ and $ y\in \Omega$, by using Lemma~\ref{lem:positive-functional-Dikin}. Since differentiating \eqref{eq:A-j,y} with
respect to $u$ produces factors controlled by  powers of
$\langle \xi_j,  y\rangle$, we see  that for every multi-index $\alpha$,
\begin{equation}\label{eq:diff-Aj}
    |\partial_u^\alpha A_{j,y}(u)|   \lesssim  (1+\langle\xi_j, y\rangle)^{|\alpha|}
    e^{-(1-b_1)\langle \xi_j,  y\rangle}
   \lesssim e^{-c\langle\xi_j , y\rangle}
\end{equation}
for any fixed $0<c<1-b_1$. Thus, by the argument in \eqref {eq:uniform-checkm-decay} again, we get
\begin{equation*}
  \left  |\check A_{j,y}(v)\right|    \le    C_Me^{-c\langle \xi_j, y\rangle}(1+|v|)^{-M}.
\end{equation*}
\eqref{eq:FL-block-kernel-Lr} follows from applying this estimate to \eqref{eq:P-j,y} and taking the $L^r$-norm.
\end{proof}

 \begin{lem}
\label{lem:inverse-vertical-block}
Let $    y_j:=\mathcal  L_{\Omega^*} (\xi_j)\in\Omega$
and define $    R_j    :=    \mathcal F^{-1}    \left(        e^{\langle\cdot , y_j\rangle} \chi_j    \right).$ Then, $    \sup_j\|R_j\|_1<\infty.$
\end{lem}
\begin{proof} As in  \eqref{eq:P-j,y}-\eqref{eq:A-j,y}, we have
$       R_j(x)    =    (\det H_{\xi_j})^{-1/2}    e^{i\langle\xi_j, x\rangle}    \check A_j (H_{\xi_j}^{-1/2}x ), $ where $\check A_j$ is the inverse Fourier transform of
\begin{equation*}
    A_j(u)   : =    e^{\langle \xi_j+H_{\xi_j}^{-1/2}u, y_j\rangle}    \chi_j\left(\xi_j+H_{\xi_j}^{-1/2}u\right),
\end{equation*}
which is  supported in a fixed ball $B(0,b_1)$ .  Note that $\langle \xi_j,y_j\rangle=n$ and
$
    |H_{\xi_j}^{-1/2}y_j |^2    =     \langle H_{\xi_j}^{-1}y_j,y_j \rangle    =   \langle K_{y_j}y_j,y_j \rangle    =n,$  by
 $ K_{y_j}=H_{\xi_j}^{-1}$ and \eqref{eq:primal-Euler-identities} in Proposition \ref{prop:Legendre-duality}.
   Hence,  all derivatives of $A_j$ are bounded uniformly in $j$ as in \eqref{eq:diff-Aj}.  By the argument in \eqref {eq:uniform-checkm-decay} again, we get  a uniform decay  of 
   $\check A_j$.
   The result follows.
\end{proof}
 
 \begin{proof}[Proof of Theorem \ref{prop:FL-extension-pointwise}]    By H\"older's inequality and Lemma~\ref{lem:FL-block-kernel} with $r=p'$, we get
\begin{equation}\label{eq:FL-one-block}
    |(f*\check{\psi}_j)*P_{j,y}(x)|    \le    C\|f*\check{\psi}_j\|_p   \Delta_{\Omega^*}(\xi_j)^{\frac n{2p}}    e^{-c\langle \xi_j, y\rangle}.
\end{equation}
Suppose first that $1<q<\infty$. Take sum of \eqref{eq:FL-one-block} over $j$ and use  H\"older's inequality  to get
\begin{equation}\label{eq:FL-sum}\begin{split}\sum_j| \mathcal E_0(f*\check{\psi}_j)(x +iy)|
    &\le    C\|f\|_{B_\nu^{p,q}}    \left(        \sum_j        \Delta_{\Omega^*}(\xi_j)^{\beta}        e^{-cq'\langle \xi_j, y\rangle}    \right)^{1/q'} \\&\le
    C\|f\|_{B_\nu^{p,q}}\Delta_\Omega^\vee(y)^{-\tfrac {\beta}{q'}}    =    C\|f\|_{B_\nu^{p,q}}\Delta_\Omega^\vee(y)^{-\tfrac  \nu q-\tfrac n{2p}},
 \end{split}\end{equation}
where $    \beta    :=    q'\left(\frac\nu q+\frac n{2p}\right)$. Here, the hypothesis $q<\widetilde q_{\nu,p}$ is exactly the condition $    \beta>n^*$ as in the proof of 
Theorem
\ref{prop:Besov-canonical-Sprime}, and so we can apply discrete Gamma estimate  \eqref{eq:discrete-Gamma}.  
    When $q=1$,  
    \begin{equation*} \sum_j| \mathcal E_0(f*\check{\psi}_j)(x +iy)|    \le    C\sum_j   \Delta_{\Omega^*}(\xi_j)^{-\nu}\|f*\check{\psi}_j\|_p    \cdot
    \Delta_{\Omega^*}(\xi_j)^{\nu+\tfrac n{2p}}e^{-c\langle \xi_j, y\rangle}\lesssim\|f\|_{B_\nu^{p,1}}\Delta_\Omega^\vee(y)^{-\nu -\tfrac n{2p}},
\end{equation*}
by using estimate  \eqref{eq:discrete-Gamma} with $\beta=\nu+\frac n{2p}>n^*$.
  Since
$\mathcal E_0(f*\check{\psi}_j)(x +iy)$ is holomorphic and 
the
series  \eqref{eq:FL-extension} converges  locally uniformly,  
the limit function is holomorphic.

For fixed $x \in \mathbb{R}^n$, $y \in \Omega$ and $j$, 
we have
\begin{align}\label{eq:Py-f0}
 \mathcal{E}f(\cdot + iy) * \check\psi_j (x)
&= \sum_k  \mathcal{E}_0(f * \check\psi_k)(\cdot + iy) * \check\psi_j (x)= \sum_k\mathcal{ F}^{-1} (\hat{f}  \psi_k e^{-\langle \cdot,  y\rangle} \psi_j )\\
&=\mathcal{ F}^{-1} (\hat{f}   e^{-\langle \cdot,  y\rangle} \psi_j ) 
= \mathcal{E}_0(f *\check\psi_j)(x + iy),
\end{align}
by applying Lebesgue's dominated convergence theorem with \eqref{eq:FL-sum}, where the second $ \sum_k $ is a finite sum. Taking 
summation over $j$ and using the convergence in \eqref{eq:FL-sum},  we see that \eqref{eq:FL-pointwise-estimate2} 
converges uniformly and absolutely in $x$, and hence also in $\mathcal{S}'(\mathbb{R}^n)$.  \eqref{eq:FL-pointwise-estimate1} holds since
\begin{equation}\label{eq:Py-f}\begin{split}  \|\mathcal{E}f(\cdot + iy)\|_{B_\nu^{p,q}}^q
 &   \le \sum_j \Delta_{\Omega^*}^{-\nu}(\xi_j)(\| f*\check{\psi}_j\|_p \|P_{j,y}\|_1    )^q  \lesssim \sum_j \Delta_{\Omega^*}^{-\nu}(\xi_j) \|
 f*\check{\psi}_j\|_p ^qe^{-cq\langle\xi_j, y\rangle}\\ & \lesssim \sum_j \Delta_{\Omega^*}^{-\nu}(\xi_j) \| f*\check{\psi}_j\|_p ^q
 =\|f\|_{B_\nu^{p,q}} ^q,
\end{split}\end{equation}by using \eqref{eq:Py-f0}, \eqref {eq:E-one-block} and Young's inequality.

Since for $f\in \mathcal D_{\Omega^*}$, 
  $\widehat f$ is supported in a compact subset of $\Omega^*$,    the sum $\sum_j   f*\check{\psi}_j$ is finite and it is easy to show that
 $\mathcal{E}f$ equals   the integral \eqref{eq:FL-extension-test}. Moreover, 
$e^{-\langle \xi,  y\rangle}\widehat f(\xi)\to\widehat f(\xi)$ in $C_c^\infty$ as $y\to0$.  Hence, as their inverse Fourier transformations, we have $\mathcal{E}(f)(\cdot + iy)\to 
f$ in $\mathcal S(\mathbb{ 
R}^n)$, and therefore in
$B_\nu^{p,q}$ by Corollary~\ref{cor:S-Omega-in-all-Besov}.  
For a general $f$, we can choose $g\in\mathcal D_{\Omega^*}$ so that $\| g-f\|_{B_\nu^{p,q}}<\varepsilon $ by the density in
Proposition~\ref{prop:Besov-Banach-density}. Then,
\begin{equation*}
 \| \mathcal{E}(f)(\cdot + iy)-f\|_{B_\nu^{p,q}}
\le  \| \mathcal{E}(f-g)(\cdot + iy)\|_{B_\nu^{p,q}}+\| \mathcal{E}(g)(\cdot + iy)-g\|_{B_\nu^{p,q}}+\| g-f\|_{B_\nu^{p,q}}\lesssim \varepsilon
\end{equation*}if $|y|$ sufficiently small, by using \eqref{eq:Py-f}.   This proves $\mathcal{E}(f)(\cdot + iy)\to f$  in $B_\nu^{p,q}$. Since   
\begin{equation*} \begin{split}\Big |\Big\langle \mathcal{E}(f)(\cdot + iy)-\mathfrak Rf,\varphi\Big\rangle\Big|&=
\Big |\Big\langle\sum_{ j }\Big(\mathcal{E}( f )(\cdot + iy)- f\Big)*\check{\psi}_j ,\varphi\Big\rangle\Big|
 \\& \lesssim p_L(\varphi) \| \mathcal{E}(f)(\cdot + iy)-f\|_{B_\nu^{p,q}}\rightarrow 0,
\end{split}\end{equation*}by the formula \eqref{eq:FL-pointwise-estimate2} and the estimate \eqref{eq:canonical-representative0}, we get the convergence in  $\mathcal S'(\mathbb{ 
R}^n)$.

If the representative $f$ is changed by an element of
$\mathcal S'_{\partial\Omega^*}$, every $f*\check{\psi}_j$ is unchanged.
The independence of the choice of  the admissible Littlewood-Paley system follows first on
$\mathcal D_{\Omega^*}$ from the ordinary Fourier-Laplace integral. Then, it holds for all $f$ by the density in
Proposition~\ref{prop:Besov-Banach-density} and the locally uniform
estimate \eqref{eq:FL-pointwise-estimate}.
\end{proof}

\subsection{Proof of   Shilov boundary value theorem} We first estimate the $ B_\nu^{p,q}$ norm of the boundary values of
  $A_\nu^{p,q}(T_\Omega)\cap A_\nu^2  (T_\Omega)$,   without the 
restriction of $    1\le q<\widetilde q_{\nu,p}$ as   in Theorem \ref{thm:boundary-values}. 
\begin{lem}
\label{lem:Bergman-boundary-control} 
Let $\nu>n^*$ and $1\leq p,q<\infty$.     Then, for every
$F\in A_\nu^{p,q}(T_\Omega)\cap A_\nu^2(T_\Omega) $, there exists  a unique $f\in B_\nu^{2,2}\cap B_\nu^{p,q}  $ such that $  F=\mathcal E  f $ and
\begin{equation}\label{eq:Bergman-boundary-control0}
 \|f\|_{B_\nu^{p,q}} \lesssim \|F\|_{A_\nu^{p,q}(T_\Omega)}.
\end{equation}
\end{lem}

\begin{proof} Since $F\in  A_\nu^2(T_\Omega)$, there is a unique
$f\in B_\nu^{2,2} $ with $ \widehat f\in  L^2(\Omega^*, M_\nu(\xi)\,d\xi)$ such that 
\begin{equation}\label{eq:block-recovery-from-slice0} F(x+iy)=\frac 1{(2\pi)^ n }\int_{\Omega^*}e^{i\langle\xi, x+iy\rangle} \widehat f(\xi)\,d\xi,
\end{equation} and $e^{-\langle \cdot,y\rangle}\widehat f\in  L^2(\Omega^*, d\xi) $, by weighted Paley-Wiener  Theorem \ref{thm:weighted-PW}. Then, $ \mathcal{  F } (F(\cdot+iy_j))     
=e^{-\langle \cdot, y_j\rangle}\widehat f $ as  $L^2(\Omega^* ) $ functions, where $y_j=\mathcal  L_{\Omega^*} (\xi_j)$.  By definition of the Fourier transform $  \mathcal{  F }$ 
for 
distributions,
\begin{equation}\label{eq:block-recovery-from-slice00} 
 \mathcal{  F }(f*\check{\psi}_j)     =   \mathcal{  F } (F(\cdot+iy_j))(\xi)    e^{\langle  \cdot , y_j\rangle}     \chi_j  \psi_j ,
\end{equation} 
since
$ \chi_j\equiv1$ on $\supp \psi_j$, and so
\begin{equation}\label{eq:block-recovery-from-slice}
    f*\check{\psi}_j    =    F(\cdot+iy_j)*R_j*\check{\psi}_j.
\end{equation}Then,  $ \|f*\check{\psi}_j\|_p    \le    C\|F(\cdot+iy_j)\|_p $ by Young's inequality and uniform  boundedness of $\|R_j\|_1$ in    Lemma 
\ref{lem:inverse-vertical-block} and
$\|\check{\psi}_j\|_1$.
But $   \Delta_{\Omega^*}(\xi_j)^{-\nu}    =    \Delta_\Omega^\vee(y_j)^\nu$ by Legendre duality. Therefore,
\begin{align}
    \|f\|_{B_\nu^{p,q}}    &\lesssim \left(\sum_j        \Delta_\Omega^\vee(y_j)^\nu        \|F(\cdot+iy_j)\|_p^q  \right)^{\frac 1q} \lesssim\|F\|_{A_\nu^{p,q}(T_\Omega)} ,
    \label{eq:dense-boundary-estimate}\end{align}
  by using discretization Theorem \ref{thm:Bergman-discretization}, i.e. the $B_\nu^{2,2} $ boundary value $f$ defines an element of $B_\nu^{p,q} $.
  
Now let $  s_m(\xi)=\sum_{j\leq m}\psi_j(\xi)$. Then, $s_m\widehat fe^{-\langle \cdot,y\rangle}\to\widehat fe^{-\langle \cdot,y\rangle}$ in $L^2(\Omega^*, d\xi)$. Consequently, the
  partial sum  $ \sum_{j\leq m }  \mathcal{  F }^{-1}(\widehat fe^{-\langle \cdot,y\rangle}\psi_j) \rightarrow\mathcal{  F }^{-1}(\widehat fe^{-\langle \cdot,y\rangle})$ converges in $L^2(\mathbb{R}^n, 
  dx)$.   By  \eqref{eq:block-recovery-from-slice0}, we see that $F=\mathcal E f$ on the dense subspace
    $A_\nu^2(T_\Omega)\cap A_\nu^{p,q}(T_\Omega) $.
\end{proof}

\begin{proof}[Proof of Theorem \ref{thm:boundary-values}]
By Lemma~\ref{lem:H2-A-density}, we can choose
$    F_m\in A_{ \nu}^{2}(T_\Omega)\cap A_\nu^{p,q}(T_\Omega)$ such that $    \|F_m-F\|_{A_\nu^{p,q}(T_\Omega)}\longrightarrow0.$ By Lemma \ref{lem:Bergman-boundary-control}, there exists 
$f_m\in B_\nu^{2,2} \cap B_\nu^{p,q} $ such that $  F_m=\mathcal E_0 f_m $ and satisfies
\eqref{eq:Bergman-boundary-control0}. Moreover, $F_m-F_\ell=\mathcal E_0 (f_m-  f_\ell)$ by the uniqueness. 
 Apply 
\eqref{eq:Bergman-boundary-control0} to $F_m-F_\ell$ to get
$$   \|f_m-f_\ell\|_{B_\nu^{p,q}}    \le    C\|F_m-F_\ell\|_{A_\nu^{p,q}(T_\Omega)}.$$
Thus, $\{f_m\}$ is a Cauchy sequence in the Banach space
$B_\nu^{p,q} $.  Let $f$ denote its limit.  Then,
$    \|f\|_{B_\nu^{p,q}}    \le C\|F\|_{A_\nu^{p,q}(T_\Omega)}.$
By  Theorem \ref{prop:Besov-canonical-Sprime}, the canonical
representatives also converge in $\mathcal S'$.

Since $    1\le q<\widetilde q_{\nu,p}$, we can apply Theorem \ref{prop:FL-extension-pointwise} to see that
the analytic extension  $\mathcal{E}$   is continuous from the Besov space  $B_\nu^{p,q}$ into the space of 
holomorphic functions with the topology of locally uniform convergence.   On the other hand, by the estimate in  Lemma \ref{lem:local-mean-value-tube}, we have 
$$    \sup_{z\in K}|F(z)|    \le 
C_K\|F\|_{A_\nu^{p,q}(T_\Omega)} $$ for any compact subset $K$ of $T_\Omega$. Consequently,  for fixed $z\in T_\Omega $, the  evaluation
functional $F\mapsto F(z)$ is continuous on  $A_\nu^{p,q}(T_\Omega)$. On the other hand,  
the 
functional $f\mapsto  \mathcal Ef (z)$ is continuous on $ B_\nu^{p,q}$ by \eqref{eq:FL-pointwise-estimate} in Theorem \ref {prop:FL-extension-pointwise}. Since $\mathcal E_0f_m  (z)  =    F_m 
(z)$ by Lemma \ref{lem:Bergman-boundary-control}, we see that 
$$    \mathcal Ef (z)   =    \lim_{m\to\infty}\mathcal E_0f_m  (z)  =    \lim_{m\to\infty}F_m (z)   =F(z).$$
  This together with  $\mathcal E f( \cdot+iy) \rightarrow \mathfrak R f $
  in $B_\nu^{p,q} $ and $\mathcal S'(\mathbb{ R}^n)$ by Theorem \ref{prop:FL-extension-pointwise} implies  $F(\cdot+iy) \longrightarrow \mathfrak R f$
   both in $\mathcal S'(\mathbb{ R}^n)$  and $B_\nu^{p,q}$.

If $f,g\in B_\nu^{p,q} $ satisfy
$\mathcal Ef=\mathcal Eg$, then
$\mathcal E(f-g)=0$.  Apply  the boundary convergence   to
$f-g$ to get  $    f-g    =    \lim_{y\to0}\mathcal E(f-g)(\cdot+iy)    =0$
in $B_\nu^{p,q}$ and   $\mathcal S'$.  Thus, the boundary class  is unique.
\end{proof}
 
 \section{Boundedness of weighted Bergman projections}
\label{sec:bergman-projection}

\subsection{Analytic extension  of functions with frequency   in   finitely many   Hessian balls }
To prove   the boundedness or unboundedness of   weighted
Bergman projections, we use the fact that the boundedness of 
weighted Bergman projection $P_\nu$    in $L_\nu^{p,q}$  is essentially equivalent to the boundedness of the analytic extension  $ \mathcal E  $  from the Besov space $  B_\nu^{p,q} $ to the Bergman  space $  A_\nu^{p,q} $. 

We will use  holomorphic functions of the form $\mathcal{E}_0  (\sum_j  u_j 
)$ with $\supp \widehat{u}_j \subset Q_j^*$, where the sum is finite.  The following proposition gives us the boundedness of the analytic extension  $ \mathcal E  $ on these kind of functions.

\begin{prop}\label{t13:extension}
Let  $\nu>n^*$, $1\le p <\infty$ and $1\le q<q_{\nu,p}$. For   $u_j\in L^p\cap L^2$, $j\in I$,  with $ \sharp I<\infty$,  $\supp \widehat{u}_j \subset Q_j^*$, we have $\mathcal{E} _0 
(\sum_j  u_j 
)\in 
{A_\nu^{p,q}(T_\Omega)}$, and there exists a constant $C>0$ independent of the finite index set $I$  such that
\begin{equation}\label{t13:extension-finite}
 \Big\| \mathcal{E}_0 \Big(\sum _{j\in I} u_j \Big) \Big\|_{A_\nu^{p,q}(T_\Omega)}
 \le C \Big(\sum_{j\in I} \Delta_{\Omega^*} (\xi_j) ^{-\nu}\|u_j\|_p^q \Big)^{1/q}.
\end{equation}
\end{prop}
To prove this proposition, we need the following  lemma   (cf.   \cite[Lemma 4.8, estimate (4.12)]{BekolleEtAl2004})
\begin{lem}\label{t13:synthesis}
Let $1\le p<\infty$ and $1\leq s\leq \min\{p,p'\}$. If $v_j\in L^p(\mathbb{ R}^n)$ are a finite family of functions with  $\supp \widehat{v}_j \subset Q_j^*$, then
\begin{equation}\label{t13:synthesis-est}\begin{split}
 \Big\|\sum _{j\in I}v_j \Big\|_p&
 \le C_p \Big(\sum_{j\in I} \|v_j\|_p^s \Big)^{1/s} 
 , \qquad
  \Big\|\sum_{j\in I} v_j \Big\|_{B_\nu^{p,q}}
   \le C \Big(\sum_{j\in I} \Delta_{\Omega^*} (\xi_j) ^{-\nu}\|v_j\|_p^q \Big)^{1/q} ,
\end{split} \end{equation}for $1\le q<\infty$,
where all constants are independent of the finite index set $I$.
\end{lem}
\begin{proof}   Since $\|\check{\chi}_j\|_{L^1(\mathbb{ R}^n)}$    is uniformly bounded  by definition \eqref{eq:fat-cutoffs},
    the operator $\{v_j\}\mapsto\sum_j v_j*\check{\chi}_j$ is bounded from $\ell^1(L^1(\mathbb{R}^n))$ to $L^1(\mathbb{R}^n)$ and from $\ell^1(L^\infty(\mathbb{R}^n))$ to 
    $L^\infty(\mathbb{R}^n)$. Moreover, it is bounded
    from $\ell^2(L^2(\mathbb{R}^n))$ to $L^2(\mathbb{R}^n)$ by Plancherel's formula and uniform  boundedness of $N(k):=\{ j\in I; \supp \widehat{v}_j\cap\supp {\psi}_k\neq\emptyset\}$. Now using interpolation as in \cite[Lemma 4.8]{BekolleEtAl2004}, we get  
    $\ell^p(L^p(\mathbb{R}^n))\to L^p(\mathbb{R}^n)$ for $1\le
    p\le2$, and then $\ell^{p'}(L^p(\mathbb{R}^n))\to L^p(\mathbb{R}^n)$ for $2\le p\le\infty$. Since $ v_j*\check{\chi}_j=v_j$, this proves the first inequality in  
    \eqref{t13:synthesis-est} for  $s=  
    \min\{p,p'\}$. The case $s<
    \min\{p,p'\}$ is a direct consequence. The second inequality holds since
\begin{equation*}
   \Big\|\sum_{j\in I} v_j \Big\|_{B_\nu^{p,q}}^q=\sum_{k } \Delta_{\Omega^*} (\xi_k) ^{-\nu} \Big\|\sum_{j\in N(k)} v_j*\check{\psi}_k \Big\|_p^q\lesssim
   \sum_j \Delta_{\Omega^*} (\xi_j) ^{-\nu}\left\|  v_j \right\|_p^q
\end{equation*}
by  Young's inequality   and  $\Delta_{\Omega^*} (\xi_k)\approx\Delta_{\Omega^*} 
(\xi_j) $ for   $j\in N(k)$.
\end{proof}

\begin{proof}[Proof of Proposition \ref{t13:extension}] We can apply Lemma~\ref{t13:synthesis}
to $u_{j,y}= \mathcal{ E}_0 u_j(\cdot+iy )= \mathcal{F}^{-1}(e^{-\langle \cdot, y\rangle }\widehat u_j)$ to get
 \begin{equation*}\label{eq:holder}\begin{split}
 \int_ \Omega  \Big\| \mathcal{E}_0 \Big(\sum _{j\in I} u_j \Big)&(\cdot+iy ) \Big\|_p^qd\mu_{\nu-\frac n2} (y)=\int_ \Omega \Big\|\sum _{j\in I}u_{j,y}\Big\|_p^qd\mu_{\nu-\frac n2} 
 (y)
 \\&\lesssim \int_ \Omega \Big(\sum_j e^{-cs\langle \xi_j , y  \rangle}\|u_j\|_p^s \Big)^{q/s}d\mu_{\nu-\frac n2} (y)\lesssim  \sum_{j\in I} \Delta_{\Omega^*} (\xi_j) 
 ^{-\nu}\|u_j\|_p^q  ,
\end{split} \end{equation*} since $\widehat{u}_{j,y}=e^{-\langle \cdot, y\rangle }\widehat u_j$ is also supported in $Q_j^*$, $ \|u_{j,y}\|_p\le Ce^{-c \langle \xi_j , y  
\rangle}\|u_j\|_p$ by 
 Lemma \ref{lem:FL-block-kernel},  where $s: = \min\{p,p'\}$.   
 If $sq_\nu>q>s$, the last estimate   follows by
  using  Lemma \ref{lem:schur} for $\kappa=q/s<q_\nu$.  If $q\le s$, we simply use $(\sum_j 
A_j)^{q/s}\le\sum_j
A_j^{q/s}$ and Gamma integral asymptotics in Lemma \ref{thm:Gamma-integral} for $\Omega$ to get the last  estimate.
\end{proof}

\begin{lem}\label{lem:schur}
Let $1\le \kappa<q_\nu$ and $ \nu>n^*$ and $c>0$. For every   sequence $A_j\ge 0$,
\begin{equation}\label{eq:3.1}
\int_ \Omega \Big(\sum_j A_j e^{-c\langle \xi_j,y\rangle} \Big)^\kappa
d\mu_{\nu-\frac n2} (y)
\lesssim\sum_j\Delta_{\Omega^*} (\xi_j)^{-\nu}A_j^\kappa.
\end{equation}
\end{lem}
\begin{proof} For $\kappa=1$, this follows from    Lemma \ref{thm:Gamma-integral} directly. If $\kappa>1$, we \eqref{eq:3.1} by the discrete-continuous version of  Schur test. Let
\begin{equation*}
   K_j(y)=[\Delta_\Omega^\vee(y)\Delta_{\Omega^*} (\xi_j)]^\beta e^{-c\langle \xi_j, y\rangle},\qquad S_{ j}=\delta_{D^*}(x_j)^{\tfrac
{a}{\kappa\kappa'}}, \qquad s(y)=\delta_{D}(u)^{\tfrac {a}{\kappa\kappa'}},
\end{equation*}
 where 
 $ \beta=\frac{\nu}{\kappa},   a=n^*,    \tfrac 1\kappa+\tfrac 1{\kappa'}=1,   \xi_j =r_j(x_j,1)$ and $ y =s(u,1).$ 
  Since $B_{\Omega^*}(\xi_j,\delta/2)$ are mutually disjoint with
 volume $\approx r_j^n\delta_{D^*}(x_j)^{\tfrac n2}$, and $\Delta_{\Omega^*} (\xi )$ and $  \langle\xi , y\rangle $ are essentially constant on such a ball, we have the estimate
\begin{equation}\label{eq:control0} \begin{split}
\sum_j K_j(y)S_{ j}^{\kappa'}&=\sum_j [\Delta_\Omega^\vee(y)\Delta_{\Omega^*} (\xi_j)]^{\beta}e^{-c\langle\xi_j, y\rangle}\delta_{D^*}(x_j)^{\tfrac
{a}{\kappa}}\\
&\lesssim \Delta_\Omega^\vee(y)^\beta\int_{\Omega^*}\Delta_{\Omega^*} (\xi)^{\beta}e^{-c_1\langle\xi, y\rangle}\delta_{D^*}(x)^{\tfrac {a}{\kappa}-\tfrac n2}
dx\frac {dr}r\\& \approx\delta_D(u)^\beta
\int_{D^*}\frac{\delta_{D^*}(x)^{\beta+\tfrac {a}{\kappa}-\tfrac n2}}
{(1+\langle u,x\rangle)^{2\beta}}d x\lesssim\delta_D(u)^{\tfrac {a}{\kappa}}=s(y)^{\kappa'} ,
 \end{split}\end{equation} where  
 $0<c_1<c$.
 Here we can  use the estimate in Lemma \ref{lem:Gamma-integral2} in the last inequality, with the condition $2\beta-n/2>\beta+\tfrac {a}{\kappa}-n/2>-1$, which  is exactly $ 
 \nu>n^*$ and 
 $\kappa<q_\nu$. Similarly,
 \begin{equation}\label{eq:control1} \begin{split}
\int_\Omega K_j(y)s(y)^\kappa\,d\mu_{-n/2}(y)
&=\Delta_{\Omega^*}(\xi_j)^\beta\int_\Omega   e^{-c\langle \xi_j, y\rangle}\Delta_\Omega^\vee(y)^{\beta-\tfrac n2}\delta_D(u)^{ \tfrac {a}{\kappa'} }\,dy\\
&\approx 
\Delta_{\Omega^*}(\xi_j)^\beta\int_D\delta_D(u)^{\beta+\tfrac {a}{\kappa'}-\tfrac n2} 
\int_0^\infty s^{2\beta-1}e^{-cr_js(1+\langle x_j,u\rangle)}
\,ds\,du\\&
\approx 
\delta_{D^*}(x_j)^\beta
\int_D\frac{\delta_D(u)^{\beta+\tfrac {a}{\kappa'}-\tfrac n2}}
{(1+\langle x_j,u\rangle)^{2\beta}}\,du \approx
\delta_{D^*}(x_j)^{\frac{a}{\kappa'} }
=S_j^\kappa.
 \end{split}\end{equation}by the estimate in Lemma \ref{lem:Gamma-integral2} again,  with the condition $2\beta-n/2>\beta+\tfrac {a}{\kappa'}-n/2>-1$, which  is exactly $ 
 \nu>n^*$ and 
 $\kappa<q_\nu$ again.
  Then,   
\begin{align*}
   \int_\Omega  \Big(\sum_j K_j(y)B_j  \Big)^\kappa  d\mu_{-\frac n2} (y)&=\int_\Omega  \Big(\sum_j K_j(y)^{\tfrac 1{\kappa'}}S_j \cdot B_jK_j(y)^{\tfrac 1{\kappa }} S_j^{-1} 
   \Big)^\kappa  d\mu_{-\frac n2} (y)\\
   &\leq \int_\Omega  \Big(\sum_j K_j(y)S_j^{ \kappa '} \Big)^{\tfrac \kappa{\kappa '}}  \Big( \sum_j |B_j|^{ \kappa }K_j(y) S_j^{-\kappa}  \Big)  d\mu_{-\frac n2} (y)\\
&\lesssim \int_\Omega     \sum_j |B_j|^{ \kappa }S_j^{-\kappa}K_j(y) s(y)^{\kappa }   d\mu_{-\frac n2} (y)\approx\sum_j|B_j|^\kappa,
\end{align*}by estimates \eqref{eq:control0}-\eqref{eq:control1}. If we take $B_j=\Delta_{\Omega^*} (\xi_j)^{-\nu/\kappa}A_j$ above, \eqref{eq:3.1} follows.
\end{proof}

\subsection{Proof of    boundedness} 
Assume $F\in L_\nu^{p,q}\cap L_\nu^2$.  
Apply the   weighted Paley-Wiener   Theorem \ref {thm:weighted-PW}   to  $P_\nu F$ to get a
$g\in B_\nu^{2,2}$ such that
$   P_\nu  F=\mathcal E_0g $ on  $ T_\Omega$ satisfying $$    \|g\|_{B_\nu^{2,2}} \approx  (2\pi)^{-n/2}\|\widehat{g}\|_{ L^2(\Omega^*, M_\nu(\xi)\,d\xi)} =\|P_\nu F\|_{A_\nu^{2}}   
\le  \| F\|_{L_\nu^{2}}.  $$
But we do not know whether $g\in B_\nu^{p,q}$ or not.  However, we claim that for $q_{\nu,p}' < q < q_{\nu,p}$,  
\begin{equation}\label{t13:projected-trace}g\in B_\nu^{p,q} \qquad{\rm  with}\qquad
 \|g\|_{B_\nu^{p,q}}
 \le C\|F\|_{L_\nu^{p,q}}.
\end{equation}

For a finite family $v_j\in C_c^\infty(\mathbb{ R}^n)$, define $ h=\Box_\nu\varphi$ with
$ \varphi=\sum_j\Delta_{\Omega^*} (\xi_j) ^{-\nu/q}v_j*\check{\psi}_j$. Note that
\begin{equation*}
 \|\Delta_{\Omega^*} (\xi_j) ^{-\tfrac \nu q}\Box_\nu(v_j*\check{\psi}_j )\|_{p'}=\Delta_{\Omega^*} (\xi_j) ^{-\tfrac\nu q} \| v_j*\check{\psi}_j  * \mathcal{F}^{-1}( {\chi}_j M_\nu^{-1})\|_{p'}
 \le C\Delta_{\Omega^*} (\xi_j) ^{\tfrac\nu {q'}}\|v_j\|_{p'},
\end{equation*} by Young's inequality  and estimate  \eqref{eq:Tnu-local-L1}.       By definition, $     q_{\nu,p'}= q_{\nu,p}$. Note that the assumption $q_{\nu,p}' < q < 
q_{\nu,p}$ is equivalent to  $    q< q_{\nu,p}$, $    q'<q_{\nu,p'}$. 
The Fourier transform of the $j$th summand of $h$  is supported in $\supp\psi_j$,  we can  apply Proposition~\ref{t13:extension} to $h$ with indices $(p',q')$ to get
  \begin{equation}\label{eq:A-p'-q'}
    \| \mathcal{E}_0  h\|_{A_\nu^{p',q'}}
 \le C\Big(\sum_j \|v_j\|_{p'}^{q'}\Big)^{1/q'}.
 \end{equation}
 
 Since $h=\Box_\nu\varphi\in \mathcal{D}_{\Omega^*}\subset L^2(\mathbb R^n)$, we have $ \mathcal{E}_0 h\in A_\nu^2(T_\Omega)$. Note that
\begin{align}\label{eq:P-PW}
 \langle g,\Box_\nu^{-1} h\rangle_{ L^2(\Omega^* ,\,d\xi)}=(2\pi)^{- n}\left\langle g,  h\right\rangle_{ L^2(\Omega^*, M_\nu d\xi)} \langle P_\nu F, \mathcal{E}_0 
 h\rangle_{L_\nu^2} =  \langle  
 F, \mathcal{E}_0 h\rangle_{L_\nu^2(T_\Omega)} \end{align}
 by using Plancherel's formula and weighted Paley-Wiener identity in Theorem \ref{thm:weighted-PW}.  
  Hence,    
\begin{align*}
 \left|\sum_j\Delta_{\Omega^*} (\xi_j) ^{-\nu/q}\int_{ \mathbb{R}^n} g*\check{\psi}_j\,\overline{v_j }\right|
 &=|\langle g,\varphi\rangle|   = |\langle F, \mathcal{E}_0 h\rangle_{L_\nu^2}| \le C\|F\|_{L_\nu^{p,q}}       \ \|\{v_j\}\|_{\ell^{q'}(L^{p'}(\mathbb{R}^n))},
\end{align*} by   \eqref{eq:A-p'-q'}.
Taking  supremum over finite families  $v_j\in C_c^\infty(\mathbb{ R}^n)$,  we get the claim \eqref{t13:projected-trace} by duality.

Choose increasing finite subsets $I_N$ exhausting the lattice, and set $s_N:=\sum_{j\in I_N}\psi_j$. Then, by Proposition \ref{t13:extension} and the estimate 
\eqref{t13:projected-trace},
$ H_N:= \mathcal{E}_0\left(\sum_{j\in I_N} g*\check{\psi}_j\right)$ satisfies $\| H_N\| _{A_\nu^{p,q}(T_\Omega)} \lesssim \|F\|_{L_\nu^{p,q}}$ and
is a Cauchy sequence  in $A_\nu^{p,q}(T_\Omega)$:   $$\|H_M-H_N\| _{A_\nu^{p,q}(T_\Omega)} 
  \lesssim \Big(\sum_{j\in I_M\setminus I_N} \Delta_{\Omega^*} (\xi_j) ^{-\nu}\|g*\check{\psi}_j\|_p^q\Big)^{  1/q}\longrightarrow  0. $$ Since $0\le s_N\le1$ and $s_N\to1$ in $\Omega^*$, we see that
$ s_N\widehat{g}\to \widehat{g}\text{ in }L^2(\Omega^*, M_\nu d\xi)$ by dominated
convergence theorem,  and so $H_N\to P_\nu F\text{ in }A_\nu^2(T_\Omega)$  by Theorem
\ref{thm:weighted-PW} again.
The   limits in $A_\nu^{p,q}(T_\Omega)$ and $A_\nu^2(T_\Omega) $ agree pointwise. It follows that $ P_\nu F\in L_\nu^{p,q}$ and
$ \|P_\nu F\|_{A_\nu^{p,q}(T_\Omega)}\le C\|F\|_{L_\nu^{p,q}}.$
By the density of  $L_\nu^{p,q}\cap L_\nu^2$   in $L_\nu^{p,q}$, $P_\nu$ has a bounded extension from $L_\nu^{p,q}$ to   $A_\nu^{p,q}(T_\Omega)$.

\subsection{Counterexamples to   boundedness} 

The boundedness of 
weighted Bergman projection $P_\nu$    in $L_\nu^{p,q}$  
implies the following estimate  for the analytic extension  $ \mathcal E  $ of  a  Besov function. We will construct functions with frequency   in   finitely many   Hessian balls whose analytic extension violate this estimate. So $P_\nu$ is unboundedness  in $L_\nu^{p,q}$.
The construction of  counterexample functions is different from the homogeneous case \cite{BekolleEtAl2004}.

\begin{prop}
\label{prop:Bergman-boundary-control-2}
Let $\nu>n^*$ and $1<p,q<\infty$. Suppose that $P_\nu$ is bounded on $L_\nu^{p,q}(T_\Omega)$. Then,
for fixed $y_0\in\Omega$ and any $f\in  \mathcal{D} _{\Omega^*}$, there exists a constant $C>0$ depending on $y_0,\nu,p,q,\Omega$, but   independent of $f$, such that
\begin{equation}\label{t13:necessary-eval}
 \| \mathcal{E} f(\cdot+iy_0)\|_p+|\mathcal{E} f(iy_0)|\leq C \|f\|_{B_\nu^{p,q}}.
\end{equation}
\end{prop}
\begin{proof} The boundedness of  $P_\nu$   on $L_\nu^{p,q}(T_\Omega)$ and self-adjointness of $P_\nu$   on $L_\nu^{2}(T_\Omega)$ imply its boundedness    on 
$L_\nu^{p',q'}(T_\Omega)$. Hence,
for any
$G\in L_\nu^{p',q'}\cap L_\nu^2(T_\Omega)$, $P_\nu G\in A_\nu^{p',q'}\cap A_\nu^2(T_\Omega)$. By Lemma \ref{lem:Bergman-boundary-control}, there exists    $g\in B_\nu^{2,2}  \cap 
B_\nu^{p',q'} $  such that
 $P_\nu G=\mathcal Eg$  and $
 \|g \|_{B_\nu^{p',q'}} \le C\|P_\nu G\|_{L_\nu^{p',q'}}\le C'\|G\|_{L_\nu^{p',q'}} $.
 Consequently,
 \begin{equation*}  \begin{split} | \langle \mathcal Ef, G\rangle_{L_\nu^2}| =
    \left|\langle  f, \square_\nu ^{-1} g\rangle \right|\lesssim \|f \|_{B_\nu^{p ,q }} \| \square_\nu ^{-1}g 
   \|_{B_{-\nu q'/q}^{p',q'}} 
\leq \|f \|_{B_\nu^{p ,q }} \|g \|_{B_\nu^{p',q'}} \leq \|f \|_{B_\nu^{p ,q }} \|G\|_{L_\nu^{p',q'}},
\end{split} \end{equation*} by   \eqref{eq:P-PW} and isomorphisms of Besov spaces  in Proposition \ref{prop:Generalized Wave Operator}.
Therefore, $ \|\mathcal{E} f\|_{A_\nu^{p ,q }} \lesssim \|f\|_{B_\nu^{p ,q }}$. Now the estimate  \eqref{t13:necessary-eval} follows from
  \eqref{eq:local-mean-value-tube}. \end{proof}
 
  Suppose that $P_\nu$ is  bounded on $L_\nu^{p,q}$ for indices $p,q,\nu$.  Let $ J_0=\{j:1/2<r_j<2\}. $ Points   $\xi_j=r_j(x_j,1)$ for $j\in J_0$
  lie in a bounded Euclidean region. Note that as in \eqref{eq:control0}, for every real $\gamma\le \frac n2-1$, 
\begin{equation}\label{t13:divergence} \begin{split}
 \sum_{j\in J_0}  \Delta_{\Omega^*}(\xi_j)^\gamma& \gtrsim\int_{\{\xi=r (x ,1)\in\Omega^*;3/4<r<4/3\}}   \Delta_{\Omega^*}(r (x ,1))^{\gamma-\frac n2}r^{n-1}
 drdx\\& \gtrsim\int_ {3/4}^{4/3}r^{2\gamma-1}\,dr
 \int_{D^*}\delta_{D^*}(x)^{\gamma-\frac n2}\,dx=\infty.
 \end{split}\end{equation}

Now take a finite subset $I\subset J_0$ and fix a   $\phi\in \mathcal{S} (\mathbb{{R}}^n)$ with  $ \supp \widehat{\phi}\subset B(0,1)$. For sufficiently small
$\varepsilon>0$,  let
$ \phi_\varepsilon(x)=\varepsilon^{n/p}\phi(\varepsilon x) $ and 
 \begin{equation*}
    \phi_{\varepsilon,y_0}(x):
 = \mathcal{F}^{-1}(e^{-\langle {\cdot} ,y_0\rangle}\widehat\phi_\varepsilon),
 \end{equation*}the slice at $y_0$ of the analytic extension of $\phi_\varepsilon$.   It is direct to check that $\|\phi_\varepsilon\|_p=\|\phi \|_p$,  $\|\mathcal{F}^{-1}(e^{-\langle {\cdot} ,y_0\rangle}\widehat\phi_\varepsilon)\|_p$  $=\|\mathcal{F}^{-1}(e^{-\langle {\cdot} ,\varepsilon y_0\rangle}\widehat\phi)\|_p$. Since 
 $$\mathcal{F}^{-1}(e^{-\langle {\cdot} ,y\rangle}\widehat\phi)=(2\pi)^{-n}\int_{ \mathbb{R}^n}e^{i\langle \xi, x\rangle}e^{-\langle
\xi,y\rangle}\hat\phi(\xi)d\xi,$$ there exists a constant $C_{N,\phi}$ independent of $y$ such that $|\mathcal{F}^{-1}(e^{-\langle {\cdot} ,y\rangle}\widehat\phi)|\le  C_{N,\phi} (1+|x|)^{-N}$,
if $ |y|\le 1$. Thus, by Lebesgues' dominated convergence theorem, we have $\mathcal{F}^{-1}(e^{-\langle {\cdot} ,\varepsilon y_0\rangle}\widehat\phi)\rightarrow\phi$ in $L^p$ as $\varepsilon\rightarrow 0$. 
Consequently, 
\begin{equation}\label{t13:common-bump}
 \tfrac12\|\phi_\varepsilon\|_p
 \le\|\phi_{\varepsilon,y_0}\|_p\le2\|\phi_\varepsilon\|_p 
\end{equation}for sufficiently small $\varepsilon>0$.

(1)
For distinct points $x_j\in   \mathbb{{R}}^n$ and numbers $c_j$, define
 \begin{equation}\label{eq:f-L0}
    f_L(x):=\sum_{j\in I}c_j e^{i\langle \xi_j, x-Lx_j\rangle }                   \phi_\varepsilon(x-Lx_j).
 \end{equation}where the Fourier transform  of the $j$-th summand,  
$c_j\,e^{-i\langle \xi,Lx_j\rangle}\,\hat\phi_\varepsilon(\xi-\xi_j)$,
 is supported  in  $B_{\Omega^*}(\xi_j,\delta)$ if $\varepsilon$ is sufficiently small.
Apply Lemma \ref{t13:synthesis} to $f_L$ to  get
 \begin{equation}\label{eq:f-L}
   \|f_L\|_{B_\nu^{p,q}}  \le C\|\phi_\varepsilon\|_p     \Big (  \sum_{j\in I}\Delta_{\Omega^*} (\xi_j) ^{-\nu}|c_j|^q\Big)^{1/q} .
 \end{equation}
 
On the other hand, by definition \eqref{eq:FL-extension-test} of the analytic extension $\mathcal{E}_0$ for $\mathcal{D}_{\Omega^*}$,
\begin{equation}\label{eq:f-L2}
  \mathcal{E} f_L(x+iy_0)=\sum_{j\in I} c_je^{-\langle \xi_j,y_0\rangle} e^{i \langle \xi_j,x-Lx_j \rangle }
\phi_{\varepsilon,y_0}(x-Lx_j).
\end{equation}Because as $L\to\infty$, $\phi_{\varepsilon,y_0}(x-Lx_j)$'s are rapidly decaying functions with centers $Lx_j$'s satisfying $|Lx_j- Lx_k|\rightarrow \infty$ for $j\neq 
k$, we get
 \begin{equation}\label{eq:L-seperation}
    \lim_{L\to\infty}\| \mathcal{E}_0 f_L(\cdot+iy_0)\|_p  =\|\phi_{\varepsilon,y_0}\|_p \Big ( \sum_{j\in I}|c_j|^p e^{-p \langle\xi_j,y_0\rangle}\Big)^{1/p},
 \end{equation}Noting that $ e^{-p \langle\xi ,y_0\rangle}$ has positive lower and upper bound for $1/2<|\xi|<2$,  substitute \eqref{eq:f-L}  and 
 \eqref{eq:L-seperation}  into the estimate
  \eqref{t13:necessary-eval} to get
\begin{equation}\label{eq:lp-sequence}
  \Big(\sum_{j\in I}|c_j|^p \Big)^{1/p} \le C \Big(\sum_{j\in I}\Delta_{\Omega^*} (\xi_j) ^{-\nu}|c_j|^q \Big)^{1/q} ,
\end{equation}by \eqref{t13:common-bump}, where the constant is independent of $I$ and   $c_j$'s.
If $q\ge pq_\nu$, then $q>p$. Choosing
$c_j=\Delta_{\Omega^*} (\xi_j) ^{\nu/(q-p)}$ in \eqref{eq:lp-sequence}, we get
$$  \Big(\sum_{j\in I}\Delta_{\Omega^*} (\xi_j) ^{\nu p/(q-p)} \Big) ^{1/p-1/q}\le C.$$ But $q\ge pq_\nu $ implies
$ \frac{\nu p}{q-p}\le n^*$. This contradicts  
  \eqref{t13:divergence}. Therefore, we must have $q< pq_\nu$.

(2) If $q\geq 2q_\nu$, let   $\{\sigma_j\}_{j=1}^N$ be independent Rademacher functions, i.e.
$ \mathbb{P} (\sigma_j=1)= \mathbb{P} (\sigma_j=-1)=\tfrac12$, and
$ f_{\sigma,\varepsilon}(x):=\sum_{j\in I}\sigma_jc_j e^{i\langle \xi_j,x\rangle}\phi_\varepsilon(x)
$ without spatial translations as in \eqref{eq:f-L0}.  Then,
\begin{equation*}
    \mathcal{E}_0f_{\sigma,\varepsilon}(x+iy_0)
=\sum_{j\in I}\sigma_j c_j e^{-\langle\xi_j,y_0\rangle}
e^{i\langle \xi_j,x\rangle}\phi_{\varepsilon,y_0}(x),
 \end{equation*}as in \eqref{eq:f-L2}. If $P_\nu$ is  bounded on $L_\nu^{p,q}$, by \eqref{t13:necessary-eval}, Lemma \ref{t13:synthesis} and the equivalence \eqref{t13:common-bump}, 
 we get
 \begin{equation*}
   \bigl\|\mathcal{E}_0f_{\sigma,\varepsilon}(\cdot+i y_0)\bigr\|_{p}\lesssim \|f_{\sigma,\varepsilon}\|_{B_\nu^{p,q}}
\lesssim
C\|\phi_\varepsilon\|_{p}
\Bigl(\sum_{j\in I}\Delta_{\Omega^*} (\xi_j) ^{-\nu}|c_j|^q\Bigr)^{1/q}.
\end{equation*}
By Khintchine's inequality (cf. e.g. \cite{Luecking} \cite{Nana2011} for this method), we get the lower bound  
 \begin{equation*}
    \mathbb{  E }_\sigma \bigl\| \mathcal{E}_0f_{\sigma,\varepsilon}(x+iy_0)\bigr\|_{p}^{p}
\;\ge\;
c_p\Bigl\|\Bigl(\sum_{j\in I}|c_j|^2 e^{-2\langle \xi_j, y_0\rangle}
|\phi_{\varepsilon,y_0}|^2\Bigr)^{1/2}\Bigr\|_{p}^{p} \ge\; c_p'\,\|\phi_\varepsilon\|_{p}^{p}
\Bigl(\sum_{j\in I}|c_j|^2\Bigr)^{p/2}.
 \end{equation*}
by  the equivalence  \eqref{t13:common-bump} again and
$e^{-\langle\xi_j, y_0\rangle}\approx 1$ . Consequently,
\begin{equation}\label{t13:l2-sequence}
  \Big(\sum_{j\in I}|c_j|^2 \Big)^{1/2}
 \le C \Big(\sum_{j\in I}\Delta_{\Omega^*} (\xi_j) ^{-\nu}|c_j|^q \Big)^{1/q}.
\end{equation}
Since $q\ge2q_\nu>2$, choosing $c_j=\Delta_{\Omega^*} (\xi_j) ^{\nu/(q-2)}$ in \eqref{t13:l2-sequence}, it would give us a uniform bound on
$\sum_{j\in I}\Delta_{\Omega^*} (\xi_j) ^{2\nu/(q-2)}$ with $ \frac{2\nu  }{q-2}\le n^*$, contradicting \eqref{t13:divergence}. Thus, we must have
$ q< 2q_\nu.$

(3)
Choose $\phi\in \mathcal{ S}(\mathbb{R}^n)$ with $  \widehat\phi \geq0 $  and $\supp \widehat\phi  \subset B(0,\delta)$. Set
\begin{equation}   u_j(x):=(\det H_{\xi_j})^{-\tfrac 1{2p}}e^{i\langle \xi_j,x\rangle}\phi\left( H_{\xi_j}^{-1/2} x\right).
\end{equation}
Then,  $\|u_j\|_p=\|\phi\|_p$, and  $\supp  \widehat{u}_j \subset 
E_{\xi_j}(  \delta)$. For $j\in J_0$,
\begin{align*}
 \mathcal{ E}_0 u_j(iy_0)
 &=(2\pi)^{-n}(\det H_{\xi_j})^{-\tfrac 1{2p}} 
       \int_{\mathbb{R}^n} e^{-\langle \xi_j+H_{\xi_j}^{-1/2}\zeta ,y_0\rangle }\widehat\phi(\zeta)\,d\zeta\\
       & \ge c (\det H_{\xi_j})^{-\tfrac 1{2p}}\approx\Delta_{\Omega^*} (\xi_j) ^{n
       /2p},
\end{align*}by using Lemma \ref{lem:positive-functional-Dikin} (2),
where the constants are uniform in $j$. If $P_\nu$ is  bounded on $L_\nu^{p,q}$,
 apply  the pointwise estimate in  \eqref{t13:necessary-eval} to $\sum_{j\in I}c_ju_j$ with $c_j\ge0$  to get
\begin{equation}
 \sum_{j\in I}c_j\Delta_{\Omega^*} (\xi_j) ^{n /2p}
 \le C \Big(\sum_{j\in I}\Delta_{\Omega^*} (\xi_j) ^{-\nu}c_j^q \Big)^{1/q}.
\end{equation}
Then, the finite sequence duality of $\ell^q$ implies a uniform bound for
$ \sum_{j\in I}\Delta_{\Omega^*} (\xi_j) ^\gamma,
$ with $ \gamma=q'\left(\frac\nu q+\frac n{2p}\right). $
By \eqref{t13:divergence}, we must have  $\gamma>n^*$, i.e.
$ \nu+n^*>q\left(\frac n{2p'}-1\right).$
This is $q<\widetilde q_{\nu,p}$ whenever $n/2p'>1$; otherwise the condition is automatic.

Now boundedness forces
$ q<\min\{pq_\nu,2q_\nu,\widetilde q_{\nu,p}\} $.
For $1< p\le2$, one has $pq_\nu\le\widetilde q_{\nu,p}$ by definition. Hence, $P_\nu$ is unbounded on $L_\nu^{p,q}$
for $q\ge pq_\nu$. For $p>2$, $P_\nu$ is unbounded on $L_\nu^{p,q}$ for $q\ge\min\{2q_\nu,\widetilde q_{\nu,p}\}$. This   completes the proof of Theorem~1.4.

\appendix\section{Self-concordant barriers,  Legendre mappings  and dual cones}
Let   $\Omega$ be an open nonempty convex cone of $\mathbb{R}^n$.
  A $C^3$ convex function $F: \Omega \to \mathbb{R}$ is called \emph{self-concordant} ($1$-self-concordant in \cite{NesterovNemirovskii1994})   if for all
  $y\in\Omega$ and all $h\in\mathbb{R}^n$,
\begin{equation}\label{eq:self-concordant} |\nabla^3F(y)[h,h,h]| \le 2\left(\nabla^2F(y)[h,h]\right)^{3/2},
 \end{equation}
 where $\nabla^k F(y)[h_1,\dots,h_k]$  denotes the value of the $k$-th differential of $F$ taken at $y$ along the  directions $h_1,\dots,h_k$. A 
 self-concordant function $F$ on $\Omega$ is called {\it
 strongly  self-concordant}   if  
$F(x )\rightarrow +\infty$   as $ x \rightarrow \partial\Omega $.
$F$ is called a \emph{$\vartheta$-logarithmically homogeneous self-concordant barrier} if  it is strongly  self-concordant and satisfies
\begin{equation}\label{eq:vartheta}
F(ty) = F(y) - \vartheta \log t,
\end{equation}for all $t>0$.
For a convex function $F: \Omega \to \mathbb{R}$, its \emph{Legendre-Fenchel conjugate}   is
$F_*(\xi) = \sup_{y\in\Omega} \left\{ \langle\xi, y\rangle - F(y) \right\}$ for $\xi\in \mathbb{R}^n.$
  The domain of $F_*$ is   $\operatorname{dom} F_* = \{\xi \in \mathbb{R}^n : F_*(\xi) < \infty\}.$
 \begin{thm}\label{thm:self_concordant}
Let $\Omega$ be a regular convex   cone  in $\mathbb{R}^n$.
\\
(1) \cite[Theorem 2.4.4]{NesterovNemirovskii1994} Let $F$ be a $\vartheta$-logarithmically homogeneous self-concordant barrier for $\Omega$. Then, the Legendre-Fenchel conjugate 
$F_*$ of $F$ is a $\vartheta$-logarithmically homogeneous self-concordant barrier for the cone $-\Omega^* $.
\\
(2) \cite{Guler1996}  $\log \int_{\Omega^* }        e^{-\langle\xi, y \rangle}\,d\xi$ is a $n$-logarithmically homogeneous self-concordant barrier for
$\Omega$.
\end{thm}
 \begin{thm}\label{thm:self_concordant-Dikin}\cite[Theorem 2.1.1]{NesterovNemirovskii1994}
Let $F$ be  a $\vartheta$-logarithmically homogeneous self-concordant barrier  for $\Omega$ and let $x \in\Omega$. It defines the Euclidean seminorm $\| h \|_{x,F}=(\nabla^2 
F(x)[h,h])^{\frac 12}$ on  $\mathbb{R}^n$. Then, 
(i) For each $y \in \Omega$ such that $r = \| x - y \|_{x,F} < 1$,  we have that for all $h \in \mathbb{R}^n$,
\begin{equation*}
(1 - r)^2 \nabla^2 F(x)[h,h] \leq \nabla^2 F(y)[h,h] \leq  (1 - r)^{-2} \nabla^2 F(x)[h,h];
\end{equation*}
(ii) $F$ satisfies mixed $3$-order estimate
\cite[proof of Theorem  2.1.1]{NesterovNemirovskii1994}, i.e. for all $u,v \in \mathbb{R}^n$,
\begin{equation}\label{eq:3-order-estimate}
  |\nabla^3F(y)[u,v,v]|\le2\|u \|_y\|v\|_y^2.
\end{equation}
(iii) For each $r < 1$, 
$  E_x(r):=\{y:\| x - y \|_{x,F} < r\} \subset \Omega.$
\end{thm}

We will exchange $\Omega $ and $\Omega^*$ and let
\begin{equation}\label{eq:Legendre2}
 F^\vee(y) = \sup_{\xi\in\Omega^*} \left\{- \langle\xi, y\rangle - F(\xi) \right\},
\end{equation}  which  is different from the standard one by the minus before $\langle\xi, y\rangle$.  
\begin{cor} \label{thm:legendre}
Let $F$ be a $\vartheta$-logarithmically homogeneous self-concordant barrier on a regular convex cone $\Omega^*$. Then, $F^\vee(y): = F_*(-y)  $ is a
$\vartheta$-logarithmically homogeneous self-concordant barrier for the cone $ \Omega  $, and the gradient mapping
$\mathcal{L}: \Omega^*
\to \Omega$ defined by
$ \mathcal{L}(\xi) = -\nabla F(\xi) $ is a $C^2$-diffeomorphism. Its inverse is
\begin{equation} \label{eq:Legendre-inverse0}
\mathcal{L}^{-1}(y) = -\nabla F^\vee(y), \qquad y\in\Omega.
\end{equation}
 Moreover, the following relations hold:
\begin{equation} \label{eq:Legendre-inverse} \begin{split}
F^\vee(-\nabla F(\xi)) &=  -\vartheta - F(\xi),\qquad F(-\nabla F^\vee(y)) =  -\vartheta - F^\vee(y),\\
\nabla^2F^\vee(-\nabla F(\xi))& = [\nabla^2F(\xi)]^{-1}.
\end{split} \end{equation}
\end{cor}
\begin{proof}  $F^\vee   $ is a
$\vartheta$-logarithmically homogeneous self-concordant barrier for   $ \Omega  $ 
by Theorem \ref{thm:self_concordant} (1). Note that $ \nabla^2 F (\xi)$ must be invertible. Otherwise, there exists $0\neq v\in\mathbb{ R}^n$ such that $\nabla^2 F (\xi)[v,v]=0$. This  
implies that $\xi+\mathbb{R}v$ is contained in Dikin ellipsoid $E_\xi(1)$, and so in $\Omega^*$. This contradicts that the cone is regular.
Hence,  $- \langle\xi, y\rangle - F(\xi)$ is strictly concave in $\xi\in\Omega^*$ and tends to $-\infty$ as $\xi\rightarrow \partial\Omega^*$ or $|\xi|\rightarrow0,\infty$ by the 
barrier property,  $\langle\xi, y\rangle>c_y|\xi|,$ and $ F(\xi) = F(\xi/|\xi|)- \vartheta\log |\xi|$. Therefore,
the maximizer $\xi$ of   the Legendre-Fenchel conjugate \eqref{eq:Legendre2}    exists and is unique,
  satisfying
$   y = -\nabla F(\xi)$ and the standard Legendre identity
  \begin{equation}\label{eq:Legendre identity}
   F(\xi) + F^\vee(y) = -\langle \xi, y \rangle.
 \end{equation}
 So $ \mathcal{L} $ is of class $C^2$ since $F$ is $C^3$. Since $\nabla\mathcal{L} (\xi) = -\nabla^2 F (\xi)$ is invertible,  inverse $ \mathcal{L}^{-1} $ is also $C^2$.

 Note that   $\langle\nabla F(\xi),\xi\rangle=-\vartheta$  by differentiating \eqref{eq:vartheta} with respect to $t$ at $t=1$. The first identity in
 \eqref{eq:Legendre-inverse}  follows from substituting $y = -\nabla F(\xi) $ into \eqref{eq:Legendre identity}. The second one in \eqref{eq:Legendre-inverse}
 follows from exchanging  $F$
and $F^\vee$. Now differentiating \eqref{eq:Legendre identity} with respect to $y$, we get
\begin{equation}\label{eq:Legendre00}
   \nabla  F^\vee(y)[v] =- \langle\xi,v\rangle- \left\langle \frac{\partial \xi}{\partial y} [v] , y+ \nabla  F(\xi) \right\rangle =- \langle\xi,v\rangle,
 \end{equation}
 where $\xi=\mathcal{L}^{-1}(y)$, $\frac{\partial \xi}{\partial y}$ denotes the Jacobian matrix of the mapping $ y\mapsto\xi$.
Taking one more derivative of \eqref{eq:Legendre00} with respect to $y$, we get
$\nabla^2 F^\vee(y) = -\frac{\partial \xi}{\partial y}$. Differentiating   $y = -\nabla F(\xi)$ with respect to $y$
and using the chain rule, we get
$I =- \nabla^2 F(\xi) \cdot \frac{\partial \xi}{\partial y},$ where $I$ denotes the identity matrix. The last identity follows. 
\end{proof}

\begin{prop}\label{prop:smooth}
Let $D\subset \mathbb{R}^{n-1}$ be a bounded smooth strongly convex domain  and $0\in D$, and let
$h_D(u):=\sup_{x\in\overline{ D}}\langle  u, x\rangle$ be its support function. Then, (1) $h_D$
is $C^\infty$ on $\mathbb{R}^{n-1}\setminus\{0\}$;\\
(2) For $u\neq 0$, there exists a unique point $q(u)\in\partial D$ admitting  the supremum in the definition of $h_D(u)$. Moreover,  $u$ is outward normal to $\partial D$ at $q(u)$, 
$\langle u, q(u) \rangle = h_D( u)  $   and $ \nabla h_D( u)=q(u); $ \\
 (3) $  D^* =\{u; h_{  D }( -u) -1<0\}$ is also smooth  strongly convex.
\end{prop}

\begin{proof} From convex analysis \cite[Corollary 1.7.3]{Schneider},  $h_D$ is differentiable at $u$ if the supporting set 
$\{x\in \overline{D}:\langle u,x \rangle=h_D( u)\} $ of $D$ with  outward  normal vector $u$ only contains one point $x$. In this case,  $ \nabla h_D( u)=x. $ For each $u\neq 0$, 
the supremum in the definition of $h_D(u)$ is attained at a unique point $q(u)\in\partial D$ by strong convexity, which is characterized 
by
$\langle u, q(u) \rangle = h_D( u). $
Moreover, $u$ is normal to $\partial D$ at $q(u)$.
Hence,  $h_D$ is differentiable at $u$ and $ \nabla h_D( u)=q(u). $

Let $N:\partial D\to S^{n-2}$ denote the outward unit normal map, i.e. the Gauss  map. Since $\partial D$ is $C^\infty$ and strongly convex, $N$ is a $C^\infty$ diffeomorphism 
from
$\partial D$ onto the unit sphere $S^{n-2}$ \cite{Schneider}. Its inverse $N^{-1}:S^{n-2}\to\partial D$ is also $C^\infty$.
For $u\neq 0$, the unique maximizer $q(u)$ is precisely the point on $\partial D$ whose outward normal is parallel to $u$. Hence,
$N(q(u))= u/|u|  $ and $q(u)=N^{-1}\!\left( u/|u| \right).$
 Since $N^{-1}$ is $C^\infty$,  
$q$ is $C^\infty$ on $\mathbb{R}^{n-1}\setminus\{0\}$. This implies $\nabla h_D( u)=q(u)\in C^\infty(\mathbb{R}^{n-1}\setminus\{0\}).$
Since $h_D(u)$ is   homogeneous of degree $1$ by definition, $ h_D( u)=\langle \nabla h_D( u),u\rangle$.  Hence, $h_D$ itself is $C^\infty$ on $\mathbb{R}^{n-1}\setminus\{0\}$.
Let   $\omega:=u/|u|$ and $P_{\omega^\perp}$ be the orthogonal projection to the hyperplane $\omega^\perp$.    Differentiate $N(q(u))=u/|u|$ to get
 \begin{equation}\label{eq:II0}
dN_{q(u)}\left(\nabla^2h_D(u)v\right)=\frac 1{|u| }P_{\omega^\perp}v,
 \end{equation} for all $ v\in\mathbb{ R}^{n-1}$.
Since $D$ is strongly convex,  $dN_{q(u)}$ is positive  on $T\partial D$ \cite{Schneider}. It follows that
\begin{equation}\label{eq:II}
 \nabla^2h_D(u)[v,v]=\frac1{|u|}\left\langle\left(dN_{q(u)}\right)^{-1}P_{\omega^\perp}v,P_{\omega^\perp}v\right\rangle.
\end{equation}
Hence, $\nabla^2h_D(u)\geq 0 $ and $\ker \nabla^2h_D( u)= \mathbb{R}u$.

Now for $u\in\partial D^* $, since $h_{  D }( -u) -1$  is a defining function of $D^*$,   $p(u):=\nabla h_D(-u)$ is inward  normal vector to $\partial D^* $, and $\langle u,p(u)\rangle=-h_D(-u) =-1 $ by homogeneity of $h_D$. Consequently,  $  T_{ u}\partial D^*=p(u)^\perp$, 
  and $  T_{ u }\partial D^*\cap\mathbb{R}u
=\{0\}$. On the other hand, 
   the  second fundamental form of $  D^* $ is given by
$     II_{\partial D^*}(u)=\frac {\nabla^2h_{  D }( -u) }{|p(u)|}$ for $u\in \partial D^*$  (cf. e.g. \cite[Section 2.5]{Schneider}). We see that  $\nabla^2h_D(-u)$ is positive 
definite on $  T_{ u } \partial D^*$.
\end{proof}

\end{document}